\documentclass[a4paper,11pt]{article}

\usepackage[margin=3cm]{geometry}
\usepackage[english]{babel}
\usepackage[utf8]{inputenc}
\usepackage{amsmath,amssymb,amsthm}
\usepackage{mathrsfs}
\usepackage{enumitem,url}
\usepackage{sectsty}
\usepackage[hidelinks]{hyperref}
\sectionfont{\large}
\subsectionfont{\normalsize}

\numberwithin{equation}{section}
\newtheorem{thm}{Theorem}[section]
\newtheorem{lem}[thm]{Lemma}
\newtheorem{cor}[thm]{Corollary}
\newtheorem{prop}[thm]{Proposition}

\theoremstyle{definition}
\newtheorem{eg}[thm]{Example}
\newtheorem{rmk}[thm]{Remark}

\makeatletter
\renewcommand\th@plain{\slshape}
\makeatother

\newtheorem*{Acknowledgement}{Acknowledgement}

\newtheorem*{AI declaration}{AI declaration}

\newcommand{\cf}{\emph{cf.} }
\newcommand{\R}{\mathbb{R}}
\newcommand{\C}{\mathbb{C}}
\newcommand{\Z}{\mathbb{Z}}
\newcommand{\norm}[1]{\left\lVert#1\right\rVert}
\newcommand{\Lap}{\Delta}
\newcommand{\weakto}{\rightharpoonup}
\newcommand{\mres}{\mathbin{\vrule height 1.6ex depth 0pt width
		0.13ex\vrule height 0.13ex depth 0pt width 1.3ex}}
\DeclareMathOperator{\Ker}{Ker}
\DeclareMathOperator{\Tr}{Tr}

\title{Abelian Higgs vortices near a minimal surface with multiplicity}
\author{Yang Li and Gerard Orriols}
\date{December 8, 2026}
\begin{document}
	\maketitle

	\begin{abstract}
		We study global abelian Higgs minimizers concentrating along a smooth minimal
		submanifold of codimension two with multiplicity $Q>1$. After recentering
		about nearby submanifolds and passing to a subsequence, either a normalized
		limit of the energy measures yields a \emph{nontrivial centered $Q$-valued Jacobi field},
		or the rescaled restrictions to the normal fibres converge modulo gauge in some
		$W^{1,2}$ sense to a family of vortices, 
		parametrized by a section of the charge $Q$ vortex moduli bundle, which
		\emph{minimizes an effective functional}.
		In the latter case, the minimum of this functional captures the $\epsilon^2$ coefficient
		in the expansion of the minimum abelian Higgs energy.
	\end{abstract}

	\section{Introduction}
	\label{sect:introduction}

	In many compactness problems in gauge theory, the energy
	concentrates along a submanifold $\Sigma$, with multiplicity encoded by the
	limiting measure. Solutions of a lower dimensional gauge theoretic equation
	model the rescaled fields in the normal directions to $\Sigma$.
	A family of these models, modulo gauge,
	defines a \emph{section of a moduli bundle} over $\Sigma$.
	The \emph{finer compactness problem}, which aims to capture the information lost
	in the weak limit, is to extract such a section, identify the equation
	governing it, and describe its possible  
	degeneration when the fibres of the moduli bundle are noncompact. Two examples
	illustrate this picture.
	\begin{enumerate} 
		\item 
		On a closed symplectic four-manifold, Taubes studied the
		Seiberg-Witten equations with a large perturbation determined by the
		symplectic form. In the $\mathrm{SW}\Rightarrow\mathrm{Gr}$ direction,
		the curvature current subsequentially converges to a pseudoholomorphic cycle
		with positive integer  multiplicities \cite{TaubesSWGr}. Let $\Sigma$ be a
		smooth component with multiplicity $Q$. Charge $Q$ vortices on its
		normal planes provide the transverse models. In Taubes's gluing construction,
		the gauge classes of these vortices define a section of the associated moduli bundle over
		$\Sigma$. This section satisfies a \emph{perturbed Cauchy-Riemann equation}.
		For charge one, it reduces to the equation for infinitesimal
		pseudoholomorphic normal deformations; see
		\cite[Sections 2.e and 4.a]{TaubesECHII} for this formulation.  
		Under the hypotheses of the gluing construction \cite{TaubesGrSW}, the resulting approximate
		fields can be corrected to Seiberg-Witten solutions.

		\item In higher dimensional gauge theory,  Donaldson-Segal
		\cite[Section 6]{Donaldson-Segal} proposed that families of instantons or monopoles on
		the normal fibres of a calibrated submanifold are governed by the \emph{Fueter
			equation} for a section of the corresponding moduli bundle. The large mass
		monopole limits studied in \cite{Li} provide a setting for this problem.
		The noncompactness of the moduli spaces leads to the further 
		question: how do such sections degenerate when the relative positions
		of the monopole centers diverge? Esfahani-Li \cite{HabibiEsfahani-Li} show that a sequence of Fueter
		sections of a charge two monopole moduli bundle over a closed oriented
		three-manifold, with diverging $L^\infty$ norms, has a normalized
		subsequence converging to a nontrivial $\Z_2$-harmonic $1$-form. In upcoming work~\cite{LiOrriols}, we generalise this compactness result to monopole moduli bundles of higher charge $Q$, and obtain a nontrivial $Q$-valued harmonic 1-form in the rescaled limit.
	\end{enumerate}

	For the abelian Higgs functional on a fixed Hermitian line bundle over a closed oriented Riemannian manifold, Pigati-Stern proved that the energy measures of \emph{critical points} with uniformly bounded energy converge subsequentially as $\epsilon\to0$, after division by $2\pi$, to the mass measure of a stationary integral varifold  of codimension two \cite[Thm. 1.1]{Pigati-Stern}. Parise-Pigati-Stern proved a $\Gamma$-convergence result for  the abelian Higgs functional; in particular, for global minimizers, the limiting integral cycle minimizes mass in the homology class Poincar\'e dual to the first Chern class of the bundle \cite[Thm. 1.2 and Cor. 1.4]{Parise-Pigati-Stern}.

	We ask what further information
	can be recovered when this limit is a smooth submanifold with multiplicity
	$Q>1$. Do the fields, restricted to the normal fibres rescaled by
	$\epsilon^{-1}$, converge modulo gauge to charge $Q$ vortices
	parametrised by a section of the vortex moduli bundle?
   What equation or variational property should this section satisfy?
    What are the
	\emph{subleading asymptotics} of the minimum energy?
	

	\subsection{The geometric setting}
	\label{sect:geometric-setting}

	Fix an integer $Q>1$. Let $(M^{m+2},g)$ be a closed oriented Riemannian manifold, and let $L\to M$
	be a fixed Hermitian line bundle. A unitary connection is written locally as
	$D_A=d+iA$, with curvature $iF_A$, where $F_A=dA$ and
	$c_1(L)=-[F_A/(2\pi)]$. We consider the energy
	\begin{equation}
		E_\epsilon(u,A)=\int_M e_\epsilon(u,A)\,d\mathrm{Vol}_g,
		\qquad
		e_\epsilon(u,A)=|D_Au|^2+\epsilon^2|F_A|^2+
		\frac{(1-|u|^2)^2}{4\epsilon^2}.
		\label{eqn:energy}
	\end{equation}
	With this convention a vortex on $\C$ of charge $Q$ has energy $2\pi Q$.
	
	Let $\Sigma_0^m\subset M$ be a closed, smooth, embedded, oriented minimal submanifold. The oriented normal bundle $N\Sigma_0$ is naturally a Hermitian line bundle with the normal bundle connection~$\nabla$.
	Let $(u_j,A_j)$ be smooth global minimizers on $L$, with $\epsilon_j\downarrow0$. We assume
	\begin{equation}\label{eqn:given-limit}
		e_{\epsilon_j}(u_j,A_j)\,d\mathrm{Vol}_g\weakto
		2\pi Q\,\mathcal{H}^m\!\mres\Sigma_0,
		\qquad
		-\frac{F_{A_j}}{2\pi}\weakto Q[\![\Sigma_0]\!]
	\end{equation}
	weakly as measures and currents, respectively.
	
	Write $\mathrm{II}$  for the second fundamental form and
	$e_1,\ldots,e_m$ for a local orthonormal tangent frame. For normal
	vectors $v,w$, define the bilinear form entering the zeroth order term
	of the Jacobi functional by
	\begin{equation}
		\mathcal{R}(v,w)=\sum_{i,j}\langle\mathrm{II}(e_i,e_j),v\rangle
		\langle\mathrm{II}(e_i,e_j),w\rangle
		+\sum_i\langle R(v,e_i)e_i,w\rangle.
		\label{eqn:jacobi-curvature}
	\end{equation}
	The fibre of $\mathcal{A}_Q(N\Sigma_0)$ consists of unordered $Q$-tuples
	of normal vectors, counting multiplicity. For a $W^{1,2}$ section
	$V=\sum_{a=1}^Q[\![V_a]\!]$ of this bundle, its
	\emph{$Q$-valued Jacobi functional} is
	\begin{equation}
		\mathscr{J}_Q(V)= \int_{\Sigma_0}\sum_{a=1}^Q
		\left(|\nabla V_a|^2-\mathcal{R}(V_a,V_a)\right).
		\label{eqn:jacobi-form}
	\end{equation}
	In particular, we allow branching phenomena for the $Q$-valued section $V$.
	A section is centered if $\sum_aV_a=0$.
	

	\subsection{The effective functional}
	\label{sect:effective-functional}

	Let $\mathcal{M}_Q$ be the moduli space of charge $Q$ vortices on $\C$,
	namely gauge classes of finite energy pairs satisfying
	$\int_\C F_A=-2\pi Q$ and $E_1=2\pi Q$.
	The moduli metric $G$ is the $L^2$ inner product of tangent
	variations orthogonal to infinitesimal gauge transformations.
	Rotations of $\C$ induce an $S^1$ action on $\mathcal{M}_Q$, defining
	the associated bundle $\mathcal{M}_Q(N\Sigma_0)$ over $\Sigma_0$.
	The normal bundle connection induces the covariant derivative $\nabla$ on sections
	of this bundle.
	
	For a vortex $q$, define its second energy moment 
	\[
	M_2(q)=\int_\C z\otimes z\, e_1(q)\,d\mathcal{L}^2(z).
	\]
	For a section $\sigma$ of the moduli bundle, the same integral in each normal fibre
	defines $M_2(\sigma)(x)\in\operatorname{Sym}^2(N_x\Sigma_0)$,
	independently of the chosen normal frame. We define the \emph{effective functional} on $W^{1,2}$ sections 
    as
	\begin{equation}
		\mathcal{F}_{\Sigma_0}(\sigma)=\int_{\Sigma_0}
		\left(|\nabla\sigma|_G^2-
		\frac{1}{2}\langle\mathcal{R},M_2(\sigma)\rangle\right).
		\label{eqn:effective}
	\end{equation}

	\subsection{The main theorem}
	\label{sect:main-theorem}

	On a fixed tubular neighbourhood of $\Sigma_0$, take the horizontal splitting induced by the normal bundle connection via the normal exponential map. Write $D_Tu$ for the horizontal Higgs derivatives and $F_{TN}$ for curvature components with one horizontal and one normal index. For a nearby smooth normal graph, pull its normal bundle back to $\Sigma_0$ via its parametrisation. Identify this pullback with $N\Sigma_0$ by a fibrewise  orientation preserving isometry, depending smoothly on the graph and agreeing with the identity when the graph is $\Sigma_0$.
    
    For a sequence of reference submanifolds $\Sigma_j$ and scales $r_j$, restrict the energy measure $e_{\epsilon_j}(u_j,A_j)\,d\mathrm{Vol}_g$ to the tubular neighbourhood and rescale the normal coordinate by $y=r_jz$. Denote the resulting measure on $N\Sigma_0$ by $\mu_j^{(r_j)}$.
	For a $Q$-valued normal section $V$, the measure
	$\,d\mathrm{Vol}_{\Sigma_0}(x)\sum_a\delta_{V_a(x)}$ integrates the fibrewise
	atoms over $\Sigma_0$: its value on a test function $f$ is
	$\int_{\Sigma_0}\sum_a f(x,V_a(x))\,d\mathrm{Vol}_{\Sigma_0}$.


	\begin{thm}\label{thm:main}
		In the setting of Section~\ref{sect:geometric-setting}, there are smooth normal graphs
		$\Sigma_j\to\Sigma_0$ in $C^\infty$ such that, after passing to a  subsequence,
		one of the following holds.
		\begin{enumerate}[label=\textup{(\roman*)},leftmargin=*]
			\item 
			
			For some $r_j\to0$ with $\epsilon_j/r_j\to0$, the rescaled
			measures converge weakly:
			\[
			\mu_j^{(r_j)}\weakto
			2\pi\,d\mathrm{Vol}_{\Sigma_0}(x)\sum_{a=1}^Q\delta_{V_a(x)},
			\qquad 2\pi\int_{\Sigma_0}\sum_a|V_a|^2=1,
			\]
			where $V$ is a centered $W^{1,2}$ $Q$-valued normal section
			with $\mathscr{J}_Q(V)=0$. In particular, $V$ minimizes the
			$Q$-valued Jacobi functional.
			Moreover,
			\begin{equation}\label{eqn:main-intermediate-mixed-convergence}
				r_j^{-2}\int_{N_x\Sigma_j}
				\left(|D_Tu_j|^2+\epsilon_j^2|F_{TN,j}|^2\right)\,d\mathcal{L}^2(y)
				\to\pi\sum_{a=1}^Q|\nabla V_a(x)|^2
			\end{equation}
			strongly in $L^1$, where $d\mathcal{L}^2(y)$ stands for the Euclidean area measure on the normal disks, and
            \begin{equation}
                \label{eq:asymptotic-energy-jacobi}
                \min E_{\epsilon_j} = 2\pi Q \mathrm{Vol}(\Sigma_0) + o(r_j^2).
            \end{equation}

			\item

			There is a centered $W^{1,2}$ section $\sigma$ of the vortex moduli bundle minimizing $\mathcal{F}_{\Sigma_0}$ among all $W^{1,2}$ sections. After normal dilation $y=\epsilon_jz$ about $\Sigma_j$ and extension to the whole normal planes, the configurations converge strongly to $\sigma$ modulo gauge in the sense of (\ref{eqn:strong-fibre}).
           Moreover,
			\begin{equation}\label{eqn:main-mixed-convergence}
				\epsilon_j^{-2} \int_{N_x\Sigma_j}
				\left(|D_Tu_j|^2+\epsilon_j^2|F_{TN,j}|^2\right)\,d\mathcal{L}^2(y)
				\to|\nabla\sigma (x)|_G^2
				\quad\text{in }L^1.
			\end{equation}
			The energy satisfies
			\begin{equation}\label{eqn:main-asymptotic}
				\min E_{\epsilon_j}
				=2\pi Q\mathrm{Vol}(\Sigma_0)+\epsilon_j^2\min\mathcal{F}_{\Sigma_0}+o(\epsilon_j^2),
			\end{equation}
			and $0\leq\mathrm{Vol}(\Sigma_j)-\mathrm{Vol}(\Sigma_0)=o(\epsilon_j^2)$.
		\end{enumerate}
	\end{thm}

	\begin{rmk}
		The section $V$ in alternative \textup{(i)} plays the role of the $Q$-valued Dirichlet minimizer in Lipschitz and harmonic approximation of area minimizing currents---see \cite[Thms. 1.4 and 1.6]{DeLellis-Spadaro-Approximation} and \cite{Stuvard}. Here the ambient curvature and second fundamental form of $\Sigma_0$ supply the zeroth order terms in $\mathscr{J}_Q$.
	\end{rmk}

  \begin{rmk}[Iterated blowups]
        In alternative (i), we expect that a finer blowup procedure around the $Q$-valued Jacobi field $V$ should be possible, and it should detect the subleading asymptotics of the energy that \eqref{eq:asymptotic-energy-jacobi} does not see. After iterating this procedure finitely many times, one would hope to get a multivalued section of the vortex moduli bundle, at the natural scale $\epsilon_j \ll r_j$. We have not attempted to carry out this refined blowup procedure here.
    \end{rmk}

	\begin{rmk}[Strict positivity]
		The $Q$-valued Jacobi functional is nonnegative because
		$Q[\![\Sigma_0]\!]$ minimizes mass in its homology class;
		see Cor.~\ref{cor:jacobi-nonnegative}. Suppose, in addition, that for some
		$\lambda>0$,
		\begin{equation}\label{eqn:strict-gap}
			\mathscr{J}_Q(V)\geq\lambda\int_{\Sigma_0}\sum_a|V_a|^2
			\qquad\text{for every }V\in W^{1,2}(\Sigma_0;\mathcal{A}_Q(N\Sigma_0)).
		\end{equation}
		Then only alternative \textup{(ii)} occurs, the reference submanifolds can be taken to be $\Sigma_0$, and the proof also establishes the $L^2$-concentration bound
		\begin{equation}\label{eqn:main-bounds}
			\int_M\text{dist}(p,\Sigma_0)^2e_{\epsilon_j}\,d\mathrm{Vol}_g\leq C\epsilon_j^2.
		\end{equation}
	\end{rmk}

	\begin{rmk}[Wall crossing]
		The main theorem also admits a \emph{wall crossing} interpretation in the
		space of Riemannian metrics. Consider a smooth family of metrics and
		corresponding minimal submanifolds, together with their Jacobi functionals
		$\mathscr{J}_Q$ on centered $Q$-valued normal sections.
		At a boundary of strict positivity of $\mathscr{J}_Q$,
		$W^{1,2}$ compactness yields a nontrivial centered $Q$-valued
		Jacobi field. If crossing the wall introduces a negative direction in
		$\mathscr{J}_Q$, the multiply covered submanifold is destabilised and cannot
		be a limit of global abelian Higgs minimizers
		(\cf Cor.~\ref{cor:jacobi-nonnegative}). At the wall, alternative \textup{(i)}
		identifies such a Jacobi field as the possible limit when vortex centers
		separate at scales larger than $\epsilon$.
	\end{rmk}

	\begin{rmk}
		By Bradlow's theorem \cite{Bradlow}, one can construct global minimizers on
		$\mathcal{O}(Q\Sigma_0)$ concentrating with multiplicity $Q$ along
		any prescribed smooth connected complex hypersurface $\Sigma_0$ in a
		closed K\"ahler manifold. We use this construction in Section~\ref{sect:kahler-vortices-and-prescribed-divisors} to illustrate the phenomena of Thm.~\ref{thm:main} in a more explicit setting.
	\end{rmk}

	\subsection{Proof strategy}
	\label{sect:proof-strategy}

	\begin{enumerate}

		\item \emph{Competitors and the upper bound.}
		Given a smooth section $\sigma$ of the moduli bundle, we construct a
		comparison pair by placing the prescribed vortices on the normal fibres
		at scale $\epsilon$. Their local representatives provide the Higgs
		field and the normal connection components. The universal connection
		supplies compatible tangential components, so that the tangential Higgs
		derivatives and mixed curvature together form the representative of
		$\nabla\sigma$ orthogonal in $L^2$ to variations generated by
		infinitesimal gauge transformations
		(Section~\ref{sect:universal-family-and-connection}).  Exponential
		decay allows the fields to be cut off to $|u|=1$ and $D_Au=0$ near
		the boundary of the tubular neighbourhood, with exponentially small
		energy error, and then extended over the exterior. The resulting bundle
		has first Chern class $Q\,\text{PD}[\Sigma_0]=c_1(L)$, so the pair is an
		admissible competitor on $L$ (Lem.~\ref{lem:competitor-topology}).

		The vortex on each normal fibre contributes $2\pi Q$ to the leading energy. By the
		definition of the moduli metric, the tangential Higgs derivatives and
		mixed curvature contribute $\epsilon^2\int|\nabla\sigma|_G^2$.
		A computation in Fermi coordinates on the tubular neighbourhood identifies
		the curvature term in (\ref{eqn:effective}).  Combining this computation
		with smooth approximation, we obtain
		\[
		\min E_\epsilon\leq 2\pi Q\mathrm{Vol}(\Sigma_0)
		+\epsilon^2\mathcal{F}_{\Sigma_0}(\sigma)+o(\epsilon^2)
		\]
		for every admissible $W^{1,2}$ section $\sigma$
		(Prop.~\ref{prop:smooth-competitor} and Cor.~\ref{cor:recovery-upper}).
		
		\item \emph{Choosing the reference submanifolds.}
		Displacement from $\Sigma_0$ could be dominated by collective motion of the vortex centers along an ordinary Jacobi field.
        We first construct a family of nearby submanifolds whose mean curvature lies in the space of Jacobi fields (smoothly transported from $\Sigma_0$). Within this family, we select a reference submanifold for which the first normal moment of the energy measure is \emph{orthogonal to every transported Jacobi field} (Section~\ref{sect:choosing-the-reference-submanifold}). The reference submanifold plays the role of a \emph{center manifold}: it absorbs the collective displacement, while the orthogonality makes the linear mean curvature term negligible (Prop.~\ref{prop:energy-and-second-moments}). Mass minimality of $Q[\![\Sigma_0]\!]$ ensures that the reference submanifolds have area at least $\mathrm{Vol}(\Sigma_0)$. This allows the lower bound computed relative to these submanifolds to be compared with the upper bound constructed on $\Sigma_0$.

		\item \emph{Energy and moment estimates.}
		We first estimate the  tangential Higgs derivatives $D_Tu$ and mixed
		curvature $F_{TN}$ in terms of the second moment of the normal energy
		$\int_{N\Sigma}|y|^2e_\perp$, where $e_\perp$ is the normal energy density.
		Exponential decay allows the fields on each normal fibre
		to be extended to a degree $Q$ pair on $\C$, with negligible energy
		error (Lem.~\ref{lem:exterior-decay-and-extension}). Thus the normal energy on each
		fibre is at least $2\pi Q$. Subtracting $2\pi Q\mathrm{Vol}(\Sigma)$ from the
		total energy leaves the normal energy excess and horizontal energy, both
		nonnegative, together with the curvature term. The latter is
		controlled by the second moment of the normal energy. Comparing with the
		competitor bound, we obtain the \emph{reverse Poincar\'e estimate}
		\[
		\int\left(|D_Tu|^2+\epsilon^2|F_{TN}|^2\right)
		\leq Cr_\epsilon^2,
		\qquad
		r_\epsilon^2=\max\left\{\epsilon^2,\int_{N\Sigma}|y|^2e_\perp\right\}.
		\]
		The total normal energy excess, measuring the failure of the normal configurations to be vortices, satisfies the same bound (Prop.~\ref{prop:energy-and-second-moments}).

		\begin{rmk}
			The inspiration for the reverse Poincar\'e inequality comes from the Caccioppoli estimate in \cite{DePhilippis-Halavati-Pigati}, although the proof here relies on energy comparison rather than on the stationarity equation.
		\end{rmk}

		Vortex approximation can fail on bad fibres where this excess is not small.
		The measure of this bad set on $\Sigma$ tends to zero, but we must also show that its contribution
		to the normalized displacement vanishes. For this, divide the fibrewise
		second moments by $r_\epsilon^2$. The key is to \emph{replace the normal
			energy density by the normal component of the closed vorticity $2$-form},
		with a vanishing $L^1$ error in these moments. Closedness and fibrewise
		integration by parts express the base derivatives of the moments through
		mixed vorticity components, yielding a $BV$ estimate for the normalized
		vorticity moments.
		Rellich compactness then ensures
		\emph{strong $L^1$ compactness} of the energy moments
		(Lem.~\ref{lem:moment-compactness}), ruling out concentration on the bad fibres.
		On good fibres, quantitative stability and Cor.~\ref{cor:vorticity-moments}
		compare these moments with those of the approximating vortices.

		\item \emph{The two displacement scales.}
		If $r_\epsilon/\epsilon\gg1$, rescale by $y=r_\epsilon z$.
		The vortex cores now shrink to points. The argument of
		Prop.~\ref{prop:jacobi-fields-from-rescaled-vortex-centres} identifies the limiting normal energy measure as the
		atomic measure determined by the unordered vortex centers. These centers
		define a $Q$-valued section. Strong convergence of the  
		moments and the sharp Dirichlet lower bound thus yield, by energy comparison,
		a nontrivial limit with zero Jacobi energy. The barycenter
		is then an ordinary Jacobi field, and the choice of reference submanifold forces
		it to vanish.
		
		If $r_\epsilon=O(\epsilon)$, rescale by $y=\epsilon z$,
		so that the vortex cores have size of order one. By quantitative stability,  the restrictions
		to most normal fibres are approximated by vortices, but there remains an exceptional
		set where the projection to the moduli space is unavailable.
		Section~\ref{sect:compactness-and-energy-lower-bound} compares the rescaled fibre
		configurations with fixed vortices using a \emph{gauge invariant distance}.
		These distance functions are \emph{defined on every fibre}, including those
		where the approximation is unavailable, and their derivatives along the base are
		controlled by the mixed energy. Applying Rellich compactness to these distance
		functions, we obtain a limiting section $\sigma$ of the moduli bundle.
		The derivative bounds imply $\sigma\in W^{1,2}$. Local comparison with the
		moduli metric establishes the sharp Dirichlet lower bound, and strong
		convergence of the moments implies convergence of the curvature term to
		$-\frac{1}{2}\int_{\Sigma_0}\langle\mathcal{R},M_2(\sigma)\rangle$.
		Fibrewise quantitative stability also shows that the squared covariant
		$W^{1,2}$ error modulo gauge on each whole normal fibre tends to zero
		after integration over the good set
		(Prop.~\ref{prop:core-compactness}).

		\begin{rmk}
			Using a gauge invariant distance function reduces the gauge theoretic convergence problem to a convergence problem for scalar valued functions. This idea is inspired by a similar approach to $Q$-valued functions in \cite{DeLellis-Spadaro}, which circumvents Almgren's bi-Lipschitz embedding.
			
		\end{rmk}
		
		\item \emph{Matching bounds and strong convergence.}
		In the second case, compactness gives
		\[
		\mathcal{F}_{\Sigma_0}(\sigma)
		\leq\liminf_{j\to\infty}
		\frac{E_{\epsilon_j}-2\pi Q\mathrm{Vol}(\Sigma_j)}{\epsilon_j^2}.
		\]
		The reference submanifolds  have no smaller area than $\Sigma_0$, so this
		matches the upper bound from vortex competitors. This proves that $\sigma$ minimizes
		$\mathcal{F}_{\Sigma_0}$ and establishes the energy expansion.
		The orthogonality condition forces $\sigma$ to be centered, and equality
		in the horizontal energy bound yields strong $L^1$ convergence of the
		mixed energy density (Section~\ref{sect:proof-of-the-main-theorem}).
	\end{enumerate}

	\begin{Acknowledgement}
		We would like to thank Yichen Zhang for many discussions on the project, and  S. Esfahani, D. Fadel, G. Oliveira, D. Stern, A. Doan and T. Walpuski for past discussions related to the abelian Higgs equation and Fueter sections. 
	\end{Acknowledgement}

	\begin{AI declaration}
		The authors used Codex Astra for discussions, writing up some details, and for editing the paper. This project is conceived as part of a bigger programme to understand how to extract Fueter sections along minimal surfaces from limits of gauge theoretic equations. The overall strategy of deriving upper and lower bounds for the energy which match asymptotically, including the competitor construction, the reverse Poincar\'e inequality, the extraction of the Jacobi fields, and the minimiser for the effective functional, is due to the authors.
        
		The AI provided substantial assistance in technical implementations; it turned the vague intuition of passing the continuity equation to the limit into the clever argument in Step 3 of Prop. 6.2, which impressed the authors.

	\end{AI declaration}


	\section{The vortex moduli space}
	\label{sect:vortex-moduli-space}

	We review the vortex moduli space and the properties of its metric needed below.

	\subsection{Vortices}
	\label{sect:vortices}

	A vortex of charge $Q$ is a smooth finite energy pair
	$(\phi,a)$, with $\phi:\C\to\C$ and $a$ a real $1$-form, satisfying
	\begin{equation}\label{eqn:planar-vortex-equations}
		(D_1+iD_2)\phi=0,\qquad
		F_{12}=-\frac{1}{2}(1-|\phi|^2),\qquad
		\int_\C F=-2\pi Q,
		\qquad D=d+ia,
	\end{equation}
	where $D_1$ and $D_2$ denote the covariant derivatives with respect to the coordinates $z_1, z_2$ of $z = z_1 + i z_2$. Let $\mathcal{M}_Q$ denote  the moduli space of charge $Q$ vortices modulo
	the gauge equivalence
	\[
	(\phi,a)\sim(e^{i\chi}\phi,a-d\chi),\qquad
	\chi\in C^\infty(\C,\R).
	\]
	For a degree $Q$ pair, the Bogomolny identity implies
    \begin{equation}
        \label{eq:bogomolny}
    	\begin{aligned}
        	E_1(u,A)
            &=\int_\C\left(|D_Au|^2+|F_A|^2+\frac14(1-|u|^2)^2\right)\,d\mathcal{L}^2(z) \\
            &=2\pi Q + \int_\C\left(|D_1 u + i D_2 u|^2 + \left|F_{12} + \frac{1}{2} (1-|u|^2) \right|^2\right)\,d\mathcal{L}^2(z)
        	\geq2\pi Q,
    	\end{aligned}
    \end{equation}
	with equality precisely for vortices.
	Equation (\ref{eqn:planar-vortex-equations}) makes $\phi$ a holomorphic section for the
	holomorphic structure defined by $a$. Its zero divisor is
	$\sum_{a=1}^Q[z_a]$, with each zero repeated according to its vanishing order.

	\begin{thm}[{\cite{TaubesVortices,Geevechi-Jerrard}}]\label{thm:planar-vortices}
		For every effective divisor $D$ of degree $Q$ on $\C$, there is a
		unique gauge class of charge $Q$ vortices whose Higgs field has zero
		divisor $D$. The moduli space $\mathcal{M}_Q$ is a smooth real
		$2Q$-dimensional manifold, and the coefficient map
		\[
		[ (\phi,a) ]\longmapsto (b_1,\ldots,b_Q),
		\qquad
		\prod_{a=1}^Q(z-z_a)=z^Q+b_1z^{Q-1}+\cdots+b_Q,
		\]
		is a diffeomorphism onto $\C^Q$, where the $z_a$ are the zeros of
		$\phi$, repeated according to their vanishing orders.
	\end{thm}

	The centered moduli  space $\mathcal{M}_Q^0$ is the smooth subspace where $b_1=0$, or equivalently where the barycenter of the zeros is the origin. For $t>0$, let $\delta_t:\mathcal{M}_Q\to\mathcal{M}_Q$ denote the dilation map sending the zeros $z_a$ to $tz_a$. In polynomial coordinates, $\delta_t(b_1,\ldots,b_Q)
	=(tb_1,\ldots,t^Qb_Q)$.

	\begin{rmk}
		To see why these zeros determine the vortex, put $h=\log|\phi|^2$.
		The remaining equation becomes
		\[
		\Lap h=e^h-1+4\pi\sum_{a=1}^Q\delta_{z_a},
		\qquad h(z)\to0\quad\text{as }|z|\to\infty.
		\]
		Thus the divisor determines the logarithmic singularities
		in the scalar equation. The classical existence theorem provides a solution,
		which is unique by the maximum principle; the connection is then recovered
		up to gauge.
	\end{rmk}

	For spatial derivatives on $\C$, we write $D_a^k$ for iterated
	covariant differentiation and $\partial^k$ for ordinary differentiation.

	\begin{prop}[Decay and asymptotics {\cite[Section 2.a, Part 1]{TaubesECHII}}]
		\label{prop:vortex-decay}
		Let $(\phi,a)$ be a charge $Q$ vortex with zeros
		$z_1,\ldots,z_Q$, counted with multiplicity. Then $|\phi|\leq1$,
		and, for every integer $k\geq0$,
		\[
		|\partial^k(1-|\phi|^2)|+|D_a^{k+1}\phi|+|\partial^kF_a|
		\leq C_{Q,k}\exp\!\left(-c_Q\min_{1\leq j\leq Q}|z-z_j|\right),
		\]
		with $C_{Q,k},c_Q>0$ independent of the positions of the zeros.
		Put $P(z)=\prod_{j=1}^Q(z-z_j)$. There are representatives, smooth
		in the polynomial coefficients, with $\phi/|\phi|=P/|P|$ off the zeros
		and, outside a disk containing them,
		\begin{equation}\label{eqn:vortex-asymptotics}
			\left|\partial^k\left(\phi-\frac{P}{|P|}\right)\right|
			+\left|\partial^k\left(a+d\arg P\right)\right|
			\leq C_k e^{-c_Q|z|},\qquad k\geq0.
		\end{equation}
		Here the disk and constants $C_k$ can be chosen uniformly on compact
		subsets of $\mathcal{M}_Q$.
	\end{prop}
	
	\begin{proof}
		The first estimate is Taubes's decay estimate; the derivative bounds
		follow from the vortex equations and local elliptic estimates.
		The first vortex equation implies that $\phi/P$ extends smoothly
		across the zeros and never vanishes. A unitary gauge makes its phase
		zero, giving the representatives in \cite[Thm. 4]{Geevechi-Jerrard}, which depend
		smoothly on the polynomial coefficients. Away from the zeros,
		\[
		a=-d\arg P+\frac{1}{2}*d\log|\phi|^2.
		\]
		Now (\ref{eqn:vortex-asymptotics}) follows from the decay estimate.
	\end{proof}

	\subsection{The stress-energy tensor}
	\label{sect:stress-energy-tensor}

	The stress-energy tensor   describes the dependence of the energy on the
	metric. For a smooth finite energy pair $(u,A)$ on $\C$, with
	energy density $e_1$, it is \cite[equation (4.3)]{Pigati-Stern}
	\[
		S_{\alpha\beta}
		=e_1\delta_{\alpha\beta}
		-2\operatorname{Re}(D_\alpha u\,\overline{D_\beta u})
		-2\sum_{\gamma=1}^2F_{\alpha\gamma}F_{\beta\gamma},
		\qquad \alpha,\beta=1,2.
	\]
 In an orthonormal frame, this is
	\begin{equation}\label{eqn:planar-stress}
		S
        = \begin{pmatrix}
            |D_2 u|^2 - |D_1 u|^2 & -2 \operatorname{Re} (D_1 u \overline{D_2 u}) \\
            -2 \operatorname{Re} (D_1 u \overline{D_2 u}) & |D_1 u|^2 - |D_2 u|^2
        \end{pmatrix}
        + \left( \frac{(1-|u|^2)^2}{4} - F_{12}^2 \right) \mathrm{Id}.
	\end{equation}
    The stress-energy tensor is useful because of the following pointwise computation: if $\delta$ denotes the Euclidean metric and $\frac{1}{2} \delta \leq g \leq 2\delta$ is any nearby metric at $x_0$, then
	\begin{equation}\label{eqn:planar-metric-Taylor}
		\left| e_{1,g}(u,A) \mathrm{Vol}_{g} - e_{1,\delta}(u,A) \mathrm{Vol}_\delta - \frac{1}{2} \langle S, g - \delta \rangle \mathrm{Vol}_\delta \right| \leq C e_{1,\delta}(u,A) |g - \delta|^2.
	\end{equation}
    This follows by Taylor expansion in the metric $g$.

	\begin{lem}[Stress-energy estimate]\label{lem:stress-energy-estimate}
		For every smooth pair on $\C$,
		\[
		|S|\leq C\sqrt{e_1}\,
		\sqrt{|(D_1+iD_2)u|^2+
			\left|F_{12}+\frac{1-|u|^2}{2}\right|^2},
		\]
		with a universal constant $C$. In particular,
		$S(\phi,a)=0$ for every vortex $(\phi,a)$.
	\end{lem}
	
	\begin{proof}
	The estimate follows by Cauchy--Schwarz from (\ref{eqn:planar-stress}), writing $(D_1 u + i D_2 u)(\overline{D_1 u} + i \overline{D_2 u}) = (|D_1 u|^2 - |D_2 u|^2) + 2i \operatorname{Re} (D_1 u \overline{D_2 u})$.
	\end{proof}

	\subsection{\texorpdfstring{The $L^2$ metric and energy moments}{The L2 metric and energy moments}}
	\label{sect:l2-metric-and-energy-moments}

	Consider the space of finite energy pairs $(\phi,a)$ on the trivial
	Hermitian line bundle over $\C$, where $\phi$ is a section and
	$d+ia$ is a unitary connection. Fix degree $Q$ asymptotic behaviour
	at infinity and consider square integrable variations $(\dot\phi,\dot a)$.
	The $L^2$ inner product and the complex structure
	$(\dot\phi,\dot a)\mapsto(i\dot\phi,*\dot a)$ endow this space with its
	K\"ahler structure. The subspace $\bar\partial_a\phi=0$ is complex
	and invariant under unitary gauge transformations preserving the asymptotic
	condition. On this subspace, the gauge group action has moment map
	$-F_{12}+\frac{1}{2}(|\phi|^2-1)$. Its zero locus modulo the gauge group
	is the \emph{infinite dimensional K\"ahler quotient} $\mathcal{M}_Q$, with
	moduli metric $G$ and complex structure $I$, so that the polynomial coefficients $b_1,\ldots, b_Q$ are holomorphic coordinates on $\mathcal{M}_Q$
	\cite{BaptistaMetric,TaubesECHII}. We write $\Omega_G$ for the K\"ahler form on $\mathcal{M}_Q$.

	Concretely, each $\xi\in T_q\mathcal{M}_Q$ has a unique horizontal
	representative $(\dot\phi,\dot a)$: it satisfies the linearized vortex
	equations and is orthogonal to infinitesimal gauge transformations,
	\[
	\begin{cases}
		(D_1+iD_2)\dot\phi+i(\dot a_1+i\dot a_2)\phi=0,\\
		*d\dot a-\operatorname{Re}(\bar\phi\dot\phi)=0,\\
		-d^*\dot a+\operatorname{Im}(\bar\phi\dot\phi)=0.
	\end{cases}
	\]
	Uniformly on compact subsets of $\mathcal{M}_Q$ \cite[Lem. 4]{Geevechi-Jerrard},
	\begin{equation}\label{eqn:horizontal-decay}
		|\dot\phi(z)|+|\dot a(z)|
		\leq Ce^{-b|z|}\norm{(\dot\phi,\dot a)}_{L^2(\C)}.
	\end{equation}
	The metric is
	\begin{equation}\label{eqn:vortex-metric}
		G_q(\xi,\xi)=\int_\C\left(|\dot\phi|^2+|\dot a|^2\right).
	\end{equation}
	Write $d_G$ for its Riemannian distance.
	These representatives form a real $2Q$-dimensional space and depend
	smoothly on the polynomial coefficients of Thm.~\ref{thm:planar-vortices}
	\cite[Thms. 5-6]{Geevechi-Jerrard}.
	In particular, $G$ is \emph{smooth and positive definite at coincident zeros}.
	Translations and rotations of $\C$ 
	induce K\"ahler isometries of $\mathcal{M}_Q$.

	The second energy moment of a vortex $q=[(\phi,a)]$ is
	\[
	M_2(q)=\int_\C z\otimes z\,e_1(\phi,a)\,d\mathcal{L}^2(z).
	\]
	Its trace has a moment map interpretation.
	For $R_t(z)=e^{it}z$, the induced action on $\mathcal{M}_Q$ and its
	infinitesimal generator $K$ are
	\[
	e^{it}\cdot[\phi,a]=[R_{-t}^*\phi,R_{-t}^*a],
	\qquad K(q)=\left.\frac{d}{dt}\right|_{t=0}(e^{it}\cdot q).
	\]
	Under the divisor description, this action sends the zeros $z_a$
	to $e^{it}z_a$.


	\begin{lem}[Moment map and translations]\label{lem:moment-map-and-translations}
		The rotation field $K$
		satisfies
		\begin{equation}\label{eqn:rotation-moment}
			\iota_K\Omega_G=-\frac{1}{4}\,d\Tr M_2,
			\qquad |K(q)|_G^2\leq\Tr M_2(q).
		\end{equation}
		Thus $\frac{1}{4}\Tr M_2$ is a moment map for the $S^1$ action.
		If $q$ has center $c=Q^{-1}\sum_a z_a$ and centered part $q^0$, then
		\begin{equation}\label{eqn:translation-splitting}
			G=\pi Q|dc|^2+G|_{\mathcal{M}_Q^0},
			\qquad M_2(q)=M_2(q^0)+2\pi Q\,c\otimes c.
		\end{equation}
	\end{lem}

	\begin{proof}
		Fix $\xi\in T_q\mathcal{M}_Q$ with horizontal representative
		$(\dot\phi,\dot a)$. We first compute $G(IK,\xi)$ from the rotation
		action. Let $X=z^1\partial_1+z^2\partial_2$ and
		$Y=-z^2\partial_1+z^1\partial_2$ be the radial and
		rotation vector
		fields. Differentiating the rotation action and adding the infinitesimal
		gauge transformation generated by $-a(Y)$ produces the lift
		$(-D_Y\phi,-\iota_YF)$ of $K$. %
		This lift differs from the horizontal lift of
		$K$ by an infinitesimal gauge transformation, which is orthogonal to the
		horizontal lift of $I\xi$. 
		The $L^2$ pairing of the lift $(-D_Y\phi,-\iota_YF)$ with the horizontal representative of $I\xi$  therefore  computes
		$G(K,I\xi)=-G(IK,\xi)$. The vortex equation implies
		$D_Y\phi=iD_X\phi$, so the complex structure sends this lift to
		$(D_X\phi,\iota_XF)$.

		To relate the above pairing to the second energy moment, note that under an infinitesimal deformation of the vortex solution, the variation of the energy density  can be expressed as a divergence:
		\begin{equation}\label{eqn:planar-first-variation}
			\dot e_1=2\sum_{\alpha=1}^2\partial_\alpha\left(
			\operatorname{Re}(\overline{D_\alpha\phi}\,\dot\phi)
			+\sum_{\beta=1}^2 F_{\alpha\beta}\dot a_\beta\right).
		\end{equation}
		Multiplying by $|z|^2$ and integrating by parts, as justified by
		Prop.~\ref{prop:vortex-decay} and (\ref{eqn:horizontal-decay}), we obtain
		\[
		\begin{aligned}
			d(\Tr M_2)_q(\xi)
			&=\int_\C |z|^2\dot e_1\,d\mathcal{L}^2(z)\\
			&=-4\int_\C\left(
			\operatorname{Re}(\overline{D_X\phi}\,\dot\phi)
			+\langle\iota_XF,\dot a\rangle\right)\,d\mathcal{L}^2(z)\\
			&=-4G(IK,\xi).
		\end{aligned}
		\]
		This proves the moment map identity. The formula for the lift also implies
		\[
		|K(q)|_G^2
		\leq\int_\C\left(|D_Y\phi|^2+|\iota_YF|^2\right)\,d\mathcal{L}^2(z)
		\leq\Tr M_2(q).
		\]

		To study the effect of translations, we put $h=\log|\phi|^2$.
		The vortex equation gives the distributional identity
		\begin{equation}\label{eqn:vortex-energy-identity}
			e_1=2\pi\sum_a\delta_{z_a}+\frac{1}{2}\Lap(e^h-1-h).
		\end{equation}
		Testing against $z^\alpha$ and integrating by parts gives the first moment
		\[
		\int_\C z^\alpha e_1=2\pi\sum_a z_a^\alpha=2\pi Qc^\alpha.
		\]
		The translation vector in the $z^\alpha$ direction has horizontal
		representative $(-D_\alpha\phi,-F_{\alpha\beta})$. Its pairing with $\xi$
		is obtained by testing (\ref{eqn:planar-first-variation}) against $z^\alpha$:
		\[
		-\int_\C\left(
		\operatorname{Re}(\overline{D_\alpha\phi}\,\dot\phi)
		+\sum_\beta F_{\alpha\beta}\dot a_\beta\right)
		=\frac12\int_\C z^\alpha\dot e_1
		=\pi Q\dot c^\alpha.
		\]
		For a centered variation, $\dot c=0$; for translation in the
		$z^\beta$ direction, $\dot c^\alpha=\delta_{\alpha\beta}$.
		Thus the translation directions are orthogonal to the centered tangent
		space and have metric $\pi Q|dc|^2$. Since translations preserve $G$,
		this proves the product splitting.
		
		Finally, translating the centered vortex by $c$ replaces $z\otimes z$
		in its second moment by $(z+c)\otimes(z+c)$. The cross terms integrate
		to zero because its first moment vanishes, while its total energy is
		$2\pi Q$. Hence $M_2(q)=M_2(q^0)+2\pi Q\,c\otimes c$.
	\end{proof}

	\begin{lem}[Moment estimates]\label{lem:vortex-moments}
		Let $z_1,\ldots,z_Q$ be the zeros of a vortex $q$, counted with multiplicity.
		Then
		\begin{equation}\label{eqn:planar-moment}
			\left|M_2(q)-2\pi\sum_a z_a\otimes z_a\right|\leq C_Q.
		\end{equation}
		For the rotation invariant vortex $q_0$ with all zeros at the origin,
		$M_2(q_0)=2\pi Q^2\operatorname{Id}$.
		For a tangent vector $\xi\in T_q\mathcal{M}_Q$,
		\begin{equation}
			\begin{aligned}
				|dM_2(q)[\xi]|&\leq C_Q\sqrt{\Tr M_2(q)}\,|\xi|_G,\\
				|d\sqrt{\Tr M_2}|_G&\leq2.
			\end{aligned}
			\label{eqn:planar-moment-derivative}
		\end{equation}
		Moreover,
		\begin{equation}\label{eqn:vortex-size}
			d_G(q,q_0)^2\leq C_Q\left(1+\Tr M_2(q)\right).
		\end{equation}
		In particular, $\Tr M_2$ is proper and $G$ is complete.
	\end{lem}
	
	\begin{proof}
		Put $h=\log|\phi|^2$. Testing (\ref{eqn:vortex-energy-identity})
		against $z^\alpha z^\beta$, we obtain
		\[
		M_2(q)-2\pi\sum_a z_a\otimes z_a
		=\operatorname{Id}\int_\C(e^h-1-h).
		\]
		For $q=q_0$, the function $h$ depends only on $r=|z|$ and satisfies
		$h''+r^{-1}h'=e^h-1$. Multiplying by $r^2h'$ and integrating,
		using $rh'\to2Q$ at zero and $rh'\to0$ at infinity, gives
		$\int_\C(e^h-1-h)=2\pi Q^2$, and hence
		$M_2(q_0)=2\pi Q^2\operatorname{Id}$.
		For general $q$, let $h_1$ be the logarithm of the squared Higgs modulus of the radial
		charge one vortex. By the  comparison principle,
		$h(z)\geq\sum_a h_1((z-z_a)/\sqrt Q)$. Since $h\leq0$,
		\[
		0\leq\int_\C(e^h-1-h)\leq-\int_\C h
		\leq Q^2\int_\C(-h_1)<\infty.
		\]
		The last integral is finite  by the logarithmic behaviour at the zero
		and exponential decay at infinity. This proves (\ref{eqn:planar-moment}).
		Properness follows from (\ref{eqn:planar-moment}) and polynomial coordinates.
		
		Testing (\ref{eqn:planar-first-variation}) against $z\otimes z$
		and applying Cauchy-Schwarz proves the first estimate in
		(\ref{eqn:planar-moment-derivative}). The second follows from
		(\ref{eqn:rotation-moment}).
		The derivative estimate shows that $\Tr M_2$ is bounded on every metric
		ball. Since $\Tr M_2$ is proper, closed metric balls are compact, so $G$
		is complete.
		
		To prove (\ref{eqn:vortex-size}), it suffices by compactness to consider
		$R=(\sum_a|z_a|^2)^{1/2}\geq1$. Consider the path
		$q_t\in\mathcal{M}_Q$, $R^{-1}\leq t\leq1$, obtained by scaling the zeros
		of $q$ by $t$.
		The complex structure in polynomial coordinates gives
		$\dot q_t=-t^{-1}IK(q_t)$, so (\ref{eqn:rotation-moment}) and
		(\ref{eqn:planar-moment}) give
		\[
		|\dot q_t|_G\leq t^{-1}\sqrt{\Tr M_2(q_t)}
		\leq C_QR.
		\]
		Since $q_{1/R}$ lies in a fixed compact set and $q_1=q$, integration along
		the path yields $d_G(q,q_0)\leq C_QR$. Combining this bound with the moment
		estimate (\ref{eqn:planar-moment}) proves (\ref{eqn:vortex-size}).
	\end{proof}

	\begin{rmk}
		For widely separated vortex centers, the moduli metric is asymptotically
		Euclidean by the localization estimates in \cite[Section 2.a, Parts 4--5]{TaubesECHII}
		(see also \cite{MantonSpeight}):
		\[
		G=(1+o(1))\pi\sum_a|dz_a|^2
		\qquad\text{as }\min_{a\ne b}|z_a-z_b|\to\infty.
		\]
	\end{rmk}

	\begin{lem}[Hessian of the second moment]\label{lem:moment-hessian}
		Suppose $(\dot\phi,\dot a)$ is the horizontal
		representative of $\xi\in T_q\mathcal{M}_Q$ at $q=[(\phi,a)]$, and let $f$ be the solution of
		\[
		(-\Lap+|\phi|^2)f=1-|\phi|^2,
		\qquad f(z)\to0\quad\text{as }|z|\to\infty.
		\]
		Then $f\geq0$ and
		\begin{equation}\label{eqn:moment-hessian}
			\begin{aligned}
				\operatorname{Hess}_G(\Tr M_2)_q(\xi,\xi)
				&=(i\partial\bar\partial\Tr M_2)_q(\xi,I\xi)\\
				&=-2(\mathcal{L}_{IK}G)_q(\xi,\xi)
				=4\int_\C (1+f)|\dot\phi|^2.
			\end{aligned}
		\end{equation}
		In particular, the Hessian of $\Tr M_2$ is strictly positive definite.
	\end{lem}
	
	\begin{proof}
		Scalar elliptic theory and Prop.~\ref{prop:vortex-decay} give a unique
		smooth solution, with $f$ and its spatial and moduli derivatives
		decaying exponentially. Since $|\phi|\leq1$, the maximum principle
		gives $f\geq0$.
		
		Let $X=z^1\partial_1+z^2\partial_2$ and
		$Y=-z^2\partial_1+z^1\partial_2$. The rotation vector field $K$ lifts to
		$(-D_Y\phi,-\iota_YF_a)$, which satisfies
		\[
		-d^*(-\iota_YF_a)+\operatorname{Im}(\bar\phi(-D_Y\phi))
		=|\phi|^2-1.
		\]
		Adding the infinitesimal gauge transformation
		$(if\phi,-df)$ therefore makes this lift horizontal.
		Since $D_Y\phi=iD_X\phi$, the  horizontal representative of $IK$ is
		\[
		\left(D_X\phi-f\phi,\ \iota_XF_a-*df\right).
		\]
		
		Differentiating this lift in the direction $(\dot\phi,\dot a)$ gives
		\[
		\left(D_X\dot\phi+i\dot a(X)\phi-f\dot\phi-\xi(f)\phi,
		\ \iota_Xd\dot a-*d(\xi(f))\right),
		\]
		where $\xi(f)$ denotes the derivative of $f$ in the moduli direction $\xi$.
		Since $G$ is induced by the $L^2$ inner product, pairing this derivative
		with $(\dot\phi,\dot a)$ computes $\frac12(\mathcal{L}_{IK}G)_q(\xi,\xi)$.
		Integrating by parts, we obtain
		\[
		\begin{aligned}
			\frac12(\mathcal{L}_{IK}G)_q(\xi,\xi)
			&=\int_\C\Bigl(
			\operatorname{Re}\bigl(\overline{\dot\phi}(D_X\dot\phi+i\dot a(X)\phi
			-f\dot\phi-\xi(f)\phi)\bigr)\\
			&\hspace{4em}
			+\langle\iota_Xd\dot a-*d(\xi(f)),\dot a\rangle\Bigr)\\
			&=\int_\C\left(-f|\dot\phi|^2+\frac12X(|\dot\phi|^2)
			+\langle\mathcal{L}_X\dot a,\dot a\rangle\right)\\
			&=\int_\C\left(-f|\dot\phi|^2
			+\frac12X(|\dot\phi|^2+|\dot a|^2)+|\dot a|^2\right)\\
			&=-\int_\C (1+f)|\dot\phi|^2.
		\end{aligned}
		\]
		Here the terms containing $\xi(f)$ cancel by
		$*d\dot a=\operatorname{Re}(\bar\phi\dot\phi)$. The gauge condition
		$d^*\dot a=\operatorname{Im}(\bar\phi\dot\phi)$ and Cartan's formula give
		\[
		\int_\C\bigl(\operatorname{Re}(\overline{\dot\phi}\,i\dot a(X)\phi)
		+\langle\iota_Xd\dot a,\dot a\rangle\bigr)
		=\int_\C\langle d(\dot a(X))+\iota_Xd\dot a,\dot a\rangle
		=\int_\C\langle\mathcal{L}_X\dot a,\dot a\rangle=0.
		\]
		The last two equalities in the Lie derivative computation use
		$\operatorname{div}X=2$ and
		$\mathcal{L}_X\dot a=\nabla_X\dot a+\dot a$.
		
		By (\ref{eqn:rotation-moment}),
		$\operatorname{grad}_G\Tr M_2=-4IK$, so
		$\operatorname{Hess}_G\Tr M_2=-2\mathcal{L}_{IK}G$.
		The formula above is unchanged when $(\dot\phi,\dot a)$ is replaced by
		$(i\dot\phi,*\dot a)$, hence the Hessian is $I$-invariant and agrees with
		the complex Hessian as in (\ref{eqn:moment-hessian}). If $\dot\phi=0$,
		the linearized vortex equation forces $\dot a=0$ away from the
		zeros of $\phi$, and hence everywhere. Since $f\geq0$, the Hessian
		is positive definite.
	\end{proof}

	The following consequence will be useful to construct $L^\infty$ approximations for $W^{1,2}$-sections into the vortex moduli bundle.

	\begin{cor}[Retraction onto moment sublevels]\label{cor:moment-retraction}
		For every $R>4\pi Q^2$, there is an $S^1$-equivariant
		$1$-Lipschitz retraction $r_R$ from $\mathcal{M}_Q$ onto the compact
		sublevel set $\{\Tr M_2\leq R\}$. It preserves the centered moduli
		space and satisfies
		\[
		\Tr M_2(r_R(q))=\min\{\Tr M_2(q),R\}
		\qquad(q\in\mathcal{M}_Q).
		\]
	\end{cor}

	\begin{proof}
		Define $r_R$ to fix $\{\Tr M_2\leq R\}$ pointwise and to send each
		exterior point along the downward gradient flow of $\Tr M_2$ until
		it reaches $\{\Tr M_2=R\}$.
		The trajectories follow inward dilation towards $q_0$, so every
		exterior point reaches the boundary in finite time.
		By (\ref{eqn:moment-hessian}), the flow contracts distances.
		At an exterior point, the differential of $r_R$ is the flow differential
		followed by orthogonal projection onto the tangent space of the level set.
		Hence $r_R$ is $1$-Lipschitz. The   construction commutes with rotations
		and preserves centered divisors. Its image is compact by properness of $\Tr M_2$.
	\end{proof}

	\subsection{The universal family and its connection}
	\label{sect:universal-family-and-connection}

	The \emph{universal family} consists of a Hermitian line bundle over
	$\C\times\mathcal{M}_Q$, with a Higgs section and connection whose
	restriction to $\C\times\{q\}$ represents $q$
	\cite[Section 2.1]{BaptistaMetric}. Choose the smooth representatives
	$(\phi_q,a_q)$ of Prop.~\ref{prop:vortex-decay}.
	
	In real local coordinates $q^\mu$, its connection form is
	\[
	a_q+\chi_\mu(z;q)\,dq^\mu,
	\]
	where $\chi_\mu$ is chosen so that the covariant Higgs derivative and
	mixed curvature
	\[
	\left(D_\mu\phi_q,F_{\mu\alpha}\,dz^\alpha\right)=
	\left(\partial_\mu\phi_q+i\chi_\mu\phi_q,
	\partial_\mu a_q-d_z\chi_\mu\right)
	\]
	form the horizontal lift of $\partial/\partial q^\mu$
	\cite[Thm. 5]{Geevechi-Jerrard}, namely the representative orthogonal in
	$L^2$ to the tangent space of the gauge orbit through $(\phi_q,a_q)$.
	Thus, by the definition of $G$,
	\[
	G_{\mu\nu}(q)=\int_\C\left(
	\operatorname{Re}(\overline{D_\mu\phi_q}\,D_\nu\phi_q)
	+\sum_{\alpha=1}^2F_{\mu\alpha}F_{\nu\alpha}\right)
	\,d\mathcal{L}^2(z).
	\]
	Under a change of representatives by $e^{i\lambda(z,q)}$, the local
	connection form changes by $-d\lambda$, so these local expressions
	define a connection on the universal line bundle.

	\begin{lem}\label{lem:universal-connection-properties}
		In the trivialization defined by $(\phi_q,a_q)$, the $S^1$-action on 
		$\C$ and $\mathcal{M}_Q$ lifts to the universal line bundle as
		\[
		e^{it}\cdot(z,q,\xi)=(e^{it}z,e^{it}\cdot q,e^{iQt}\xi),
		\qquad \xi\in\C.
		\]
		This action has weight $Q$ and preserves the universal connection.
		
		The curvature components with both indices in the moduli directions satisfy
		\begin{equation}\label{eqn:universal-moduli-curvature}
			\int_\C\sum_{\mu<\nu}
			|\partial_\mu\chi_\nu-\partial_\nu\chi_\mu|^2\,d\mathcal{L}^2(z)\leq C.
		\end{equation}
		Here $C$ is uniform for $q$ in compact subsets of a fixed coordinate chart.
	\end{lem}
	
	\begin{proof}
		The normalization in Prop.~\ref{prop:vortex-decay} and uniqueness imply
		\[
		\phi_{e^{it}\cdot q}(e^{it}z)=e^{iQt}\phi_q(z).
		\]
		This identity determines the lift on the line bundle. Rotations preserve
		$L^2$ orthogonality to gauge orbits, hence the horizontal lifts defining
		the universal connection. The lifted action therefore preserves this connection.
		
		In the unit frame $\phi_q/|\phi_q|$ near infinity, the connection
		coefficients and their first spatial and moduli derivatives decay
		exponentially, uniformly for $q$ in compact subsets of $\mathcal{M}_Q$,
		by Prop.~\ref{prop:vortex-decay} and \cite[Lem. 4]{Geevechi-Jerrard}.
		Together with interior regularity, this shows (\ref{eqn:universal-moduli-curvature}).
	\end{proof}


	\subsection{Quantitative stability and local geometry}\label{sect:quantitative-stability-and-local-geometry}

	We first construct uniform local charts on $\mathcal{M}_Q$, then combine
	them with quantitative stability to select a unique nearby vortex
	modulo gauge. The constants are \emph{uniform for all vortices},
	including when the centers separate or collide.
	For a vortex $q=[(\phi,a)]$, define the $H^k_q$ norm of
	$\xi=(\dot\phi,\dot a)$ using covariant derivatives $D_a$ of $\dot\phi$
	and ordinary derivatives of $\dot a$. In particular,
	\[
	\norm{\xi}_{H^1_q}^2
	=\norm{\dot\phi}_2^2+\norm{D_a\dot\phi}_2^2+\norm{\dot a}_{H^1}^2.
	\]
	This norm is invariant under simultaneous gauge transformations of
	$(\phi,a)$ and $\xi$.
	The differential of the gauge group action at $(\phi,a)$ and its
	$L^2$ adjoint are
	\[
	d_q\chi=(i\chi\phi,-d\chi),\qquad
	d_q^*(\dot\phi,\dot a)=\operatorname{Im}(\bar\phi\dot\phi)-d^*\dot a.
	\]
	
	Recall that $d_G$ is the Riemannian distance on $\mathcal{M}_Q$ induced by $G$.


	\begin{lem}[Uniform local coordinates {\cite[Section 2.a, Parts 6-8]{TaubesECHII}}]\label{lem:uniform-local-coordinates}
		There is a radius $r_Q>0$, depending only on $Q$, such that
		every $q=[(\phi,a)]\in\mathcal{M}_Q$ has a neighbourhood smoothly parametrized by
		\[
		\xi\longmapsto[(\phi,a)+v(\xi)],\qquad
		\xi\in T_q\mathcal{M}_Q,\quad \norm{\xi}_2<r_Q,
		\]
		with $d_q^*v(\xi)=0$,
		$v(\xi)=\xi+O_Q(\norm{\xi}_2^2)$, and
		$Dv(\xi)[h]=h+O_Q(\norm{\xi}_2\norm{h}_2)$ in $H^2_q$.
		The image of this parametrization contains a $d_G$-ball centered at $q$
		whose radius depends only on $Q$. The pullback of $G$ is uniformly
		equivalent to the $L^2$ metric on
		$T_q\mathcal{M}_Q$.
	\end{lem}
	
	\begin{proof}
		The key input is a uniformly bounded inverse for the linearized
		equations on the orthogonal complement of their kernel.
		We recall Taubes's construction and the estimates needed below.
		Fix $q=[(\phi,a)]$, and let $L=L_q$ be the linearized vortex operator
		including the gauge fixing condition $d_q^*\xi=0$. Identifying
		$\dot a=\dot a_1\,dz^1+\dot a_2\,dz^2$ with $\dot a_1+i\dot a_2$,
		we have
		\begin{equation}\label{eqn:vortex-linear-factorization}
			\begin{gathered}
				L=\begin{pmatrix}D_1+iD_2&i\phi\\
					\bar\phi&i(\partial_1-i\partial_2)\end{pmatrix},\\
				LL^*=\begin{pmatrix}
					-\sum_{\alpha=1}^2D_\alpha D_\alpha+(1+|\phi|^2)/2&0\\0&-\Lap+|\phi|^2
				\end{pmatrix}.
			\end{gathered}
		\end{equation}
		The kernel of $L_q$ consists of the horizontal lifts of tangent vectors
		in $T_q\mathcal{M}_Q$ at $(\phi,a)$.
		Taubes proved the coercivity estimates \cite[(2-8)]{TaubesECHII}
		\[
		\norm{\zeta}_{H^1_q}\leq C_Q\norm{L^*\zeta}_2,\qquad
		\norm{\xi}_{H^1_q}\leq C_Q\norm{L\xi}_2\quad(\xi\perp\Ker L),
		\]
		with constants independent of the vortex.
		The first coercivity estimate makes $LL^*$ invertible, while
		$R=L^*(LL^*)^{-1}$ satisfies $LRf=f$ and $Rf\perp\Ker L$.
		The second estimate therefore bounds the operator norm of $R$, and
		elliptic regularity controls the next derivative:
		\[
		\norm{Rf}_{H^1_q}\leq C_Q\norm{f}_2,\qquad
		\norm{Rf}_{H^2_q}\leq C_Q\norm{f}_{H^1_q},
		\]
		with $C_Q$ independent of $q$. The same estimates also imply
        \begin{equation}
            \label{eq:higher-regularity-linearized}
            \norm{\xi}_{H^2_q}\leq C_Q\norm{\xi}_2
            \qquad \text{for } \xi\in\Ker L.
        \end{equation}
		
		Taubes's chart is represented by $(\phi,a)+v(\xi)$ with
		$d_q^*v(\xi)=0$, where
		\[
		v(\xi)=\xi+w(\xi),\qquad w(\xi)\perp\Ker L,\qquad
		v(\xi)+RN(v(\xi))=\xi,
		\]
		and $N(\dot\phi,\dot a)=(i\dot a\dot\phi,|\dot\phi|^2/2)$.
		Since $RN$ is quadratic on both $H^1_q$ and $H^2_q$, with bounds
		depending only on $Q$, the implicit function theorem provides $v(\xi)$
		for $\xi$ in a ball of uniform radius in $\Ker L$. The resulting
		$H^2_q$ solution is unique among small $H^1_q$ solutions for each
		fixed $\xi$.
		Since $w(0)=Dw(0)=0$, we get the expansion for $v(\xi)$.
		Elliptic regularity gives uniform bounds on higher derivatives on a
		smaller fixed ball.
		Consequently, every vortex $(\phi,a)+v$ with $d_q^*v=0$ and
		sufficiently small $\norm{v}_{H^1_q}$ lies in this chart.
		
		Gauge fixing relies on the uniform coercivity of
		$d_q^*d_q=-\Lap+|\phi|^2$:
		\begin{equation}
			\norm{f}_{H^1}^2\leq C_Q\norm{d_qf}_2^2.
			\label{eqn:vortex-scalar-gap}
		\end{equation}
		This estimate and the implicit function theorem provide a unique small
		gauge transformation imposing $d_q^*v=0$ on any pair sufficiently
		close to $(\phi,a)$ in $H^1_q$. Suppose a gauge transformation $g$
		takes one such representative $(\phi,a)+v_1$ to another, $(\phi,a)+v_2$.
		The transformation laws for the section and connection, together with
		(\ref{eqn:vortex-scalar-gap}), imply
		\begin{equation}
			\norm{g-1}_{H^2}\leq C_Q\left(\norm{v_1}_{H^1_q}+\norm{v_2}_{H^1_q}\right).
			\label{eqn:nearby-gauge-control}
		\end{equation}
		Thus $g=e^{i\chi}$ with $\chi$ small in $H^2$.
		Uniqueness of the small gauge transformation implies $v_1=v_2$, so
		distinct points in the chart represent distinct gauge equivalence classes.
		
		The coefficients of $G$ in these coordinates are the $L^2$ inner products
		of the horizontal projections of the derivatives of $(\phi,a)+v(\xi)$
		with respect to the chart coordinates.
		For $\norm{\xi}_2<r$, replacing $(\phi,a)$ by $(\phi,a)+v(\xi)$
		changes $d_q^*$ by $O_Q(r)$ in operator norm.
		Since $d_q^*Dv(\xi)[h]=0$, the coercivity estimate
		(\ref{eqn:vortex-scalar-gap}) bounds the $L^2$ distance from
		$Dv(\xi)[h]$ to its horizontal projection by $C_Qr\norm{h}_2$. Together with
		$Dv=I+O_Q(r)$, this shows that the pullback of the metric tensor $G$
		differs from the $L^2$ inner product by $O_Q(r)$ in operator norm.
		
		The uniform metric comparison shows that the chart images contain metric
		balls of a fixed radius. The uniform bounds on the metric coefficients and
		their derivatives then imply that $(\mathcal{M}_Q,G)$ has bounded geometry.
	\end{proof}

	Within the space of degree $Q$ pairs, a uniform covariant $H^1$
	neighbourhood of the vortices is a set of the form
	\[
	\left\{(u,A):
	\inf_{\substack{q\in\mathcal{M}_Q\\g\in C^\infty(\C,S^1)}}
	\norm{g\cdot(u,A)-(\phi_q,a_q)}_{H^1_q}<r\right\},
	\]
	where $r>0$ is fixed and $(\phi_q,a_q)$ represents $q$.


	\begin{thm}[Quantitative stability and gauge equivariant projection map]
		\label{thm:quantitative-stability-and-projection}
		Every pair in a uniform covariant $H^1$ neighbourhood of the
		degree $Q$ vortices admits, after a gauge transformation, a decomposition
		\[
		(u,A)=(\phi,a)+\xi,\qquad q=[(\phi,a)]\in\mathcal{M}_Q,\qquad
		d_q^*\xi=0,\qquad \xi\perp\Ker L_q.
		\]
		For a sufficiently small $r_Q>0$ depending only on $Q$, any two such
		decompositions satisfying $\norm{\xi}_{H^1_q}<r_Q$ differ by a
		simultaneous gauge transformation. Moreover,
		\[
		c_Q\norm{\xi}_{H^1_q}^2
		\leq E_1(u,A)-2\pi Q\leq C_Q\norm{\xi}_{H^1_q}^2.
		\]
		The map $P(u,A)=q$ is smooth, gauge invariant and $S^1$ equivariant,
		with $P(\phi,a)=[(\phi,a)]$ for every vortex.
		Conversely, every smooth degree $Q$ pair with compactly supported energy
		density, $|u|\leq1$, and sufficiently small energy excess belongs to
		a neighbourhood of this form, with threshold depending only on $Q$.
	\end{thm}
	
	\begin{proof}
		\emph{Step 1. Construction of the projection.}
		Fix a reference vortex $q_0=[(\phi_0,a_0)]$ and its chart from
		Lem.~\ref{lem:uniform-local-coordinates}. Given $(u,A)$ near $(\phi_0,a_0)$, we solve
		for $(\chi,q)\in H^2\times\mathcal{M}_Q$ near $(0,q_0)$ by the
		implicit function theorem, writing $q=[(\phi,a)]$:
		\begin{equation}
			e^{i\chi}\cdot (u,A)=(\phi,a)+\xi,\qquad
			d_q^*\xi=0,\qquad \xi\perp\Ker L_q.
			\label{eqn:vortex-projection-orthogonality}
		\end{equation}
		We shall linearise around
		$(u,A)=(\phi_0,a_0)$, where 
		$(\chi,q)=(0,q_0)$ and $\xi=0$.
		Represent a variation of $q$ by its horizontal lift $h\in\Ker L_{q_0}$.
		With $(u,A)$ fixed, differentiating
		$\xi=e^{i\chi}\cdot(u,A)-(\phi,a)$ in the direction $(\dot\chi,h)$ gives
		$\dot\xi=d_{q_0}\dot\chi-h$.
		The linearised operator is
		\[
		\begin{pmatrix}
			-\Lap+|\phi_0|^2 & 0\\
			0 & -\mathrm{Id}
		\end{pmatrix}
		\quad\colon H^2\oplus\Ker L_{q_0}\longrightarrow L^2\oplus\Ker L_{q_0}.
		\]
		The coercivity estimate (\ref{eqn:vortex-scalar-gap}) and elliptic
		regularity give
		\[
		\norm{\dot\chi}_{H^2}\leq C_Q\norm{(-\Lap+|\phi_0|^2)\dot\chi}_2.
		\]
		Thus the linearized system has a uniformly bounded inverse.
		The equations depend smoothly on $(u,A,\chi,q)$, with derivative bounds
		uniform in $q_0$ by Sobolev multiplication and Lem.~\ref{lem:uniform-local-coordinates}.
		The implicit function
		theorem therefore yields a unique solution $(\chi,q)$ near $(0,q_0)$,
		depending smoothly on $(u,A)$, for data in an $H^1_{q_0}$ neighbourhood
		of $(\phi_0,a_0)$ whose radius depends only on $Q$.
		
		To show that the local projections agree, we first compare their vortex
		representatives in the same covariant $H^1$ norm. Consider two decompositions
		$g_j\cdot(u,A)=(\phi_j,a_j)+(\dot\phi_j,\dot a_j)$, $j=1,2$.
		Applying $g_j^{-1}$ gives
		\[
		(u,A)=g_j^{-1}\cdot(\phi_j,a_j)
		+(g_j^{-1}\dot\phi_j,\dot a_j).
		\]
		We keep the same notation for the transformed pairs, and set
		$q_j=[(\phi_j,a_j)]$ and
		$\xi_j=(\dot\phi_j,\dot a_j)$. Then
		$a_2-a_1=\dot a_1-\dot a_2$ is small in $H^1$.
		To estimate the pair $(\dot\phi_2,\dot a_2)$ in $H^1_{q_1}$, we write
		$D_{a_1}\dot\phi_2=D_{a_2}\dot\phi_2+i(a_1-a_2)\dot\phi_2$.
		Sobolev embedding gives
		\[
		\norm{\xi_2}_{H^1_{q_1}}
		\leq\bigl(1+C\norm{a_2-a_1}_{H^1}\bigr)
		\norm{\xi_2}_{H^1_{q_2}}.
		\]
		Since both decompositions have LHS $(u,A)$, it follows that
		\[
		\begin{aligned}
			\norm{(\phi_2-\phi_1,a_2-a_1)}_{H^1_{q_1}}
			&=\norm{\xi_1-\xi_2}_{H^1_{q_1}}\\
			&\leq C\bigl(\norm{\xi_1}_{H^1_{q_1}}
			+\norm{\xi_2}_{H^1_{q_2}}\bigr).
		\end{aligned}
		\]
		Thus the two vortex representatives are close in
		$H^1_{q_1}$. By another auxiliary gauge transformation of $(\phi_2,a_2)$,
		we can impose $d_{q_1}^*(\phi_2-\phi_1,a_2-a_1)=0$.
		Lemma~\ref{lem:uniform-local-coordinates} then shows that both representatives
		lie in the chart centered at $q_1$.
		By (\ref{eqn:nearby-gauge-control}), a gauge relating two such
		representatives is $e^{i\chi}$ with $\chi$ small in $H^2$.
		Uniqueness in (\ref{eqn:vortex-projection-orthogonality})
		shows that the two decompositions differ only by a simultaneous gauge
		transformation. Hence $P(u,A)=q$ is well defined.
		Gauge transformations and rotations carry the decomposition to one
		satisfying the same orthogonality conditions. Uniqueness therefore gives
		\[
		P(g\cdot(u,A))=P(u,A),\qquad
		P(R_{-t}^*u,R_{-t}^*A)=e^{it}\cdot P(u,A),
		\]
		for every gauge $g$ and rotation $R_t(z)=e^{it}z$.

		\emph{Step 2. The energy estimate.}
		The Bogomolny identity and $d_q^*\xi=0$ give
		\[
		E_1(u,A)-2\pi Q=\norm{L_q\xi+N(\xi)}_2^2,
		\qquad \norm{N(\xi)}_2\leq C_Q\norm{\xi}_{H^1_q}^2.
		\]
		Since $\xi\perp\Ker L_q$, the coercivity estimate recalled in the
		proof of Lem.~\ref{lem:uniform-local-coordinates} gives
		\[
		\begin{aligned}
			\sqrt{E_1(u,A)-2\pi Q}
			&\geq\norm{L_q\xi}_2-\norm{N(\xi)}_2\\
			&\geq c_Q\norm{\xi}_{H^1_q}-C_Q\norm{\xi}_{H^1_q}^2.
		\end{aligned}
		\]
		If $\norm{\xi}_{H^1_q}$ is sufficiently small depending only on $Q$,
		the RHS is at least $\tfrac12c_Q\norm{\xi}_{H^1_q}$.
		Squaring proves the lower energy bound.
		Boundedness of $L_q:H^1_q\to L^2$ and the estimate for $N(\xi)$
		also give $\norm{L_q\xi+N(\xi)}_2\leq C_Q\norm{\xi}_{H^1_q}$
		for such $\xi$, and squaring proves the upper bound.

		\emph{Step 3. Small energy excess implies proximity to a vortex.}
		For a smooth degree $Q$ pair with compactly supported energy density
		and sufficiently small $\mathcal{E}=E_1(u,A)-2\pi Q$,
		Zhao's quantitative stability estimate \cite[Cor. 1.2, equation (1.3)]{Zhao}
		provides a vortex $(\phi,a)$ such that, in suitable gauges,
		\begin{equation}
			\label{eqn:planar-stability-input}
			\norm{u-\phi}_2^2+\norm{A-a}_{H^1}^2\leq C_Q\mathcal{E}.
		\end{equation}
        To get the $H^1_a$ estimate, the missing term $\| D_a (u - \phi)\|_2$ is supplied by Lem.~\ref{lem:covariant-derivative-L2} below and \eqref{eqn:planar-stability-input}.
		Thus we have obtained
		\[
		\inf_{\substack{q\in\mathcal{M}_Q\\g\in C^\infty(\C,S^1)}}
		\norm{g\cdot(u,A)-(\phi_q,a_q)}_{H^1_q}^2
		\leq C_Q(E_1(u,A)-2\pi Q).
		\]
		Hence $(u,A)$ lies in the uniform covariant $H^1$ neighbourhood of the
		vortices when the energy excess is sufficiently small.
	\end{proof}

    \begin{lem}
        \label{lem:covariant-derivative-L2}
        Let $(\phi, a)$ be a degree $Q$ vortex on $\C$ and $(u, A)$ a smooth degree $Q$ pair with finite energy and $|u| \leq 1$. If $\|u - \phi\|_2 + \|A - a\|_2 < \infty$, then
        \[
            \norm{D_a(u - \phi)}_2^2 \leq C \left( E_1(u,A) - 2\pi Q + \norm{u - \phi}_2^2 + \norm{A - a}_2^2 \right).
        \]
    \end{lem}
    \begin{proof}
        Write
		$\dot\phi=u-\phi$, $\dot a=A-a$. The first vortex equation gives
		\[
		(D_{a,1}+iD_{a,2})\dot\phi
		=(D_{A,1}+iD_{A,2})u-i(\dot a_1+i\dot a_2)u.
		\]
		For $|u|\leq1$, this has squared $L^2$ norm bounded by $C_Q(E_1(u,A)-2\pi Q + \|\dot a\|_2^2)$. The Weitzenb\"ock identity and $-1/2\leq(F_a)_{12}\leq0$ then give
		\[
    		\norm{D_a\dot\phi}_2^2
    		=\norm{(D_{a,1}+iD_{a,2})\dot\phi}_2^2-\int(F_a)_{12}|\dot\phi|^2
    		\leq C_Q \left( E_1(u,A)-2\pi Q + \| \dot a \|_2^2 + \| \dot \phi \|_2^2 \right).
            \qedhere
		\]
    \end{proof}

	\begin{rmk}
		Halavati's earlier estimate \cite[Thm. 1.1]{Halavati} bounds
		$\norm{u-\phi}_2^2+\norm{F_A-F_a}_2^2$ by $C_Q\mathcal{E}$.
		The projection argument above requires $H^1$ control of
		$A-a$, which Zhao's estimate (\ref{eqn:planar-stability-input})
		provides. In both estimates, the constants depend only on $Q$.
	\end{rmk}

	The \emph{vorticity $2$-form} of a planar pair is
	\[
	J(u,A)=-F_A+d\operatorname{Im}(\bar uD_Au)
	=J_\perp\,dz^1\wedge dz^2.
	\]
	The Bogomolny identity implies $e_1-J_\perp\geq0$, with equality
	for vortices. 

	\begin{cor}[Quantitative stability of moments of the vorticity $2$-form]\label{cor:vorticity-moments}
		Let $(u,A)$ be a smooth degree $Q$ pair on $\C$ with compactly
		supported energy density, $|u|\leq1$, and sufficiently small
		$\mathcal{E}=E_1(u,A)-2\pi Q$. For $q=P(u,A)$,
		\begin{equation}
			\left|\int z\otimes z\,J_\perp-M_2(q)\right|
			\leq C_Q\left(\sqrt{\mathcal{E}\int|z|^2e_1}+\mathcal{E}\right).
			\label{eqn:projected-current-moment}
		\end{equation}
		For every $\psi\in C_c^\infty(\C)$,
		\begin{equation}
			\left|\int\psi\,(J_\perp-J_\perp(q))\right|
			\leq C_Q\norm{d\psi}_\infty\sqrt{\mathcal{E}}.
			\label{eqn:projected-vorticity-test}
		\end{equation}
	\end{cor}
	
	\begin{proof}
		By Thm.~\ref{thm:quantitative-stability-and-projection}, we can write
		$(u,A)=(\phi,a)+\xi$, with $\xi=(\dot\phi,\dot a)$,
		$\xi\perp\Ker L$, $d_q^*\xi=0$, and
		$\norm{\xi}_{H^1_q}\leq C_Q\sqrt{\mathcal{E}}$.
		Since $\xi\perp\Ker L$, the coercivity estimate for $L^*$
		recalled in the proof of Lem.~\ref{lem:uniform-local-coordinates} provides an auxiliary pair
		$\zeta$ satisfying $L^*\zeta=\xi$ and
		$\norm{\zeta}_{H^1_q}\leq C_Q\norm{\xi}_2$.
		For a bounded smooth real weight $w$ with bounded gradient, the same
		coercivity estimate and the product rule imply
		\[
		\norm{w\zeta}_{H^1_q}
		\leq C_Q\left(\norm{w\xi}_2+\norm{dw}_\infty\sqrt{\mathcal{E}}\right).
		\]
		Using $|L\xi+N(\xi)|^2=e_1-J_\perp$ and
		$|N(\xi)|\leq C|\xi|^2$, we integrate by parts to obtain
		\[
		\begin{aligned}
			\int w^2|\xi|^2
			&=\int\langle L(w^2\xi),\zeta\rangle\\
			&\leq\int w^2\sqrt{e_1-J_\perp}\,|\zeta|
			+C\int w^2|\xi|^2|\zeta|
			+C\int |w|\,|dw|\,|\xi|\,|\zeta|.
		\end{aligned}
		\]
		Cauchy-Schwarz bounds the first and third terms by
		\[
		\sqrt{\int w^2(e_1-J_\perp)}\,\norm{w\zeta}_2
		\qquad\text{and}\qquad
		C\norm{dw}_\infty\norm{w\xi}_2\norm{\zeta}_2,
		\]
		respectively. The middle term is bounded by
		\[
		\begin{aligned}
			\int w^2|\xi|^2|\zeta|
			&\leq\norm{\xi}_4\norm{w\xi}_2\norm{w\zeta}_4\\
			&\leq C\norm{\xi}_{H^1_q}\norm{w\xi}_2\norm{w\zeta}_{H^1_q}\\
			&\leq C_Q\sqrt{\mathcal{E}}\,\norm{w\xi}_2
			\left(\norm{w\xi}_2+\norm{dw}_\infty\sqrt{\mathcal{E}}\right).
		\end{aligned}
		\]
		Combining these bounds and absorbing the term
		$C_Q\sqrt{\mathcal{E}}\,\norm{w\xi}_2^2$ when $\mathcal{E}$ is small, we deduce
		\[
		\norm{w\xi}_2\leq C_Q\left(
		\sqrt{\int w^2(e_1-J_\perp)}
		+\norm{dw}_\infty\sqrt{\mathcal{E}}\right).
		\]
		Choose bounded smooth weights $w_j$ with $0\leq w_j\leq|z|$,
		$w_j\to|z|$ pointwise and $\norm{dw_j}_\infty\leq1$.
		Applying the preceding estimate to $w_j$ and using Fatou's lemma gives
		\begin{equation}\label{eqn:weighted-normal-remainder}
			\norm{|z|\xi}_2\leq C_Q\left(
			\sqrt{\int|z|^2(e_1-J_\perp)}+\sqrt{\mathcal{E}}\right).
		\end{equation}
		
		A direct computation shows that $J(u,A)-J(q)=d\beta$, where
		\[
		\beta=\operatorname{Im}\left(\overline{\dot\phi}(D_A u+D_a\phi)\right)
		-(1-\operatorname{Re}(\bar\phi u))\dot a.
		\]
		To estimate $\int|z|\,|\beta|$, write
		\[
		1-\operatorname{Re}(\bar\phi u)
		=\frac{1}{2}(1-|u|^2)+\frac{1}{2}(1-|\phi|^2)+\frac{1}{2}|\dot\phi|^2.
		\]
		For example, Cauchy-Schwarz gives
		\[
		\int|z|\,|\dot\phi|\,|D_Au|
		\leq\norm{\dot\phi}_2\left(\int|z|^2|D_Au|^2\right)^{1/2}
		\leq C_Q\sqrt{\mathcal{E}}\left(\int|z|^2e_1\right)^{1/2}.
		\]
		The terms
		\[
		\int|z|\,|\dot\phi|\,|D_a\phi|,\qquad
		\int|z|\,(1-|u|^2)|\dot a|,\qquad
		\int|z|\,(1-|\phi|^2)|\dot a|
		\]
		can be estimated similarly, using
		$\int|z|^2e_1(\phi,a)=\Tr M_2(q)$.
		For the remaining cubic term,
		H\"older's inequality, (\ref{eqn:weighted-normal-remainder}) and
		$e_1-J_\perp\leq2e_1$ give
		\[
		\int|z|\,|\dot\phi|^2|\dot a|
		\leq\norm{\dot\phi}_4\norm{\dot a}_4\norm{|z|\dot\phi}_2
		\leq C_Q\mathcal{E}\left(\sqrt{\int|z|^2e_1}+\sqrt{\mathcal{E}}\right).
		\]
		Integrating by parts against $z\otimes z$, we therefore obtain
		\[
		\begin{aligned}
			\left|\int z\otimes z\,J_\perp-M_2(q)\right|
			&\leq C\int|z|\,|\beta|\\
			&\leq C_Q\sqrt{\mathcal{E}}
			\left(\sqrt{\int|z|^2e_1}+\sqrt{\Tr M_2(q)}\right)+C_Q\mathcal{E}.
		\end{aligned}
		\]
		Taking the trace and applying $|J_\perp|\leq e_1$ yields
		$\sqrt{\Tr M_2(q)}\leq\sqrt{\int|z|^2e_1}+C_Q\sqrt{\mathcal{E}}$.
		Substituting this bound into the preceding inequality proves
		(\ref{eqn:projected-current-moment}).
		Applying the same estimates without the factor $|z|$, and using
		$E_1(u,A)=2\pi Q+\mathcal{E}$ and $E_1(q)=2\pi Q$, gives
		$\int|\beta|\leq C_Q\sqrt{\mathcal{E}}$.
		Finally, testing $J(u,A)-J(q)=d\beta$ against $\psi$ and integrating
		by parts bounds the LHS of (\ref{eqn:projected-vorticity-test}) by
		$\norm{d\psi}_\infty\int|\beta|$, which proves the estimate.
	\end{proof}

	Define the gauge invariant distance for degree $Q$ pairs on $\C$,
	\[
	d_2\left((u,A),(u',A')\right)
	=\inf_g\left(\norm{u-gu'}_2^2+
	\norm{A-A'-ig^{-1}dg}_2^2\right)^{1/2},
	\]
	where $g$ ranges over smooth circle valued gauges. Restricted to the vortices, this essentially agrees with the Riemannian distance $d_G$ on the moduli space, at short distance scales.

	\begin{cor}[Comparison of distances]\label{cor:gauge-metric-comparison}
		There are constants depending only on $Q$ such that, for vortices
		$p,q$ with $d_2(p,q)$ sufficiently small,
		the Riemannian distance $d_G$ on $\mathcal{M}_Q$ satisfies
		\[
		d_2(p,q)\leq d_G(p,q)
		\leq(1+C_Qd_2(p,q))d_2(p,q).
		\]
	\end{cor}
	
	\begin{proof}
		The inequality $d_2\leq d_G$ follows by horizontally lifting paths.
		For the reverse bound, fix representatives with finite $L^2$
		difference. We minimize
		$\norm{g\cdot(\phi_q,a_q)-(\phi_p,a_p)}_2^2$ over gauges
		$g:\C\to S^1$. The bound on $g-1$ in $H^1$ supplied by
		(\ref{eqn:vortex-scalar-gap}) and the standard weak compactness
		argument yield a minimizing gauge $g$;
		cf.~\cite[proof of Lem. 4.2.4]{Donaldson-Kronheimer}.
		Its Euler-Lagrange equation is
		\[
		d^*(a_q-a_p+ig^{-1}dg)=\operatorname{Im}(\bar\phi_p g\phi_q).
		\]
		Elliptic regularity makes $g$ smooth. Replace $(\phi_q,a_q)$ by
		$g\cdot(\phi_q,a_q)$ and write
		$\xi=(\dot\phi,\dot a)=(\phi_q-\phi_p,a_q-a_p)$, so that
		$\norm{\xi}_2=\delta=d_2(p,q)$.
		
		The gauge equation now reads $d_p^*\xi=0$.
		Subtracting the vortex equations gives, in the notation of
		(\ref{eqn:vortex-linear-factorization}),
		\[
		L_p\xi=-\left(i(\dot a_1+i\dot a_2)\dot\phi,
		\tfrac12|\dot\phi|^2\right).
		\]
		Since $|\dot\phi|\leq2$, the elliptic estimate for $L_p$ yields
		\[
		\norm{\xi}_{H^1_p}
		\leq C_Q\bigl(\norm{L_p\xi}_2+\norm{\xi}_2\bigr)
		\leq C_Q\delta.
		\]
		For small $\delta$, $q$ lies in the chart of
		Lem.~\ref{lem:uniform-local-coordinates} centered at $p$. Its coordinate is the
		$L^2$ projection of $\xi$ onto $\Ker L_p$, and hence has norm at most
		$\delta$. The metric estimate along the radial segment then gives
		$d_G(p,q)\leq\delta+C_Q\delta^2$.
	\end{proof}

	\section{Background on abelian Higgs minimizers}\label{sect:background-on-abelian-higgs-minimizers}

	Pigati-Stern prove that the energy of critical points of the abelian Higgs
	functional concentrates in codimension two, with integer multiplicities,
	under a uniform bound for the total energy.
	Their compactness theorem also controls the curvature current and the
	Higgs sublevel sets.

	\begin{thm}[Pigati-Stern {\cite[Thm. 1.1]{Pigati-Stern}}]
		\label{thm:ps-compactness}
		Let $L\to(M^{m+2},g)$ be a Hermitian line bundle over a closed oriented
		Riemannian manifold. Suppose $\epsilon_j\downarrow0$ and
		$(u_j,A_j)$ are smooth critical points of $E_{\epsilon_j}$, with
		$\sup_j E_{\epsilon_j}(u_j,A_j)<\infty$. After passing to a subsequence,
		there are a stationary integral $m$-varifold $V$ and an integral
		$m$-cycle $T$ such that we have the weak convergence
		\[
		\frac{1}{2\pi}e_{\epsilon_j}(u_j,A_j)\,d\mathrm{Vol}_g
		\weakto\norm{V},
		\qquad
		-\frac{F_{A_j}}{2\pi}\weakto T,
		\qquad \norm{T}\leq\norm{V}.
		\]
		For every $0\leq c<1$, the sets $\{|u_j|\leq c\}$
		converge in Hausdorff distance to $\operatorname{spt}\norm{V}$.
	\end{thm}

	
	For global minimizers, the convergence theorem of
	Parise-Pigati-Stern identifies the limiting homology class and establishes
	equality of the two measures.

	\begin{thm}[Parise-Pigati-Stern
		{\cite[Thm. 1.2, Remark 1.3 and Cor. 1.4]{Parise-Pigati-Stern}}]
		\label{thm:pps-minimizers}
		
		Suppose $L$ is nontrivial and $(u_j,A_j)$ are global minimizers
		on $L$, with $\epsilon_j\downarrow0$. Their energies are uniformly
		bounded. For any subsequential limits $V,T$ as above,
		\[
		[T]=\text{PD}(c_1(L))\in H_m(M;\Z),
		\qquad \norm{V}=\norm{T},
		\]
		and $T$ minimizes mass in this integral homology class. The minimum
		energies converge to $2\pi\norm{T}(M)$.
	\end{thm}

	\begin{lem}[Exterior decay and extension]\label{lem:exterior-decay-and-extension}
		
		For a sequence of global minimizers of the abelian Higgs functional on $L$, satisfying (\ref{eqn:given-limit}) as $\epsilon\to 0$, we write  $Z_\epsilon=\{|u_\epsilon|\leq\frac{1}{2}\}$.
		There are
		$C,b>0$, independent of $\epsilon$ and $r\geq0$, such that
		\[
		\int_{\{\text{dist}(\,\cdot\,,Z_\epsilon)\geq r\}}e_\epsilon
		\leq C E_\epsilon e^{-br/\epsilon}.
		\]
		For any sufficiently small fixed tubular neighbourhood about $\Sigma_0$, the pair can be modified outside a smaller tubular neighbourhood to satisfy $|u|=1$ and $D_Au=0$ in the exterior region, with an error of $O(e^{-b/\epsilon})$ in the total variation of the energy. The restriction of the modified pair to each normal disk
        extends to a finite energy pair of degree $Q$ on the entire normal plane.
	\end{lem}
	
	\begin{proof}
		Pigati-Stern prove pointwise decay estimates for critical points, with
		additive $O(\epsilon^4)$ and $O(\epsilon)$ remainders for
		$1-|u|^2$ and $e_\epsilon$, respectively
		\cite[Prop. 5.3 and Cor. 5.4]{Pigati-Stern}. Here global minimality yields the exponential decay estimate without the error terms.
		By the maximum principle, $|u_\epsilon|\leq1$.
		On $M\setminus Z_\epsilon$, the Higgs field supplies the unit frame
		$s=u/|u|$. Write $u=\rho s$ and define the real $1$-form $A_s$
		by $D_As=iA_s s$. Then
		\[
		|D_Au|^2=|d\rho|^2+\rho^2|A_s|^2,
		\qquad F_A=dA_s.
		\]
		For a smooth cutoff $0\leq\chi\leq1$ supported away from
		$Z_\epsilon$, set
		\[
		u'=\left((1-\chi)\rho+\chi\right)s,
		\qquad D_{A'}=D_A-i\chi A_s.
		\]
		These fields agree with the original pair near $Z_\epsilon$, so
		they define a competitor on the same line bundle $L$. Where
		$\chi=1$, we have $u'=s$ and $D_{A'}s=0$, hence zero energy
		density. Since $\frac{1}{2}<\rho\leq1$, the energy density on the
		transition region is bounded by
		\[
		C e_\epsilon+C|d\chi|^2\left((1-\rho)^2+\epsilon^2|A_s|^2\right)
		\leq C\left(1+\epsilon^2|d\chi|^2\right)e_\epsilon.
		\]
		Choose $\chi=0$ at distances at most $r$ from $Z_\epsilon$
		and $\chi=1$ at distances at least $r+\epsilon$, with
		$|d\chi|\leq C/\epsilon$. The transition energy density is then at most
		$C e_\epsilon$, with $C>1$ fixed. Writing
		$H(r)=\int_{\{\text{dist}(\cdot,Z_\epsilon)\geq r\}}e_\epsilon$,
		the energy minimizing property implies
		\[
		H(r)\leq C\left(H(r)-H(r+\epsilon)\right),
		\qquad H(r+\epsilon)\leq(1-C^{-1})H(r).
		\]
		Iteration proves
		\begin{equation}
			\int_{\{\operatorname{dist}(\cdot,Z_\epsilon)\geq r\}}e_\epsilon
			\leq CE_\epsilon e^{-br/\epsilon}.
			\label{eqn:exterior-energy-decay}
		\end{equation}
		
		By the Hausdorff convergence in Thm.~\ref{thm:ps-compactness},
		$Z_\epsilon$ lies inside the smaller tubular neighbourhood for small $\epsilon$.
		We apply a fixed cutoff in the annulus between the two tubular neighbourhoods, with energy
		error $O(e^{-b/\epsilon})$ by (\ref{eqn:exterior-energy-decay}).
		In the frame $s$, the modified pair is $(1,0)$ near the outer boundary,
		so its constant extension over the rest of each normal plane contributes
		no energy.
		
		To determine the degree, trivialize the normal disk bundle over a connected
		coordinate neighbourhood $B\subset\Sigma_0$ as $B\times\Delta$.
		Choose a smooth unitary frame of $L$ on this product.
		On a fixed outer collar, $|u_\epsilon|>\frac{1}{2}$
		for small $\epsilon$, and $D_{A_\epsilon}u_\epsilon\to0$ in
		$L^2$ by (\ref{eqn:exterior-energy-decay}). In this collar,
		\[
		A_\epsilon=-d\arg u_\epsilon+
		\frac{\operatorname{Im}(\bar u_\epsilon D_{A_\epsilon}u_\epsilon)}
		{|u_\epsilon|^2}.
		\]
		The winding number $d_\epsilon$ on a fibre circle is independent
		of the base point and circle radius within the collar, since
		$u_\epsilon$ does not vanish there.
		
		Let $\eta$ be a compactly supported top degree form on $B$, with
		$\int_B\eta=1$, pulled back to  the product. Choose a radial cutoff
		$\chi$ on $\Delta$, equal to one near zero and zero near the boundary,
		with $d\chi$ supported in the collar. Stokes' theorem gives
		\begin{equation}\label{eqn:degree-current}
			\begin{aligned}
				-\frac1{2\pi}\int_{B\times\Delta}\chi F_{A_\epsilon}\wedge\eta
				&=\frac1{2\pi}\int_{B\times\Delta}d\chi\wedge A_\epsilon\wedge\eta\\
				&=-\frac1{2\pi}\int_{B\times\Delta}d\chi\wedge d\arg u_\epsilon\wedge\eta+o(1)\\
				&=d_\epsilon+o(1).
			\end{aligned}
		\end{equation}
		The error tends to zero by the $L^2$ convergence on the collar.
		For the last equality, the angular integral is $2\pi d_\epsilon$
		and $-\int\chi'(r)\,dr=1$. By (\ref{eqn:given-limit}), the LHS tends to $Q$, so integrality forces $d_\epsilon=Q$ for small
		$\epsilon$. The modification preserves $u/|u|$, and hence the
		degree of each extended pair.
	\end{proof}


	\section{The normal bundle and gauge theoretic competitors}
	\label{sect:normal-bundle-and-gauge-theoretic-competitors}

	\subsection{Competitors on the prescribed line bundle}
	\label{sect:competitors-on-the-prescribed-line-bundle}

	Let $\sigma$ be a smooth section of the vortex moduli bundle
	$\mathcal{M}_Q(N\Sigma_0)$. We adapt the pullback construction of
	\cite{DePhilippis-Halavati-Pigati} by placing the vortices prescribed by
	$\sigma$ on the normal fibres and extending  the fields over the exterior
	with $|u|=1$ and $D_Au=0$. Let
	$\pi:N\Sigma_0\to\Sigma_0$ be the bundle projection. We construct the fields
	on the complex line bundle $\pi^*((N\Sigma_0)^{\otimes Q})$ over a tubular neighborhood of $\Sigma_0$, and on the trivial line bundle over the exterior.
	
	Under the identification of $\mathcal{M}_Q$ with monic degree $Q$
	polynomials (Thm.~\ref{thm:planar-vortices}), the section $\sigma$ is represented
	in a local unitary frame of $N\Sigma_0$ by
	\[
	P_x(z)=z^Q+b_1(x)z^{Q-1}+\cdots+b_Q(x),
	\qquad b_j\in\Gamma((N\Sigma_0)^{\otimes j}).
	\]
	The coefficient map therefore identifies  the smooth moduli bundle with
	$\bigoplus_{j=1}^Q(N\Sigma_0)^{\otimes j}$, and its centered subbundle with
	$\bigoplus_{j=2}^Q(N\Sigma_0)^{\otimes j}$.
	
	Recall the vortex representatives $(\phi_q,a_q)$ and universal connection
	coefficients $\chi_\mu$ from Section~\ref{sect:universal-family-and-connection}.
	Write the given normal bundle connection locally as $d+i\omega_N$.
	We define the Higgs field by $u(x,z)=\phi_{\sigma(x)}(z)$ and the
	unitary connection by $D_A=d+iA$, where
	\begin{equation}\label{eqn:associated-universal-connection}
		A=a_\alpha(dz^\alpha+\omega_N(iz)^\alpha)
		+\chi_\mu(d\sigma^\mu+\omega_NK^\mu(\sigma))+Q\omega_N.
	\end{equation}
	Here $a_\alpha$ are the components of $a_{\sigma(x)}$,
	$\chi_\mu$ is evaluated at $(z,\sigma(x))$, and $K^\mu$ are the
	coordinate components of the rotation vector field $K$.
	By $S^1$ equivariance, $u$ and $D_A$ define a section and a unitary
	connection on
	\[
	\pi^*((N\Sigma_0)^{\otimes Q})\longrightarrow N\Sigma_0.
	\]
	Their restriction to each normal fibre represents $\sigma(x)$.
	The rotation vector field on each normal fibre grows linearly in $z$, while
	$\chi_\mu$ decays exponentially in the unit frame $u/|u|$, uniformly over $\Sigma_0$.

	
	Pull the fields back by the fibre dilation $(x,y)\mapsto(x,y/\epsilon)$.
	The vortex centers are then $\epsilon$ times the roots of $P_x$, so for
	fixed smooth $\sigma$ they lie inside the tubular neighbourhood for small $\epsilon$.
	On the outer annulus, work in the unit frame $u/|u|$. By
	(\ref{eqn:vortex-asymptotics}) and the decay of the universal connection,
	the pair is exponentially close to $(1,0)$ in this frame.
	The cutoff construction of Lem.~\ref{lem:exterior-decay-and-extension} makes
	$u=1$ and $A=0$ in this frame near the outer boundary. We then extend
	the fields over the trivial line bundle on the exterior by the constant
	unit section and the trivial connection. The energy error is $O(e^{-b/\epsilon})$.
	
	
	\begin{lem}\label{lem:competitor-topology}
		For sufficiently small $\epsilon$, the resulting line bundle has
		first Chern class $Q\,\text{PD}[\Sigma_0]\in H^2(M;\Z)$.
		Under (\ref{eqn:given-limit}), it is isomorphic to $L$.
	\end{lem}
	
	\begin{proof}
		Gluing $\pi^*N\Sigma_0$ to the trivial bundle over the exterior by
		$y/|y|$ defines a line bundle whose tautological section vanishes
		transversely along $\Sigma_0$. Its first Chern class is therefore
		$\text{PD}[\Sigma_0]$. Gluing by $(y/|y|)^Q$ produces its $Q$-th tensor
		power, with Chern class $Q\,\text{PD}[\Sigma_0]$.
		
		Since $\sigma$ is smooth over the compact base, the roots of $P_x$
		are uniformly bounded. The phase formula $u/|u|=P_x/|P_x|$ then shows
		that, after dilation by $\epsilon$, the ratio of the phase $u/|u|$ to
		$(y/|y|)^Q$ tends uniformly to one on the gluing annulus. Thus the two gluings
		are homotopic for small $\epsilon$ and define isomorphic bundles.
		
		Finally, (\ref{eqn:given-limit}) and Thm.~\ref{thm:pps-minimizers} imply
		$c_1(L)=Q\,\text{PD}[\Sigma_0]\in H^2(M,\Z)$, so the resulting bundle
		is isomorphic to $L$.
	\end{proof}

	\subsection{The competitor energy from a smooth vortex section}\label{sect:energy-of-a-smooth-competitor}

	\begin{prop}\label{prop:smooth-competitor}
		For every fixed smooth section $\sigma$ of the full vortex moduli bundle,
		the pairs $(u_\epsilon,A_\epsilon)$ constructed in
		Section~\ref{sect:competitors-on-the-prescribed-line-bundle} satisfy
		\begin{equation}\label{eqn:smooth-competitor-energy-expansion}
			E_\epsilon(u_\epsilon,A_\epsilon)
			=2\pi Q\mathrm{Vol}(\Sigma_0)
			+\epsilon^2\mathcal{F}_{\Sigma_0}(\sigma)+o(\epsilon^2),
		\end{equation}
		where $\mathcal{F}_{\Sigma_0}$ is defined in (\ref{eqn:effective}).
		In particular,
		\begin{equation}\label{eqn:minimum-energy-upper-bound}
			\min E_\epsilon\leq 2\pi Q\mathrm{Vol}(\Sigma_0)+C\epsilon^2.
		\end{equation}
	\end{prop}
	
	\begin{proof}
		The proof will actually control the energy modulo errors of order $O_\sigma(\epsilon^3)$. 
		We first obtain the energy of the pair before truncation with respect to the reference metric on $N\Sigma_0$, defined in the natural way from the normal bundle connection, the Euclidean fibre metric, and the metric $g_{\Sigma_0}$. Indices $i,j$ label the horizontal lifts of an orthonormal tangent frame, and $\alpha,\beta$ index the Euclidean coordinates on the fibres.
        
        Each normal fibre contributes $2\pi Q$ in this metric. For the terms with one tangential component, the defining property of the universal connection and its rotation equivariance give, before dilation,
		\[
		\int_{N_x\Sigma_0}\left(
		|D_iu|^2+\sum_{\alpha=1}^2
		|F_{i\alpha}|^2\right)\,d\mathcal{L}^2(z)
		=G(\nabla_i\sigma,\nabla_i\sigma).
		\]
		After rescaling by $y=\epsilon z$, these terms contribute
		$\epsilon^2\int_{\Sigma_0}|\nabla\sigma|_G^2$.
		Finally, the curvature terms with two horizontal indices contribute $O_\sigma(\epsilon^4)$,
		by (\ref{eqn:universal-moduli-curvature}) and the decay of the associated
		connection.
		The energy for the reference metric is therefore
		\begin{equation}
            \label{eq:energy-reference-metric}
    		2\pi Q\mathrm{Vol}(\Sigma_0)
    		+\epsilon^2\int_{\Sigma_0}|\nabla\sigma|_G^2
    		+O_\sigma(\epsilon^4).
		\end{equation}
      To obtain the energy of the field transplanted from $N\Sigma_0$ to $M$ in Fermi coordinates $(x,y)$, we must compute the energy density with respect to the metric $g$ and its volume form. This only makes sense after truncation, but its effect can be neglected by working on $\{ |y| < r \}$, since all the relevant energies outside this region are $O(e^{-b/\epsilon})$.
        
        At a fixed base point, choose the normal frame so that its connection coefficients vanish.
		For a normal vector $y$, let $S_y$ be the shape operator, defined by
		$\langle S_y e_i,e_j\rangle=\langle\mathrm{II}(e_i,e_j),y\rangle$.
		The tangential metric components satisfy
		\[
		g_{ij}(x,y)=\delta_{ij}-2\langle S_y e_i,e_j\rangle
		+\langle S_y e_i,S_y e_j\rangle
		-\langle R(e_i,y)y,e_j\rangle+O(|y|^3).
		\]
		By minimality, $\Tr S_y=0$, so
		\begin{equation}
			\sqrt{\det(g_{ij}(x,y))}
			=1-\frac12\mathcal{R}_x(y,y)+O(|y|^3).
			\label{eqn:tangential-volume-expansion}
		\end{equation}
		The remaining components satisfy
		$g_{\alpha\beta}=\delta_{\alpha\beta}+O(|y|^2)$ and
		$g_{i\alpha}=O(|y|^2)$, hence
		\[
		\sqrt{\det g}
		=\sqrt{\det(g_{ij})}\sqrt{\det(g_{\alpha\beta})}+O(|y|^4).
		\]
      We have the pointwise inequality
        \begin{equation}
            \label{eq:pointwise-metric-change}
            \left| e_\delta - \frac{1}{2} e_\delta^\perp \mathcal{R}_x(y,y) - e_g \sqrt{\det g} \right| \leq C (e_\delta^\parallel |y| + e_\delta^\perp |y|^3),
        \end{equation}
        where $e_\delta^\parallel$ contains all the components of the energy density, measured with respect to the reference metric, with at least one tangential component, and $e_\delta^\perp$ contains all the rest. To see this, one first checks that the off-diagonal components are $O \left(|y|^2 \sqrt{e_\delta^\parallel e_\delta^\perp}\right) \leq O(|y| e_\delta^\parallel + |y|^3 e_\delta^\perp)$ and the error in the diagonal components involving at least one tangential derivative is $O(|y| e_\delta^\parallel)$. Then, the normal energy part is estimated by
        \begin{align*}
            \left| e_{g|_{N_x\Sigma}}(\sigma(x)) \sqrt{\det g} - \left(1 - \frac{1}{2} \mathcal R_x(y,y)\right) e_\delta^\perp \right|
            &\leq \left| e_{g|_{N_x\Sigma}}(\sigma(x)) \sqrt{\det g_{\alpha\beta}} - e_\delta^\perp \right| + e_\delta^\perp |y|^3 \\
            &\leq C e_\delta^\perp (|g_{\alpha\beta} - \delta_{\alpha\beta}|^2 + |y|^3) \leq C e_\delta^\perp |y|^3
        \end{align*}
        thanks to (\ref{eqn:planar-metric-Taylor}) and the vanishing of the vortex
		stress-energy tensor in Lem.~\ref{lem:stress-energy-estimate}.
		Integrating, the quadratic term contributes, up to an exponential error,
		\[
		-\frac{\epsilon^2}{2}\int_\C
		\mathcal{R}_x(z,z)e_1(\phi,a)\,d\mathcal{L}^2(z)
		=-\frac{\epsilon^2}{2}
		\langle\mathcal{R}_x,M_2(\sigma(x))\rangle,
		\]
		by the definition of $M_2$. The horizontal error term
        \[
            \int_{B_r} |y| e_\delta^\parallel \,d\mathcal{L}^2(y)
            \leq \int_{\mathbb C} \left( \epsilon^3 |z| \sum_i |D_iu|^2 + \epsilon^3 |z| \sum_{\alpha,i} |F_{i\alpha}|^2 + \epsilon^4 r \sum_{i,j} |F_{ij}|^2\right) \,d\mathcal{L}^2(z)
        \]
        is $O_\sigma(\epsilon^3)$ thanks to \eqref{eqn:horizontal-decay} and the purely horizontal curvature bound from above.
        Finally, the decay estimates of Prop.~\ref{prop:vortex-decay} show that the integral of $|y|^3 e_\delta^\perp$ on the fibers is also $O_\sigma(\epsilon^3)$, as the image of $\sigma$ is bounded.
        Putting together \eqref{eq:energy-reference-metric} and the curvature contribution, and integrating over $\Sigma_0$, proves (\ref{eqn:smooth-competitor-energy-expansion}). For (\ref{eqn:minimum-energy-upper-bound}), take for example the section whose vortices have all zeros at the origin.
	\end{proof}

	\subsection{\texorpdfstring{$W^{1,2}$ vortex sections and the energy upper bound}{W12 vortex sections and the energy upper bound}}
	\label{sect:energy-upper-bound}

	To extend the energy upper bound to a $W^{1,2}$ section $\sigma$ of the
	vortex moduli bundle, we approximate it by smooth sections whose effective
	energies converge to $\mathcal{F}_{\Sigma_0}(\sigma)$.
	We take $W^{1,2}$ in the intrinsic sense, requiring square integrability
	of the fibrewise distance from the zero section as well as
	finite Dirichlet energy. The moment estimates in
	Lem.~\ref{lem:vortex-moments} ensure that $M_2(\sigma)\in L^1$, so
	$\mathcal{F}_{\Sigma_0}(\sigma)$ is well defined.

	\begin{prop}\label{prop:recovery}
		Let $\sigma\in W^{1,2}(\Sigma_0;\mathcal{M}_Q(N\Sigma_0))$.
		There are smooth sections $\sigma_k$ such that
		\[
		\begin{gathered}
			\sigma_k\to\sigma\quad\text{almost everywhere},\\
			\int_{\Sigma_0}|\nabla\sigma_k|_G^2
			\to\int_{\Sigma_0}|\nabla\sigma|_G^2,
			\qquad
			M_2(\sigma_k)\to M_2(\sigma)\quad\text{in }L^1(\Sigma_0).
		\end{gathered}
		\]
		If $\sigma$ is centered, the approximations may be chosen centered.
		In particular, $\mathcal{F}_{\Sigma_0}(\sigma_k)\to\mathcal{F}_{\Sigma_0}(\sigma)$.
	\end{prop}
	
	\begin{proof}
		Let $r_R$ be the retraction of Cor.~\ref{cor:moment-retraction} and
		set $\sigma_R=r_R\circ\sigma$. These are bounded $W^{1,2}$ sections,
		and they are centered when $\sigma$ is centered. 
		Equivariance and the $1$-Lipschitz bound imply
		$|\nabla\sigma_R|_G\leq|\nabla\sigma|_G$ almost everywhere.
		Since $\sigma_R=\sigma$ on $\{ \Tr M_2(\sigma)\leq R\}$, 
		\[
		0\leq\int_{\Sigma_0}|\nabla\sigma|_G^2
		-\int_{\Sigma_0}|\nabla\sigma_R|_G^2
		\leq\int_{\{  \Tr M_2(\sigma)>R\}}|\nabla\sigma|_G^2\to0,
		\]
		whence the strong $W^{1,2}$ convergence. Finally,
		$|M_2(\sigma_R)|\leq \Tr M_2(\sigma_R)\leq \Tr M_2(\sigma)\in L^1$,
		and $\sigma_R$ is eventually equal to $\sigma$ at almost every point.
		Dominated convergence proves $M_2(\sigma_R)\to M_2(\sigma)$ in $L^1$.
		
		For each fixed bounded $W^{1,2}$ section, its polynomial coefficients
		are bounded $W^{1,2}$ sections of
		$\bigoplus_{j=1}^Q(N\Sigma_0)^{\otimes j}$, by
		Thm.~\ref{thm:planar-vortices}. Local convolution and a partition of unity
		approximate them strongly in $W^{1,2}$ by smooth sections taking values in  a fixed compact subset of $\mathcal{M}_Q$.
		Smoothness of $G$ and $M_2$ then ensures convergence of the
		covariant Dirichlet energies and moment tensors. Thus smooth sections
		are dense in the strong topology of $W^{1,2}(\Sigma_0;\mathcal{M}_Q(N\Sigma_0))$.
		This smooth approximation preserves the centered condition.
	\end{proof}

	\begin{cor}\label{cor:recovery-upper}
		The minimum energy on $L$ satisfies
		\[
		\limsup_{\epsilon\to0}
		\frac{\min E_\epsilon
			-2\pi Q\mathrm{Vol}(\Sigma_0)}{\epsilon^2}
		\leq\inf_\sigma\mathcal{F}_{\Sigma_0}(\sigma).
		\]
	\end{cor}
	
	\begin{proof}
		Fix a smooth section $\sigma$. The competitor lives on $L$ by
		Lem.~\ref{lem:competitor-topology}. Thus Prop.~\ref{prop:smooth-competitor} gives
		\[
		\limsup_{\epsilon\to0}
		\frac{\min E_\epsilon-2\pi Q\mathrm{Vol}(\Sigma_0)}{\epsilon^2}
		\leq\mathcal{F}_{\Sigma_0}(\sigma).
		\]
		Taking the infimum over smooth $\sigma$ proves
		the claim, since Prop.~\ref{prop:recovery} identifies this infimum with
		the infimum over $W^{1,2}$ sections.
	\end{proof}

	\begin{rmk}
		We first let $\epsilon\to0$ with the smooth approximation fixed, then
		pass to the $W^{1,2}$ limit. Thus no uniform bounds on the higher
		derivatives of the approximating sections are needed.
	\end{rmk}

	\begin{cor}\label{cor:jacobi-nonnegative}
		The $Q$-valued Jacobi functional is nonnegative:
		$\mathscr{J}_Q(V)\geq0$ for every $V\in W^{1,2}(\Sigma_0;\mathcal{A}_Q(N\Sigma_0))$.
	\end{cor}
	
	\begin{proof}
		By Thm.~\ref{thm:pps-minimizers}, the limiting current
		$Q[\![\Sigma_0]\!]$ minimizes mass in its integral homology class.
		For a Lipschitz $Q$-valued normal section $V$, let $T_t$ be its
		exponential multigraph, oriented by projection to $\Sigma_0$.
		The radial homotopy shows $[T_t]=Q[\Sigma_0]$.
		The multivalued second variation \cite[Section 2, Thm. 2.4]{Stuvard}
		gives
		\[
		\mathbf M(T_t)=Q\mathrm{Vol}(\Sigma_0)+\frac{t^2}{2}\mathscr{J}_Q(V)+o_V(t^2).
		\]
		Mass minimality therefore implies
		$\mathscr{J}_Q(V)\geq0$.
		
		Every $W^{1,2}$ $Q$-valued normal section admits a strong
		$W^{1,2}$ approximation by Lipschitz $Q$-valued sections
		\cite[Prop. 4.4]{DeLellis-Spadaro}. Both terms in (\ref{eqn:jacobi-form})
		converge under this approximation, proving the claim.
	\end{proof}

	\begin{lem}[Separation of the center]\label{lem:centre-splitting}
		For a vortex section $\sigma$ with center section $c$ and centered part
		$\sigma^0$,
		\[
		\mathcal{F}_{\Sigma_0}(\sigma)=\pi Q\mathscr{J}_1(c)+\mathcal{F}_{\Sigma_0}(\sigma^0).
		\]
	\end{lem}
	
	\begin{proof}
		The normal bundle connection respects the translation splitting in
		Lem.~\ref{lem:moment-map-and-translations}. The formula follows by substituting
		(\ref{eqn:translation-splitting}) into (\ref{eqn:effective}).
		
	\end{proof}

	
	\section{Reference submanifolds and reverse Poincar\'e inequality}
	\label{sect:reference-submanifolds-and-reverse-poincare-inequality}

For a sequence of minimizers concentrating along $\Sigma_0$, the normal displacement from $\Sigma_0$ could be dominated by a single-valued Jacobi field if the mutual separation of the vortex centers is much smaller than their distance to $\Sigma_0$. In order to capture a nontrivial limit, we must choose a nearby reference submanifold $\Sigma$ counteracting this collective displacement. Analytically, this amounts to cancelling the linear term in the energy expansion which involves the mean curvature of $\Sigma$. Using this cancellation, we prove a reverse Poincar\'e inequality, which controls the horizontal energy and normal energy excess by the second moment of the normal energy, up to an $O(\epsilon^2)$ term. A more refined version of this computation identifies the subleading term in the asymptotics of $E_\epsilon$, which involves the quadratic curvature term $\mathcal{R}$.

	\subsection{Choosing the reference submanifold}
	\label{sect:choosing-the-reference-submanifold}

	Let $\mathcal{K}$ be the kernel of the Jacobi operator corresponding to $\mathscr{J}_1$ on normal fields over $\Sigma_0$. For each nearby smooth normal graph $\Sigma$, fix a smooth orientation-preserving fiberwise isometry $P_{\Sigma} : N\Sigma_0 \to N \Sigma$. For example, if $\Sigma$ is the graph of $b \in \Gamma(N\Sigma_0)$ in normal exponential coordinates, define  $B_x : N_x\Sigma_0 \to N_{(x,b(x))}\Sigma$ as the normal part of the differential of the normal exponential map at $(x,b(x))$, and then let $(P_\Sigma)_x := (B_x B_x^*)^{-1/2}B_x$ to make it a fibrewise isometry.
    
    We start by constructing a family of submanifolds $\Sigma_a$ with mean curvature in $P_a\mathcal{K}$. This condition allows the first energy moment to cancel the linear mean curvature term in the energy expansion. This construction may be viewed as a weaker substitute for a deformation family of minimal submanifolds, which works without assuming the Jacobi integrability of $\Sigma_0$.

	\begin{lem}\label{lem:modulated-reference}
		There is a smooth family of normal graphs $\Sigma_a$, parametrised by
		$a\in\mathcal{K}$ near zero, whose normal variations at $a=0$
		are precisely the fields in $\mathcal{K}$, such that
		\[
		H_{\Sigma_a}\in P_a\mathcal{K},
		\qquad \mathrm{Vol}(\Sigma_a)\geq\mathrm{Vol}(\Sigma_0),
		\]
		where $P_a = P_{\Sigma_a}$. Every $\Sigma_a$ is isotopic to $\Sigma_0$  and $\| H_{\Sigma_a} \|_\infty \to 0$ as $a \to 0$.
	\end{lem}
	
	\begin{proof}
		Write $\Sigma_a=\operatorname{graph}_{\Sigma_0}(a+w(a))$, with
		$w(a)\perp\mathcal{K}$ in the fixed $L^2(\Sigma_0)$ inner product.
		We determine $w(a)$ by requiring the $\mathcal{K}^\perp$ component of
		$P_a^{-1}H_{\Sigma_a}$ to vanish. At $a=w=0$, the linearised operator
		in $w$ is the Jacobi operator, an isomorphism from
		$\mathcal{K}^\perp\cap C^{2,\alpha}$ to
		$\mathcal{K}^\perp\cap C^{0,\alpha}$. The implicit function theorem
		gives $w(0)=Dw(0)=0$. Elliptic regularity then shows that the graphs
		$\Sigma_a$ are smooth and depend smoothly on $a$ in every $C^k$ norm. Mass minimality of
		$Q[\![\Sigma_0]\!]$, from
		Thm.~\ref{thm:pps-minimizers}, then implies the volume inequality.
	\end{proof}

	Apply Lem.~\ref{lem:exterior-decay-and-extension} to replace each minimizer with a pair which agrees with it near $\Sigma_0$ and has zero energy outside a fixed small tubular neighbourhood of $\Sigma_0$. In the next lemma, $e_\epsilon$ denotes the truncated energy density;
    it differs from the original energy measure by $O(e^{-b/\epsilon})$ in total variation.

	\begin{lem}\label{lem:reference-selection}
		For all sufficiently small $\epsilon$, there exists
		$a_\epsilon\in\mathcal{K}$, with $a_\epsilon\to0$, such that
		$\Sigma_\epsilon=\Sigma_{a_\epsilon}$ satisfies
		\begin{equation}\label{eqn:reference-orthogonality}
			\int_{N\Sigma_\epsilon}
			\langle y,P_{a_\epsilon}\psi\rangle
			e_\epsilon\,d\mathrm{Vol}_g=0
			\qquad(\psi\in\mathcal{K}).
		\end{equation}
		If $\mathcal{K}=0$, take $\Sigma_\epsilon=\Sigma_0$.
	\end{lem}

	\begin{proof}
		For small $a$, the support of the modified energy lies in the
		normal coordinate neighbourhood of $\Sigma_a$. Define
		$\Phi_\epsilon(a)\in\mathcal{K}$ by
		\[
		\langle\Phi_\epsilon(a),\psi\rangle_{L^2(\Sigma_0)}
		=\int_{N\Sigma_a}\langle y,P_a\psi\rangle
		e_\epsilon\,d\mathrm{Vol}_g
		\qquad(\psi\in\mathcal{K}),
		\]
		where the energy measure on the right is pulled back by the normal
		exponential map of $\Sigma_a$. We seek a zero of
		$\Phi_\epsilon$.
		
		As $\epsilon\to0$, weak convergence of the energy measures implies $\Phi_\epsilon\to\Phi_0$ in $C^1$ with respect to $a$, on a fixed small ball about zero in $\mathcal{K}$. Here $\Phi_0$ is defined using the limiting energy measure. We have $\Phi_0(0)=0$. Moving the reference submanifold with normal velocity $\psi\in\mathcal{K}$ infinitesimally changes the normal coordinate $y$ by $-\psi$, giving $D\Phi_0(0)=-2\pi Q\operatorname{Id}_{\mathcal{K}}$. The inverse function theorem therefore yields
		$\Phi_\epsilon(a_\epsilon)=0$ with $a_\epsilon\to0$.
	\end{proof}

	\subsection{Energy decomposition and the reverse Poincar\'e estimate}
	\label{sect:energy-decomposition-and-reverse-poincare-estimate}

	In the estimates below, we write $\Sigma = \Sigma_\epsilon$, suppressing its dependence on $\epsilon$. Equip $N\Sigma$ with the \emph{reference metric} defined by the horizontal distribution induced by the normal bundle connection, the horizontal metric $g_\Sigma$, and the Euclidean metrics on the fibres.
	Unless stated otherwise, all integrals are taken with respect to $\,d\mathrm{Vol}_\Sigma\,d\mathcal{L}^2(y)$. We express the energy measure $e_\epsilon$ of the truncated field, with respect to this reference measure, as
    \[
        e_\epsilon \, d\mathrm{Vol}_g = \bar{e} \, d\mathrm{Vol}_\Sigma d \mathcal{L}^2(y),
    \]
    using implicitly the exponential normal coordinates around $\Sigma$.
	Henceforth, we denote by $(u,A)$ the pullback of the truncated pair (as in Lem.~\ref{lem:exterior-decay-and-extension}) to $N\Sigma$ along the normal exponential map.
    Since this map is not an isometry, the density of the pulled back energy measure differs from the energy density of the pullback pair. The latter can be decomposed as $e_\perp + e_\parallel$, with
    \[
        e_\perp = \sum_{\alpha=1}^2 |D_\alpha u|^2 + \epsilon^2 |F_{12}|^2 + \frac{(1-|u|^2)^2}{4\epsilon^2}
    \]
    and
    \[
        e_\parallel = \sum_{i} |D_i u|^2 + \epsilon^2 \sum_{i<j} |F_{ij}|^2 + \epsilon^2 \sum_{i,\alpha} |F_{i\alpha}|^2.
    \]
    As in Section~\ref{sect:energy-of-a-smooth-competitor}, indices $i,j$ denote tangent directions and $\alpha,\beta$ denote normal directions.
    We introduce the normalized tangential energy and total normal excess:
	\[
    T_\epsilon=\epsilon^{-2}\int e_\parallel
    \qquad \text{and} \qquad
	\mathcal{E}_\epsilon=\int_{N\Sigma}
	\left(|(D_1+iD_2)u|^2+
	\left|\epsilon F_{12}+\frac{1-|u|^2}{2\epsilon}\right|^2\right).
	\]
	The degree identity \eqref{eq:bogomolny} gives
	\begin{equation}\label{eqn:normal-energy-and-excess}
		\int_{N\Sigma}e_\perp=2\pi Q\mathrm{Vol}(\Sigma)+\mathcal{E}_\epsilon.
	\end{equation}
Define the \emph{normal displacement scale}
	\begin{equation}\label{eqn:normal-displacement-scale}
		r_\epsilon^2=\max\left\{\epsilon^2,\int_{N\Sigma}|y|^2e_\perp\right\}.
	\end{equation}
	The weak convergence in (\ref{eqn:given-limit}) and smooth convergence of
	the reference submanifold $\Sigma_\epsilon$ to $\Sigma_0$ give
	$r_\epsilon\to0$. The upper bound in Prop. \ref{prop:smooth-competitor} and
	Lem. \ref{lem:modulated-reference} give
	\[
	E_\epsilon\leq2\pi Q\mathrm{Vol}(\Sigma_0)+C\epsilon^2
	\leq2\pi Q\mathrm{Vol}(\Sigma)+C\epsilon^2.
	\]
	Write $\mathcal{R}_\Sigma$ for the tensor in
	(\ref{eqn:jacobi-curvature}), evaluated on $\Sigma$.

	\begin{prop}[Energy and second moments]\label{prop:energy-and-second-moments}
		For the selected reference submanifolds, one has
		\begin{equation}
            \label{eq:caccioppoli}
    		\mathcal{E}_\epsilon+\epsilon^2T_\epsilon
    		\leq Cr_\epsilon^2,
		\end{equation}
		and
		\begin{equation}\label{eqn:moving-energy-expansion}
			E_\epsilon-2\pi Q\mathrm{Vol}(\Sigma)
			=\mathcal{E}_\epsilon+\epsilon^2T_\epsilon
			-\frac12\int_{N\Sigma}\mathcal{R}_\Sigma(y,y)e_\perp
			+o(r_\epsilon^2).
		\end{equation}
      Moreover, the full energy density $\bar e$, relative to the reference
		measure, satisfies 
		\begin{equation}\label{eqn:full-normal-energy-comparison}
			\int_{N\Sigma}\left(1+\frac{|y|^2}{r_\epsilon^2}\right)
			|\bar e-e_\perp|\to0.
		\end{equation}
	\end{prop}
	
	\begin{proof}
		Put $H=H_\Sigma = \sum_i \mathrm{II}(e_i,e_i)$. Recall from Section~\ref{sect:energy-of-a-smooth-competitor} that, in
		Fermi coordinates around $\Sigma$ at a fixed base point,
        \begin{gather*}
            g_{ij} = \delta_{ij}-2\langle\mathrm{II}(e_i,e_j),y\rangle 
            + \sum_k \langle \mathrm{II}(e_i, e_k), y\rangle \langle \mathrm{II}(e_j,e_k), y\rangle - \langle R(y, e_i)e_j, y \rangle + O(|y|^3),\\
            g_{\alpha\beta} =\delta_{\alpha\beta}+O(|y|^2),
            \qquad g_{i\alpha}=O(|y|^2).
        \end{gather*}
		Without assuming minimality, the tangential volume factor is
		\[
		\sqrt{\det(g_{ij})}
		=
		1-\langle H,y\rangle+
		\frac{1}{2}\left(\langle H,y\rangle^2-\mathcal{R}_\Sigma(y,y)\right)
		+O(|y|^3).
		\]
        We estimate $\bar e - e_\perp - e_\parallel$ pointwise as in \eqref{eq:pointwise-metric-change}. There are only two differences: the normal stress-energy tensor $S_\perp$ (computed with respect to the Euclidean metric on the fibres) now does not vanish, and is paired with $g_{\alpha\beta} - \delta_{\alpha\beta} = O(|y|^2)$; and there are additional linear and quadratic terms in $\sqrt{\det g_{ij}}$, which only affect the normal energy density because in the tangential directions their error terms can be absorbed into $|y| e_\parallel$:
        \[
            \left| \bar e - e_\parallel - \left(1 - \langle H,y\rangle + \frac{1}{2} (\langle H, y\rangle^2 - \mathcal R_\Sigma(y,y))\right) e_\perp \right| \leq C (e_\parallel |y| + e_\perp |y|^3 + |S_\perp| |y|^2).
        \]
        In particular, since $|S_\perp| \leq C |e_\perp|$, this implies
		\begin{equation}\label{eqn:energy-density-comparison}
            \left| \bar e - e_\perp \right| \leq C \left( e_\parallel + e_\perp (|y|^2 + \|H\|_{\infty} |y|) \right)
		\end{equation}
		in a fixed small tubular neighbourhood $\{|y|<\rho\}$.
		Combining these two inequalities yields
        \begin{equation}
            \label{eq:energy-expansion-metric}
            \left| \bar e + \langle H,y\rangle \bar e - e_\parallel - \left(1 - \frac{1}{2} \mathcal R_\Sigma(y,y)\right) e_\perp \right| \leq C \left( e_\parallel |y| + e_\perp (|y|^3 + \|H\|_\infty^2 |y|^2) + |S_\perp| |y|^2 \right).
        \end{equation}

		\emph{Step 1. The energy bound.}
		Since $\int_{N\Sigma}\bar e=E_\epsilon+O(e^{-b/\epsilon})$, the energy
		upper bound and (\ref{eqn:normal-energy-and-excess}) give
		\[
			\mathcal{E}_\epsilon+\epsilon^2T_\epsilon
			=\int_{N\Sigma}(e_\perp+e_\parallel)-2\pi Q\mathrm{Vol}(\Sigma)
			\leq C\epsilon^2
			+\int_{N\Sigma}(e_\perp+e_\parallel-\bar e)
			+Ce^{-b/\epsilon}.
		\]
        Now use \eqref{eq:energy-expansion-metric} with a coarse bound $e_\parallel |y| + e_\perp |y|^2$ on the right hand side. The integral of the first error term is at most $\frac{1}{2} \epsilon^2 T_\epsilon$ and can be absorbed, provided that the energy is supported in $\{|y| < \rho \}$ with $\rho$ small enough. The error term with the normal energy density integrates to at most $C r_\epsilon^2$. Finally, the linear mean curvature term satisfies
		\[
		\int_{N\Sigma}\langle H,y\rangle\bar e\,
		\,d\mathrm{Vol}_\Sigma\,d\mathcal{L}^2(y)=0
		\]
		by (\ref{eqn:reference-orthogonality}), since $P_{a_\epsilon}^{-1}H\in\mathcal{K}$. Combined with $\epsilon^2 + e^{-b/\epsilon} \leq C r_\epsilon^2$, this concludes the proof of \eqref{eq:caccioppoli}.
		In particular, $\int|y|^2(e_\perp+e_\parallel)=O(r_\epsilon^2)$.

		\emph{Step 2. The energy expansion.}
		In view of \eqref{eq:energy-expansion-metric}, the mean curvature cancellation of Step~1, and (\ref{eqn:normal-energy-and-excess}), it remains to prove that
		\begin{equation}\label{eqn:metric-expansion-error}
			\int_{N\Sigma}
            e_\parallel |y| + e_\perp (|y|^3 + \|H\|_\infty^2 |y|^2) + |S_\perp| |y|^2
			=o(r_\epsilon^2).
		\end{equation}
		The energy bound (\ref{eq:caccioppoli}), the definition of $r_\epsilon$, and the exponential
		decay outside $\{|y|<\rho\}$ give
		\begin{equation}\label{eqn:higher-moment-bounds}
			\begin{aligned}
				\int|y|^3e_\perp+\int|y|e_\parallel
				&\leq C\rho r_\epsilon^2+C_\rho e^{-b_\rho/\epsilon},\\
				\int|y|^4e_\perp
				&\leq C\rho^2r_\epsilon^2+C_\rho e^{-b_\rho/\epsilon}.
			\end{aligned}
		\end{equation}
		Since $r_\epsilon\geq\epsilon$, letting $\epsilon\to0$
		and then $\rho\to0$ shows that all three integrals are
		$o(r_\epsilon^2)$.
		Applying Lem.~\ref{lem:stress-energy-estimate} after rescaling each normal fibre,
		and using Cauchy-Schwarz, we obtain
		\[
			\int|y|^2|S_\perp|
			\leq C\left(\int|y|^4e_\perp\right)^{1/2} \mathcal{E}_\epsilon^{1/2}
			=o(r_\epsilon^2),
		\]
        also using \eqref{eq:caccioppoli}. The remaining term is $O(\|H\|_\infty^2 r_\epsilon^2) = o(r_\epsilon^2)$ because $\norm{H}_\infty\to0$; this proves (\ref{eqn:metric-expansion-error}) and hence the expansion.

        Finally, the asymptotics of \eqref{eqn:higher-moment-bounds}, together with \eqref{eqn:energy-density-comparison} and $\|H\|_\infty \leq 1$, estimate the second summand in \eqref{eqn:full-normal-energy-comparison}. The convergence $\int |\bar e - e_\perp| \to 0$ follows easily.
	\end{proof}

	
	\section{\texorpdfstring{Moments and $Q$-valued Jacobi fields}{Moments and Q-valued Jacobi fields}}
	\label{sect:moments-and-concentration-at-the-vortex-scale}

	\subsection{Compactness of second moments}\label{sect:compactness-of-second-moments}

	Recall the vorticity $2$-form and its components in a local frame
	(see \cite[eqn. (6.33)]{Pigati-Stern} and
	\cite[eqn. (1.3)]{Parise-Pigati-Stern}):
	\begin{equation}\label{eqn:vorticity-components}
		J=-F+d\operatorname{Im}(\bar uDu),
		\qquad
		J_{ab}=2\operatorname{Im}(\overline{D_a u}D_bu)-(1-|u|^2)F_{ab}.
	\end{equation}
	Here $J_{ab}=J(e_a,e_b)$, for a local orthonormal frame adapted to the horizontal splitting. The form $J$ is \emph{closed} on $N\Sigma$,
	since $dF=0$. Define its scalar normal component by
	\[
	\left.J\right|_{N_x\Sigma}=J_\perp\,dy^1\wedge dy^2.
	\]
	Here $dy^1\wedge dy^2$ is the Euclidean area form in an oriented
	orthonormal frame.
	In general, $e_\perp-J_\perp\geq0$, with equality for vortices. We shall compare the second moment
	$\int y\otimes y\,J_\perp\,d\mathcal{L}^2(y)$ with the second energy
	moment. Closedness of $J$ allows us to  relate the derivatives of this moment along $\Sigma$
	to the mixed components of $J$, which are controlled by horizontal
	energy. These estimates lead to the  following compactness statement.

	\begin{lem}\label{lem:moment-compactness}
		In the setting of Prop.~\ref{prop:energy-and-second-moments}, define
		\[
		M_\epsilon=r_\epsilon^{-2}\int y\otimes y\,e_\perp\,d\mathcal{L}^2(y)
		\qquad \text{and} \qquad
		\widehat M_\epsilon=r_\epsilon^{-2}\int y\otimes y\,J_\perp\,d\mathcal{L}^2(y).
		\]
		Then
		$\|\widehat M_\epsilon\|_{W^{1,1}}\leq C$ and
		$\|M_\epsilon-\widehat M_\epsilon\|_{L^1}\to0$ as $\epsilon\to0$.
		Thus, both families are strongly precompact in $L^1$, with the same limits.
	\end{lem}
	
	\begin{proof}
		The Bogomolny identity and Prop.~\ref{prop:energy-and-second-moments} give
		$e_\perp-J_\perp\geq0$ and
		$\int(e_\perp-J_\perp)=\mathcal{E}_\epsilon\leq Cr_\epsilon^2$. Hence
		\begin{equation}\label{eqn:energy-and-vorticity-moment-comparison}
			\norm{M_\epsilon-\widehat M_\epsilon}_1
			\leq r_\epsilon^{-2}\int |y|^2(e_\perp-J_\perp)=o(1).
		\end{equation}
		Indeed, estimate the integral separately on $\{|y|<\rho\}$, where $|y|^2\leq\rho^2$, and on $\{|y|\geq\rho\}$, where exponential decay applies. This bounds the RHS by $C\rho^2+C_\rho\epsilon^{-2}e^{-b_\rho/\epsilon}$. Letting $\epsilon\to0$ and then $\rho\to0$ proves (\ref{eqn:energy-and-vorticity-moment-comparison}). The definition of $r_\epsilon$  also implies $\|M_\epsilon\|_1+\|\widehat M_\epsilon\|_1\leq C$.
		
		Write $\partial_i^{\mathrm h}$ for the horizontal lift of $\partial_i$
		under the normal bundle connection. Since $J$ is closed,
      choosing a frame whose connection coefficients vanish at a point, we see that
		\begin{equation}
            \label{eq:J-closed}
    		\partial_i^{\mathrm h}J_\perp
    		=\partial_{y^1}J_{i2}-\partial_{y^2}J_{i1}.
		\end{equation}
		We compute the components of $\nabla\widehat M_\epsilon$ with respect to such a frame.
        Multiplying \eqref{eq:J-closed} by $r_\epsilon^{-2}y^\alpha y^\beta$ and integrating by parts in $y$, the truncation makes $J$ compactly supported on each normal fibre, so there is no boundary term. Using $|\partial_y(y^\alpha y^\beta)|\leq2|y|$ and Cauchy-Schwarz, we obtain
		\[
		\begin{aligned}
			\int_{\Sigma}|\nabla \widehat M_\epsilon|
			\leq Cr_\epsilon^{-2}\int_{N\Sigma}|y|\,|J_{TN}|
			\leq  Cr_\epsilon^{-2}
			\left(\int |y|^2e_\perp\right)^{1/2}
			\left(\int e_\parallel\right)^{1/2}
			\leq C,
		\end{aligned}
		\]
		by \eqref{eq:caccioppoli}, \eqref{eqn:normal-displacement-scale}, and the estimate $|J_{TN}|\leq C\sqrt{e_\perp e_\parallel}$ on the mixed components.
        
		After pulling the tensors  back to $\Sigma_0$ under the chosen normal
		bundle identifications, the compact embedding of $W^{1,1}$ in $L^1$
		ensures precompactness of $\widehat M_\epsilon$.
		By (\ref{eqn:energy-and-vorticity-moment-comparison}), the same conclusion holds
		for $M_\epsilon$, with the same limits.
	\end{proof}

	We compare these moments with those of vortices by applying
	Cor.~\ref{cor:vorticity-moments} in the normal coordinates
	$y=\epsilon z$. Write $\mathcal{E}(x)=\int_{N_x\Sigma}e_\perp\,d\mathcal{L}^2(y)-2\pi Q$ for the excess energy on a normal fibre, and fix $\delta_Q>0$ sufficiently small. Define the good set by
	\[
	\mathcal{G}=\{x\in\Sigma:\mathcal{E}(x)<\delta_Q\}.
	\]
	By quantitative stability, the fields on a good fibre,
	rescaled to parameter one, lie in the neighbourhood of the degree $Q$ vortices
	where the gauge invariant projection $P$ of Thm.~\ref{thm:quantitative-stability-and-projection}
	is defined. Denote their image under $P$ by $q_x\in\mathcal{M}_Q$.
	Adding the moment of $e_\perp-J_\perp$ to
	(\ref{eqn:projected-current-moment}) gives
	\begin{equation}
		\left|\int y\otimes y\,e_\perp-\epsilon^2M_2(q_x)\right|
		\leq\int|y|^2(e_\perp-J_\perp)
		+C_Q\epsilon\sqrt{\mathcal{E}(x)\int|y|^2e_\perp}+ C_Q\epsilon^2\mathcal{E}(x).
		\label{eqn:physical-projected-moment}
	\end{equation}
	We integrate (\ref{eqn:physical-projected-moment}) over $\mathcal{G}$.
	The first term has integral $o(r_\epsilon^2)$ by \eqref{eqn:energy-and-vorticity-moment-comparison}.
    For the middle term, Cauchy-Schwarz gives
	\[
	\epsilon\int_{\mathcal{G}}
	\sqrt{\mathcal{E}(x)\int_{N_x\Sigma}|y|^2e_\perp}
	\leq\epsilon\mathcal{E}_\epsilon^{1/2}
	\left(\int_{N\Sigma}|y|^2e_\perp\right)^{1/2}
	\leq C\epsilon r_\epsilon^2.
	\]
	The last term has integral $ O(\epsilon^2r_\epsilon^2)$.
	Thus the total error on $\mathcal{G}$ is $o(r_\epsilon^2)$.
	
	On the complement, the energy bound implies
	$|\Sigma\setminus\mathcal{G}|\leq\delta_Q^{-1}\mathcal{E}_\epsilon
	=O(r_\epsilon^2)$.
	The uniform integrability of $M_\epsilon$, supplied by
	Lem.~\ref{lem:moment-compactness}, then shows that its integral over this
	set tends to zero. Hence
	\begin{equation}
		\norm{M_\epsilon
			-\frac{\epsilon^2}{r_\epsilon^2}M_2(q_x)}_{L^1(\mathcal{G})}
		\to0,
		\qquad
		\int_{\Sigma\setminus\mathcal{G}}|M_\epsilon|\to0.
		\label{eqn:projected-moment-identification}
	\end{equation}


	\subsection{Jacobi fields from large normal displacement}\label{sect:jacobi-fields-from-large-normal-displacement}

	In this section, we show that if the $L^2$ scale of normal displacement is much larger than $\epsilon$, rescaling gives a nontrivial $Q$-valued Jacobi field with zero Jacobi energy. Here $\Sigma=\Sigma_\epsilon$ is the selected reference submanifold, converging smoothly to $\Sigma_0$. We pull normal sections and the good set $\mathcal{G}$ back to $\Sigma_0$ under the chosen identifications;  the corresponding metrics and volume forms converge smoothly. We denote the fibrewise Almgren distance by $d_{\mathcal{A}_Q}$:
	\[
	d_{\mathcal{A}_Q}(V,W)^2
	=\min_{\tau\in S_Q}\sum_{a=1}^Q|V_a-W_{\tau(a)}|^2.
	\]

	\begin{prop}[Jacobi fields from rescaled vortex centers]\label{prop:jacobi-fields-from-rescaled-vortex-centres}
		Assume (\ref{eqn:given-limit}), and let $r_\epsilon$ be defined by
		(\ref{eqn:normal-displacement-scale}). Suppose that
		$r_\epsilon/\epsilon\to\infty$.
		For $x\in\mathcal{G}$, let $V_\epsilon(x) \in \mathcal{A}_Q(N_x\Sigma_0)$ be the unordered $Q$-tuple of zeros of $q_x$, multiplied by $\epsilon/r_\epsilon$, and extend it to $\Sigma_0 \setminus \mathcal{G}$ by $Q[\![0]\!]$. After passing to a subsequence, there is a $W^{1,2}$ $Q$-valued normal section $V$ such that
		\begin{equation}
            \label{eq:L2-convergence-jacobi}
    		\int_{\Sigma_0}d_{\mathcal{A}_Q}(V_\epsilon(x),V(x))^2
    		\,d\mathrm{Vol}_{\Sigma_0}(x)\to0.
		\end{equation}
		The limit satisfies $2\pi\int_{\Sigma_0}\sum_a|V_a|^2=1$ and
		$\mathscr{J}_Q(V)=0$.
		Moreover, \eqref{eq:asymptotic-energy-jacobi} holds and the normalized mixed energy densities converge strongly in $L^1$
		as in (\ref{eqn:main-intermediate-mixed-convergence}).
	\end{prop}
	
	\begin{proof}
		\emph{Step 1. Rescaling and energy bounds.}
		Pull back the fields by $y=r_\epsilon z$, and set
		$\delta=\epsilon/r_\epsilon\to0$. We keep the notation $u,A,J$ for
		the pulled back fields and vorticity $2$-form, and write
		\[
		e_\perp=\sum_{\alpha=1}^2|D_\alpha u|^2
		+\delta^2|F_{12}|^2+\frac{(1-|u|^2)^2}{4\delta^2}
		\]
		for the normal energy density in the $z$ variables. Then
		$\mathcal{E}_\epsilon = \int e_\perp-2\pi Q\mathrm{Vol}(\Sigma)=\int(e_\perp-J_\perp)$.
		By Prop.~\ref{prop:energy-and-second-moments},
		\[
		\mathcal{E}_\epsilon\leq Cr_\epsilon^2\to0,
		\qquad \delta^2T_\epsilon\leq C.
		\]
		The horizontal variation of these fields is controlled by
		\begin{equation}\label{eqn:rescaled-mixed-energy-bound}
			\int\sum_i\left(|D_i u|^2+
			\delta^2\sum_\alpha|F_{i\alpha}|^2\right)
			\leq\delta^2T_\epsilon\leq C.
		\end{equation}
		Finally, for sufficiently small $\epsilon$, the moment tensors of
		Lem.~\ref{lem:moment-compactness} satisfy
		\[
		M_\epsilon(x)=\int z\otimes z\,e_\perp(x,z)\,d\mathcal{L}^2(z),
		\qquad \int_{\Sigma}\Tr M_\epsilon=1.
		\]
		
		By Lem.~\ref{lem:moment-compactness}, the tensors $M_\epsilon$ converge in $L^1(\Sigma_0)$ to some $M$ along a subsequence. Using the estimate (\ref{eqn:planar-moment}), which is uniform in the vortex centers, we have
		\[
    		\norm{M_\epsilon-2\pi\sum_a V_{\epsilon,a}\otimes V_{\epsilon,a}}_{L^1(\Sigma_0)}
    		\leq
    		\norm{M_\epsilon - \delta^2 M_2(q_x)}_{L^1(\mathcal{G})}
    		+ C_Q \delta^2 \mathrm{Vol}(\mathcal{G})
    		+ \norm{M_\epsilon}_{L^1(\Sigma_0 \setminus \mathcal{G})},
		\]
        which converges to zero thanks to (\ref{eqn:projected-moment-identification}).
        Thus $|V_\epsilon|^2 := \sum_a|V_{\epsilon,a}|^2 \to (2\pi)^{-1} \Tr M$ also in $L^1(\Sigma_0)$ along the same subsequence, and in particular $|V_{\epsilon}|^2$ is uniformly integrable.

		\emph{Step 2. Obtaining an $L^2$ limit.}
  Take a further subsequence along which $|V_\epsilon(x)|^2 \to (2\pi)^{-1} \Tr M(x)$ for almost every $x$. Since $|V_\epsilon(x)|$ is bounded,
     $V_\epsilon(x)$ has at least one accumulation point in $\mathcal{A}_Q(N_x \Sigma_0)$.
We shall show that, for a subsequence independent of $x$, this accumulation point is unique and the resulting a.e.~defined $Q$-valued section is a strong $L^2$-limit.

        We test the energy density against smooth compactly supported functions on $N\Sigma_0$. Set
		\[
		\nu_\epsilon=\frac{J_\perp}{2\pi},
		\qquad j_{\epsilon,i}=\frac1{2\pi}(-J_{i2},J_{i1}).
		\]
		The closedness identity \eqref{eq:J-closed}, written in the rescaled normal coordinates, becomes the \emph{continuity equation}
		\begin{equation}\label{eqn:vorticity-continuity-equation}
			\partial_i^{\mathrm h}\nu_\epsilon
			+\operatorname{div}_z j_{\epsilon,i}=0.
		\end{equation}
		Thus for a smooth compactly supported test function $\psi$ on the normal bundle,
		\[
		\partial_i\int\psi\nu_\epsilon\,d\mathcal{L}^2(z)
		=\int\left(\langle d_z\psi,j_{\epsilon,i}\rangle
		+(\partial_i^{\mathrm h}\psi)\nu_\epsilon\right)
		\,d\mathcal{L}^2(z).
		\]
		The pointwise bounds
		\[
		2\pi|\nu_\epsilon|\leq e_\perp,
		\qquad
		\sum_i|j_{\epsilon,i}|^2
		\leq Ce_\perp\sum_i\left(|D_i u|^2+
		\delta^2\sum_\alpha|F_{i\alpha}|^2\right),
		\]
		together with (\ref{eqn:rescaled-mixed-energy-bound}), Cauchy-Schwarz and the total energy bound, show that $x\mapsto\int\psi\nu_\epsilon\,d\mathcal{L}^2(z)$ is uniformly bounded in $W^{1,1}$. Rellich's theorem therefore makes these pairings precompact in $L^1$.

		We next compare $\int\psi\nu_\epsilon$ with
		$\sum_a\psi(V_{\epsilon,a})$ on good fibres. Rescaling
		$z=\delta\zeta$ produces fields with parameter one and replaces the test
		function by $\psi(\delta\zeta)$. Its gradient has supremum norm
		$\delta\norm{d\psi}_\infty$, so (\ref{eqn:projected-vorticity-test})
		compares the vorticity $2$-form of the fields with that of the rescaled vortex
		$q_x$. Since $J_\perp(q_x)=e_1(q_x)$, this gives
		\[
		\left|\int\psi\nu_\epsilon\,d\mathcal{L}^2(z)
		-\frac1{2\pi}\int\psi(\delta\zeta)e_1(q_x)(\zeta)\,d\mathcal{L}^2(\zeta)\right|
		\leq C_Q\delta\norm{d\psi}_\infty\sqrt{\mathcal{E}(x)}.
		\]
		By (\ref{eqn:vortex-energy-identity}) and the integral estimate in the proof
		of Lem.~\ref{lem:vortex-moments}, the second term differs from
		$\sum_a\psi(V_{\epsilon,a})$ by at most
		$C_Q\delta^2\norm{\Lap\psi}_\infty$.
		Integrating these estimates over $\mathcal{G}$, we obtain
		\begin{equation}
            \label{eq:convergence-pairings}
    		\int_{\mathcal{G}}\left|\int\psi\nu_\epsilon\,d\mathcal{L}^2(z)
    		-\sum_a\psi(V_{\epsilon,a})\right|
    		\leq C_\psi\left(\delta\sqrt{\mathcal{E}_\epsilon}
    		+\delta^2\right)
    		\to0.
		\end{equation}
      Since $\mathrm{Vol}(\Sigma_0 \setminus \mathcal{G}) \to 0$, $\int_{\Sigma_0 \setminus \mathcal{G}} e_\perp \leq 2\pi Q \mathrm{Vol}(\Sigma_0 \setminus \mathcal{G}) + \mathcal{E}_\epsilon \to 0$, and $\psi$ is bounded, the contribution outside $\mathcal{G}$ is negligible, and thus also $\sum_a \psi(x,V_{\epsilon,a}(x))$ is precompact in $L^1$. Therefore, we may choose a countable dense family of $\psi$ in $C_0(N\Sigma_0)$, and pass to a diagonal subsequence for which, in addition, $\sum_a \psi(x,V_{\epsilon,a}(x))$ converges for almost every $x$. Since the family $\{\psi |_{N_x\Sigma_0}\}$ separates points for every $x$, $V_\epsilon(x)$ has a unique accumulation point $V(x) \in \mathcal{A}_Q(N_x\Sigma_0)$ for almost every $x$.
    
   By Fatou's lemma, $|V| \in L^2$, and since $d_{\mathcal{A}_Q}(V(x), V_{\epsilon}(x))^2 \leq 2 |V(x)|^2 + 2|V_\epsilon(x)|^2$ is uniformly integrable and converges to zero pointwise a.e., \eqref{eq:L2-convergence-jacobi} follows. In particular, $M = 2\pi \sum_a V_a \otimes V_a$ and, taking traces and integrating,
		\[
		2\pi\int_{\Sigma_0}\sum_a|V_a|^2=1.
		\]
		Since $\int(e_\perp-J_\perp)=\mathcal{E}_\epsilon\to0$, using again \eqref{eq:convergence-pairings} for every test function $\psi$ and dominated convergence, we see that
        $\int_{N_x\Sigma_0} \psi e_\perp \to 2\pi \sum_a \psi(x,V_a(x))$ in $L^1(\Sigma_0)$,
        and this allows us to identify the weak limit of the normal energy:
		\begin{equation}
            \label{eq:convergence-normal-measures}
    		\frac{e_\perp}{2\pi}\,\,d\mathrm{Vol}_{\Sigma}\,d\mathcal{L}^2(z)
    		\weakto
    		\mu=\,d\mathrm{Vol}_{\Sigma_0}(x)\sum_a\delta_{V_a(x)}.
		\end{equation}

		
		\emph{Step 3. The limiting mixed components of $J$.}
		The pointwise estimate for $j_{\epsilon,i}$ in Step 2 and
		(\ref{eqn:rescaled-mixed-energy-bound}) control the total variation
		of the vector valued measures
		$j_{\epsilon,i}\,d\mathrm{Vol}_{\Sigma}\,d\mathcal{L}^2(z)$.
		Cauchy-Schwarz and $\int|z|^2e_\perp\leq1$ also bound their mass on
		$\{|z|>R\}$ by $C/R$. Choose a subsequence realizing the lower limit
		of the mixed energy integral in (\ref{eqn:rescaled-mixed-energy-bound}),
		and pass to a further subsequence such that
		\[
		j_{\epsilon,i}\,d\mathrm{Vol}_{\Sigma}\,d\mathcal{L}^2(z)
		\weakto j_i
		\]
		weakly as vector valued measures.
		The idea is to \emph{pass the continuity equation to the limit and control the
			derivatives of $V$ by the limiting flux}. We first show that each
		$j_i$ is absolutely continuous with respect to $\mu$,
		with density $v_i\in L^2(\mu)$ satisfying
		(\ref{eqn:limiting-velocity-bound}).
		
		The normal stress tensor of the rescaled fields is
		\[
		(S_\perp)_{\alpha\beta}
		=e_\perp\delta_{\alpha\beta}
		-2\operatorname{Re}(D_\alpha u\,\overline{D_\beta u})
		-2\delta^2\sum_{\gamma=1}^2F_{\alpha\gamma}F_{\beta\gamma},
		\qquad \alpha,\beta=1,2.
		\]
		Rescaling the estimate of Lem.~\ref{lem:stress-energy-estimate} gives
		\begin{equation}\label{eqn:rescaled-stress-L1}
			\int_{N\Sigma} |S_\perp|
			\leq C\left(\int_{N\Sigma} e_\perp\right)^{1/2}\mathcal{E}_\epsilon^{1/2}
			\to0.
		\end{equation}
		For a normal vector $\zeta_i$, the stress tensor satisfies
		\begin{equation}\label{eqn:normal-stress-identity}
			|(\zeta_i)_2D_1u-(\zeta_i)_1D_2u|^2
			+\frac{(1-|u|^2)^2}{4\delta^2}|\zeta_i|^2
			=\frac12\left(e_\perp|\zeta_i|^2+S_\perp(\zeta_i,\zeta_i)\right).
		\end{equation}
		The formula for $J_{i\alpha}$ in (\ref{eqn:vorticity-components}) and Cauchy--Schwarz give
		\[
		\begin{aligned}
			\pi \,\zeta_i\cdot j_{\epsilon,i}
			&\leq |D_i u|\,|(\zeta_i)_2D_1u-(\zeta_i)_1D_2u| + \left|\frac{1-|u|^2}{2}\right|\,|\zeta_i|  \left(\sum_\alpha|F_{i\alpha}|^2\right)^{1/2} \\
			&\leq \left( |D_i u|^2 + \delta^2 \sum_\alpha|F_{i\alpha}|^2 \right)^{1/2} \left( |(\zeta_i)_2D_1u-(\zeta_i)_1D_2u|^2 + \frac{(1-|u|^2)}{4\delta^2}\,|\zeta_i|^2 \right)^{1/2}
		\end{aligned}
		\]
		Substituting (\ref{eqn:normal-stress-identity}), summing over $i$, integrating, and using Cauchy--Schwarz, we obtain
		\[
			\int \pi \sum_i \,\zeta_i\cdot j_{\epsilon,i}
			\leq \left( \int \sum_i |D_i u|^2 + \delta^2 \sum_{i,\alpha}|F_{i\alpha}|^2 \right)^{1/2} \left( \frac12 \int (e_\perp + |S_\perp|) \sum_i |\zeta_i|^2 \right)^{1/2},
		\]
        thus passing to the limit and using \eqref{eq:convergence-normal-measures} and \eqref{eqn:rescaled-stress-L1}, we get
		\[
			\int \sum_i \zeta_i \cdot j_{i}
			\leq \left( \frac{1}{\pi} \liminf_{\epsilon \to 0} \delta^2 T_\epsilon \right)^{1/2} \left( \int \sum_i |\zeta_i|^2 \, d \mu \right)^{1/2}.
		\]
		Invoking the Riesz representation theorem, we deduce that $j_i=v_i\mu$, with
		\begin{equation}\label{eqn:limiting-velocity-bound}
            \int_{\Sigma_0}\sum_{i,a}|v_i(x,V_a)|^2
            = \int_{N\Sigma_0} \sum_{i}|v_i|^2 \, d\mu
            \leq\frac1\pi\liminf_{\epsilon\to0}\delta^2T_\epsilon\leq C.
		\end{equation}

        Now let $h_\epsilon(x) := \left( \frac{1}{\pi} \int_{N_x\Sigma_0} \sum_i |D_i u|^2 + \delta^2 \sum_{i,\alpha} |F_{i\alpha}|^2 \right)^{1/2}$ and let $h$ be any weak $L^2$ limit of $h_\epsilon$. Since $\int_{N_x\Sigma_0} (e_\perp + |S_\perp|) \sum_i |\zeta_i|^2 \to 2\pi \sum_{i,a} |\zeta_i(x,V_a(x))|^2$ in $L^1$, the square roots converge strongly in $L^2$. Thus, applying the above inequalities fiberwise and passing them to the weak limit yields
		\[
			\sum_{i,a} \,\zeta_i(x,V_a(x))\cdot v_i(x,V_a(x)) 
			\leq h(x) \left( \sum_{i,a} |\zeta_i(x,V_a(x))|^2 \right)^{1/2}
            \qquad \text{for a.e.~} x.
		\]
        Doing this for a countable $C^0$-dense set of $\zeta$, we may approximate $v_i$ at almost every $x$, hence $h(x)^2 \geq \sum_{i,a} |v_i(x,V_a(x))|^2$ almost everywhere.


		\emph{Step 4. Derivatives of the limiting centers.}
		Passing to the limit in (\ref{eqn:vorticity-continuity-equation}), we obtain
		\[
		\partial_i\sum_a \psi(x,V_a(x))
		=\sum_a\left(d_z\psi(x,V_a)\cdot v_i(x,V_a)
		+(\partial_i^{\mathrm h}\psi)(x,V_a)\right)
		\]
		in distributions, for $\psi\in C_c^\infty(N\Sigma_0)$, where $d_z\psi$ is the derivative in the normal fibre.
		
		Apply the continuity equation criterion
		\cite[Lem. 8.1.2 and Thm. 8.3.1]{Ambrosio-Gigli-Savare} to the probability measures
		$Q^{-1}\sum_a\delta_{V_a}$ along almost every base coordinate line,
		using a parallel frame of the normal bundle along the line.
		The $L^2$ bound for $V$ and
		(\ref{eqn:limiting-velocity-bound}) give the finite second moments
		and square integrable velocity required by this criterion.
		Since the $2$-Wasserstein distance between these atomic measures is
		$Q^{-1/2}$ times $d_{\mathcal{A}_Q}$, we conclude that $V$ is absolutely
		continuous along almost every such line, with squared covariant speed
		at most $\sum_a|v_i(x,V_a)|^2$.
		In a smooth local frame of the normal bundle, ordinary and covariant
		derivatives differ by terms linear in $V$ with bounded coefficients.
		The ordinary derivatives therefore also lie in $L^2$.
		Applying the characterization of Sobolev functions by absolute continuity
		on lines \cite[Thm. 2.1.4]{Ziemer} to the distances from $V$ to fixed
		$Q$-tuples gives $V\in W^{1,2}$.
		Applying the same argument along the integral curves of each vector field in a local orthonormal frame of $T\Sigma_0$ gives
		\[
		\sum_a|\nabla_i V_a|^2
		\leq\sum_a|v_i(x,V_a)|^2
		\qquad\text{almost everywhere}.
		\]
		Here the covariant derivatives are understood in the $Q$-valued
		sense of \cite[Prop. 2.17]{DeLellis-Spadaro}. We sum over $i$ and
		integrate over $\Sigma_0$. Together with
		(\ref{eqn:limiting-velocity-bound}), this gives
		\begin{equation}\label{eqn:jacobi-dirichlet-lower-bound}
            \pi\int_{\Sigma_0}\sum_a|\nabla V_a|^2
            \leq\pi\int_{\Sigma_0}\sum_{i,a}|v_i(x,V_a)|^2
            \leq\liminf_{\epsilon\to0}\delta^2T_\epsilon.
		\end{equation}

		\emph{Step 5. Vanishing of the Jacobi energy.}
		By Prop.~\ref{prop:energy-and-second-moments},
		\[
		\frac{E_\epsilon-2\pi Q\mathrm{Vol}(\Sigma)}{r_\epsilon^2}
		=\frac{\mathcal{E}_\epsilon}{r_\epsilon^2}+\delta^2T_\epsilon
		-\frac12\int_{\Sigma}\langle\mathcal{R}_\Sigma,M_\epsilon\rangle+o(1).
		\]
		By the convergence of second moments and
		$\mathcal{R}_\Sigma\to\mathcal{R}$, the curvature term tends to
		$-\pi\int_{\Sigma_0}\sum_a\mathcal{R}(V_a,V_a)$.
		The derivative bound (\ref{eqn:jacobi-dirichlet-lower-bound})
		and $\mathcal{E}_\epsilon\geq0$ show that the liminf of the normalized energy excess is at least 
		$\pi\mathscr{J}_Q(V)$. The energy upper bound (\ref{eqn:minimum-energy-upper-bound}),
		together with $\mathrm{Vol}(\Sigma)\geq\mathrm{Vol}(\Sigma_0)$, bounds the normalized
		excess above by $C\delta^2\to0$. Consequently,
		\[
		0\leq\pi\mathscr{J}_Q(V)
		\leq\liminf_{\epsilon \to 0}\frac{E_\epsilon-2\pi Q\mathrm{Vol}(\Sigma)}{r_\epsilon^2}
		\leq0.
		\]
		Here the first inequality is Cor.~\ref{cor:jacobi-nonnegative}.
		Thus $\mathscr{J}_Q(V)=0$, \eqref{eq:asymptotic-energy-jacobi} is verified, and equality holds throughout (\ref{eqn:jacobi-dirichlet-lower-bound}).
       This implies, by weak lower semicontinuity of the norm,
        \[
            \frac{1}{\pi} \liminf_{\epsilon \to 0} \delta^2 T_\epsilon
            \geq \liminf_{\epsilon \to 0} \int_{\Sigma_0} h_\epsilon^2
            \geq \int_{\Sigma_0} h^2
            \geq \int_{\Sigma_0} \sum_{i,a} |v_i(x, V_a(x))|^2
            =  \frac{1}{\pi} \liminf_{\epsilon \to 0} \delta^2 T_\epsilon,
        \]
        so in fact $h_\epsilon \to h$ strongly in $L^2$ and $h(x)^2 = \sum_{i,a}|v_i(x,V_a)|^2 = \sum_a|\nabla V_a|^2$.
		Finally (\ref{eqn:main-intermediate-mixed-convergence}) follows upon rescaling back to 
		$y=r_\epsilon z$.
	\end{proof}

	\begin{cor}\label{cor:large-displacement-alternative}
		Under the hypotheses of Prop.~\ref{prop:jacobi-fields-from-rescaled-vortex-centres},
		alternative \textup{(i)} of Thm.~\ref{thm:main} holds.
	\end{cor}
	
	\begin{proof}
		By Prop.~\ref{prop:jacobi-fields-from-rescaled-vortex-centres} and (\ref{eqn:full-normal-energy-comparison}),
		we have weak convergence of measures:
		\[
		\mu_\epsilon^{(r_\epsilon)}\weakto
		2\pi\,d\mathrm{Vol}_{\Sigma_0}(x)\sum_a\delta_{V_a(x)}.
		\]
		It remains to prove that $V$ is centered.
		The second moment bound for the full energy gives
		$\int_{|z|>R}|z|\,d\mu_\epsilon^{(r_\epsilon)}\leq C/R$.
		For every Jacobi field $\psi\in\mathcal{K}$, we may therefore divide
		(\ref{eqn:reference-orthogonality}) by $r_\epsilon$ and pass to the limit:
		\[
		\int_{\Sigma_0}\left\langle\sum_aV_a,\psi\right\rangle
		\,d\mathrm{Vol}_{\Sigma_0}=0.
		\]
		Thus the barycenter $\overline V=Q^{-1}\sum_aV_a$ satisfies
		$\overline V\perp\mathcal{K}$. On the other hand,
		\[
		0=\mathscr{J}_Q(V)=Q\mathscr{J}_1(\overline V)
		+\mathscr{J}_Q\left(\sum_a[\![V_a-\overline V]\!]\right).
		\]
		Both terms are nonnegative, so $\overline V\in\mathcal{K}$, and hence $\overline V=0$.
	\end{proof}


	\section{Compactness and convergence to vortex sections}
	\label{sect:compactness-and-convergence-to-vortex-sections}

	The horizontal  energy controls the variation of the  restrictions of the fields to the normal fibres modulo gauge, \emph{including the bad fibres}, where the projection to vortices is unavailable. From this control we extract a $W^{1,2}$ section of the moduli bundle and prove the Dirichlet lower bound.

	\subsection{Compactness and the energy lower bound}
	\label{sect:compactness-and-energy-lower-bound}

	Throughout this subsection, assume $r_\epsilon=O(\epsilon)$ and write
	$a=a_\epsilon$.
	Express the modified fields in normal coordinates about $\Sigma_a$
	and rescale each normal fibre by $y=\epsilon z$. Pull the rescaled fields
	back to $N\Sigma_0$ by the bundle isometry $P_a$ and denote the resulting pairs by
	$(\widetilde u_\epsilon,\widetilde A_\epsilon)$.
	Their energies are computed with the pulled back reference metrics and
	connections, which converge smoothly to those of $\Sigma_0$.
	Write $e_\perp$ for the rescaled normal energy density, including
	the Jacobian factor $\epsilon^2$, so its fibre integral is unchanged.
  Discarding the purely horizontal term in the energy of $(\tilde u, \tilde A)$, which involves an additional $\epsilon^2$ coefficient, we get that
		\[
		\int_{N\Sigma_0}\sum_i\left(
		|\widetilde D_i\widetilde u|^2+
		\sum_\alpha|\widetilde F_{i\alpha}|^2\right)
		\leq T_\epsilon.
		\]

	Recall that, by Prop.~\ref{prop:energy-and-second-moments}, $\mathcal{E}_\epsilon=O(\epsilon^2)$ and $T_\epsilon=O(1)$. Together with the definition of $r_\epsilon$, this gives
	\begin{equation}\label{eqn:vortex-scale-moment-and-energy-bound}
		\int_{N\Sigma_0}\left[|z|^2e_\perp+\sum_i\left(
		|\widetilde D_i\widetilde u_\epsilon|^2+\sum_\alpha|\widetilde F_{\epsilon,i\alpha}|^2
		\right)\right]\leq C.
	\end{equation}
	Let $\mathcal{G}\subset\Sigma_0$ be the good set from
	Section~\ref{sect:compactness-of-second-moments},  pulled back to $\Sigma_0$.
	For $x\in\mathcal{G}$, let $q_\epsilon(x)$ be the vortex obtained
	by applying the projection $P$ to the rescaled fields on
	$N_x\Sigma_0$.
	
	For a vortex $q=[(\phi,a)]$, recall the $L^2$ distance modulo gauge,
	\[
	d_2\left((u,A),q\right)
	=\inf_g\left(\norm{u-g\phi}_2^2+
	\norm{A-a-ig^{-1}dg}_2^2\right)^{1/2},
	\]
	where the norms are taken over the whole normal fibre and $g$ ranges
	over smooth $S^1$-valued gauge transformations.

	\begin{lem}[Compactness and the Dirichlet lower bound]\label{lem:compactness-and-dirichlet-lower-bound}
		There exists a section $\sigma\in W^{1,2}(\Sigma_0;\mathcal{M}_Q(N\Sigma_0))$ such that, after passing to a subsequence,
		\begin{equation}\label{eqn:quotient-integral-convergence}
			\int_{\Sigma_0}
			d_2\left((\widetilde u_\epsilon,\widetilde A_\epsilon)|_{N_x\Sigma_0},
			\sigma(x)\right)^2\,d\mathrm{Vol}_{\Sigma_0}\to0.
		\end{equation}
        Moreover, any weak limit $h$ of the functions
        \[
            h_\epsilon(x) := \left( \int_{N_x\Sigma_0} \sum_i|\widetilde D_i\widetilde u_\epsilon|^2+\sum_{i,\alpha}|\widetilde F_{\epsilon,i\alpha}|^2\right)^{1/2}
        \]
        satisfies $h^2 \geq |\nabla\sigma|_G^2$ and, in particular,
		\begin{equation}\label{eqn:vortex-section-dirichlet-lower-bound}
            \liminf_{\epsilon \to 0} \int_{N\Sigma_0} \sum_i |\widetilde D_i\widetilde u_\epsilon|^2 + \sum_{i\alpha} |\widetilde F_{\epsilon,i\alpha}|^2 \geq \int_{\Sigma_0} |\nabla \sigma|_G^2.
		\end{equation}
        
	\end{lem}
	
	\begin{proof}
		We shall apply Rellich compactness to the real valued functions
		\[
		x\longmapsto
		d_2\left((\widetilde u_\epsilon,\widetilde A_\epsilon)|_{N_x\Sigma_0},q\right),
		\]
		where $q$ ranges over a countable dense family of vortices in each local trivialization of the normal bundle. The horizontal energy will control their weak derivatives on the whole base, and the moment bound and vanishing excess will then identify the limit as a section of the vortex bundle.

		By the cutoff  construction of Lem.~\ref{lem:exterior-decay-and-extension}
		and a gauge transformation matching the phases at infinity, each fibre
		configuration has finite $d_2$ distance to any fixed vortex $q$.
		To estimate the derivative of this distance in the direction $e_i$,
		choose a frame of the normal bundle parallel along the integral curves of $e_i$
		and a gauge with $\widetilde A_{\epsilon,i}=0$. In this frame and gauge,
		\[
		\widetilde D_i\widetilde u_\epsilon=\partial_i\widetilde u_\epsilon,
		\qquad
		\widetilde F_{\epsilon,i\alpha}
		=\partial_i\widetilde A_{\epsilon,\alpha}.
		\]
		The distance to $q$ changes by at most the $L^2$ distance between
		the fibre configurations, so
		\begin{equation}\label{eqn:configuration-distance-derivative}
			\left|\partial_i d_2((\widetilde u_\epsilon,\widetilde A_\epsilon),q)\right|^2
			\leq\int_{N_x\Sigma_0}\left(
			|\widetilde D_i\widetilde u_\epsilon|^2+
			\sum_\alpha|\widetilde F_{\epsilon,i\alpha}|^2\right).
		\end{equation}
		This estimate holds on every fibre. In a fixed local orthonormal frame
		of the normal bundle,
		the covariant derivative of the  fibre configuration differs from its
		ordinary derivative by the infinitesimal rotation induced by the normal
		bundle connection.
		The calculation in the proof of Lem.~\ref{lem:moment-map-and-translations}
		bounds the squared $L^2$ norm of this term modulo gauge by
		$C\int_{N_x\Sigma_0}|z|^2e_\perp$.
		Together with (\ref{eqn:vortex-scale-moment-and-energy-bound}), this gives uniform
		local $L^2$ bounds for the weak derivatives of the distance functions.

		On $\Sigma_0\setminus\mathcal{G}$, the excess energy
		$\mathcal{E}(x)=\int_{N_x\Sigma_0}e_\perp-2\pi Q$ is at least
		$\delta_Q$. Hence
		\[
		|\Sigma_0\setminus\mathcal{G}|
		\leq\delta_Q^{-1}\mathcal{E}_\epsilon\to0.
		\]
		On $\mathcal{G}$, quantitative stability and
		Cor.~\ref{cor:vorticity-moments} give
		\begin{equation}\label{eqn:good-fibre-vortex-approximation}
            \int_{\mathcal{G}}
            d_2((\widetilde u_\epsilon,\widetilde A_\epsilon),q_\epsilon)^2
            \leq C_Q\mathcal{E}_\epsilon\to0,
            \qquad
            \sup_\epsilon\int_{\mathcal{G}}\Tr M_2(q_\epsilon)<\infty.
		\end{equation}

		By (\ref{eqn:vortex-size}) and
		(\ref{eqn:good-fibre-vortex-approximation}), each distance function
		is uniformly bounded in $L^2(\mathcal{G})$.
		Since $|U\cap  \mathcal{G}|\geq\frac{1}{2}|U |$ for small $\epsilon$ in each fixed coordinate ball $U$, Poincar\'e's inequality and the
		derivative bound give uniform $W^{1,2}(U)$ bounds.  After passing to a subsequence, 
		a diagonal Rellich compactness argument gives strong $L^2$ convergence
		of the distance functions  $	d_2\left((\widetilde u_\epsilon,\widetilde A_\epsilon)|_{N_x\Sigma_0},q\right)$  for every $q$ in the chosen countable dense
		family, hence for all $q$ by an approximation argument (since the distance function is continuous in $q$).  By removing a fixed null set of $x\in \Sigma_0$, 
		we can also require pointwise convergence of all these distance functions.
		For the chosen subsequence $\epsilon_j\to0$, write $q_j=q_{\epsilon_j}$.
		By the second estimate in (\ref{eqn:good-fibre-vortex-approximation}), together with Fatou's lemma, after excluding another null set from $\Sigma_0$, we have, for every remaining $x$,
		\[
		\liminf_{j\to\infty}   \Tr M_2(q_j(x))<\infty.
		\]
		We fix this subsequence for now.

		For each such $x$, the properness of $ \Tr M_2$ on the vortex moduli space allows us to find a further subsequential limit $\sigma(x)$, such that $d_G(  q_j(x), \sigma(x) )\to 0$. This subsequence may a priori depend on $x$. Since $d_2\leq d_G$, we have 	$d_2(q_j(x), q)\to d_2(\sigma(x), q)$ for every fixed $q$. But on the fixed subsequence, we already achieved the pointwise convergence of $d_2(q_j(x), q)$ for all $q$ and all $x$ outside the fixed null set, so the limit function $d_2(\sigma(x), q)$ is independent of the further subsequence. In particular, $\sigma(x)$ is already uniquely determined by the fixed subsequence, since the reference vortex $q$ is arbitrary. This gives a well defined section $\sigma(x)$ at a.e. $x\in \Sigma_0$.


		For any fixed vortex $q$, the triangle inequality gives
		\[
		d_2((\widetilde u_\epsilon,\widetilde A_\epsilon),\sigma)^2
		\leq 2d_2((\widetilde u_\epsilon,\widetilde A_\epsilon),q)^2
		+2d_2(\sigma,q)^2.
		\]
		The terms on the right are \emph{uniformly integrable} by the 
		$L^2$ convergence of the distance functions,  and the $L^2$ bound for $\sigma$.
		This proves (\ref{eqn:quotient-integral-convergence}) by Vitali's theorem.

		It remains to prove the Dirichlet lower bound. Take any subsequence for which $h_\epsilon \weakto h$ and also the weak $L^2$ limits
		\[
    		h_{i,\epsilon} := \left[\int_{N_x\Sigma_0}\left(
    		|\widetilde D_i\widetilde u_\epsilon|^2+
    		\sum_\alpha|\widetilde F_{\epsilon,i\alpha}|^2\right)\right]^{1/2}
    		\weakto h_i
		\]
        exist.
		Choose a frame of the normal bundle parallel along $e_i$ and hold $q$ fixed in this frame. Strong $L^2$ convergence of the distance functions identifies the weak limit of their derivatives along $e_i$ as $\partial_i d_2(\sigma,q)$. Taking the weak limit in the derivative bound (\ref{eqn:configuration-distance-derivative}) gives
		\[
		|\partial_i d_2(\sigma,q)|\leq h_i\qquad\text{a.e.}
		\]
		Applying Fubini to the countable family of distance functions, we obtain, locally along almost every integral curve of $e_i$,
		\[
		|d_2(\sigma(t),q)-d_2(\sigma(s),q)|
		\leq\int_s^t h_i(\tau)\,d\tau
		\]
		for a.e. $s<t$ and every $q$ in this family. Continuity in $q$ extends
		the estimate to every vortex $q$. Fixing $s$ and taking $q=\sigma(s)$ gives
		\[
		d_2(\sigma(s),\sigma(t))\leq\int_s^t h_i(\tau)\,d\tau.
		\]
		Apply Cor.~\ref{cor:gauge-metric-comparison} on each subinterval of a partition of $[s,t]$. By the preceding bound, the sum of the quadratic errors tends to zero as the mesh tends to zero. Therefore, by triangle inequality,
		\[
		d_G(\sigma(s),\sigma(t))\leq\int_s^t h_i(\tau)\,d\tau.
		\]
		The restriction of $\sigma$ to each such curve is initially defined only a.e. The bound  above and completeness of $(\mathcal{M}_Q,G)$ give a unique continuous representative on the entire curve. This representative is absolutely continuous, with $|\nabla_{e_i}\sigma|_G\leq h_i$ a.e. The pointwise weak lower semicontinuity of the Euclidean norm now gives $h \geq \sqrt{\sum_i h_i^2} \geq |\nabla \sigma|_G$, hence $\sigma\in W^{1,2}$. At last, the weak lower semicontinuity of the $L^2$ norm yields (\ref{eqn:vortex-section-dirichlet-lower-bound}).
	\end{proof}

	\begin{prop}\label{prop:core-compactness}
		Along the subsequence in Lem.~\ref{lem:compactness-and-dirichlet-lower-bound}, the second moments of the normal energy
        converge to $M_2(\sigma)$:
		\begin{equation}\label{eqn:vortex-scale-moment-convergence}
			\int_{N_x\Sigma_0}z\otimes z\,e_\perp (\widetilde u_\epsilon,\widetilde A_\epsilon)
			\to M_2(\sigma(x))\quad\text{in }L^1(\Sigma_0).
		\end{equation}
		On $\mathcal{G}$, the rescaled fields converge modulo gauge to the
		vortices represented by $\sigma$, with
		\begin{equation}\label{eqn:strong-fibre}
			\int_{\mathcal{G}}\inf_g
			\norm{g\cdot(\widetilde u_\epsilon,\widetilde A_\epsilon)
				-(\phi,a)}_{H^1_{\sigma(x)}}^2
			\,d\mathrm{Vol}_{\Sigma_0}\to0.
		\end{equation}
		Here $\sigma(x)=[(\phi,a)]$, the norm is taken over the entire fibre $N_x\Sigma_0$,
		and the infimum is over smooth  gauge transformations on that fibre.
		After a further subsequence, this convergence holds on a.e. normal plane.
	\end{prop}
	
	\begin{proof}
		Since $r_\epsilon=O(\epsilon)$,  we can apply Lem.~\ref{lem:moment-compactness} with $\epsilon$ in place of $r_\epsilon$.
        By (\ref{eqn:projected-moment-identification}), the normal energy moments differ from $M_2(q_\epsilon)$ by a term tending to zero in $L^1(\mathcal{G})$, and their  contribution on the bad set vanishes. Extend $M_2(q_\epsilon)$ by zero outside $\mathcal{G}$. Since the energy moments are uniformly integrable by Lem.~\ref{lem:moment-compactness}, also $\Tr M_2(q_\epsilon)$ is uniformly integrable on $\Sigma_0$. Since $q_\epsilon\to\sigma$ a.e. by Lem.~\ref{lem:compactness-and-dirichlet-lower-bound}, Vitali's theorem implies $M_2(q_\epsilon)\to M_2(\sigma)$ in $L^1(\Sigma_0)$, proving (\ref{eqn:vortex-scale-moment-convergence}). The bound
		\[
		d_G(q_\epsilon,\sigma)^2
		\leq C_Q\left(1+\Tr M_2(q_\epsilon)+\Tr M_2(\sigma)\right)
		\]
		from (\ref{eqn:vortex-size}),  together with a.e.~convergence, then yields $\int_{\mathcal{G}}d_G(q_\epsilon,\sigma)^2\to0$ again by Vitali's theorem.
		
		For $x\in\mathcal{G}$, take a minimizing $G$-geodesic $q(t)$,
		$0\leq t\leq1$, from $\sigma(x)$ to $q_\epsilon(x)$.
		Choose representatives $(\phi_t,a_t)$ of $q(t)$, starting at $(\phi,a)$,
		whose velocity is orthogonal to infinitesimal gauge transformations.
		By Thm.~\ref{thm:quantitative-stability-and-projection},
		\begin{equation}
            \label{eq:approx-field-vortex}
    		\inf_g\norm{g\cdot(\widetilde u_\epsilon,\widetilde A_\epsilon)
    		-(\phi_1,a_1)}_{H^1_{q_\epsilon(x)}}^2
    		\leq C_Q\mathcal{E}(x).
		\end{equation}
		The
        elliptic estimates \eqref{eq:higher-regularity-linearized} for the linearized vortex equations give
		\[
		\| \dot\phi_t \|_2 + \| \dot a_t \|_{H^1}
		\leq C_Q \| (\dot\phi_t, \dot a_t) \|_2 = C_Q|\dot q(t)|_G.
		\]
		Integrating along the path yields
		\[
    		\| \phi_1-\phi \|_2 + \| a_1-a \|_{H^1}
    		\leq C_Q\int_0^1|\dot q(t)|_G\,dt
    		=C_Qd_G(q_\epsilon,\sigma),
		\]
        and these bounds together with Lem.~\ref{lem:covariant-derivative-L2} estimate the remaining term:
		\[
    		\| D_{a}(\phi_1-\phi) \|_2^2
            \leq C_Q (d_G(q_\epsilon,\sigma)^2 + \mathcal{E}(x)).
    		\]
		Combining these estimates with \eqref{eq:approx-field-vortex}, we obtain
		\[
		\inf_g\norm{g\cdot(\widetilde u_\epsilon,\widetilde A_\epsilon)
			-(\phi,a)}_{H^1_{\sigma(x)}}^2
		\leq C_Q\left(\mathcal{E}(x)+d_G(q_\epsilon,\sigma)^2\right).
		\]
		After integration over $\mathcal{G}$, the RHS tends to zero,
		proving (\ref{eqn:strong-fibre}). Since
		$|\Sigma_0\setminus\mathcal{G}|\to0$, the a.e. assertion follows
		after passing to a further subsequence.
	\end{proof}

	\begin{cor}[Weighted convergence of the energy density]
		\label{cor:weighted-energy-convergence}
		For the sequence in Prop.~\ref{prop:core-compactness},
		\[
		\int_{N\Sigma_0}(1+|z|^2)
		\left|e_\perp-e_1(\sigma)\right|
		\,d\mathrm{Vol}_{\Sigma_0}\,d\mathcal{L}^2(z)\to0.
		\]
	\end{cor}
	
	\begin{proof}
		The strong covariant $H^1$ convergence in Prop.~\ref{prop:core-compactness}
		and the uniform fibre energy bound on $\mathcal{G}$ give
		$e_\perp\to e_1(\sigma)$ in $L^1$ over the good set.
		Over the bad set, the integral of $e_\perp+e_1(\sigma)$ is at most
		$4\pi Q|\Sigma_0\setminus\mathcal{G}|+\mathcal{E}_\epsilon\to0$.
		Thus the unweighted $L^1$ convergence holds on all of $N\Sigma_0$.
		
		For fixed $R$, the weight $1+|z|^2$ is bounded on $\{|z|\leq R\}$,
		so the preceding $L^1$ convergence gives
		\[
		\int_{|z|\leq R}(1+|z|^2)|e_\perp-e_1(\sigma)|\to0.
		\]
		Together with the convergence of the integrated second moments, which follows from taking the trace in \eqref{eqn:vortex-scale-moment-convergence}, this implies
		\[
		\limsup_{\epsilon\to0}
		\int_{|z|>R}(1+|z|^2)|e_\perp-e_1(\sigma)|
		\leq 2\int_{|z|>R}(1+|z|^2)e_1(\sigma).
		\]
		The RHS tends to zero as $R\to\infty$, proving the claim.
	\end{proof}


	\subsection{Proof of the main theorem}
	\label{sect:proof-of-the-main-theorem}

	We match the lower bound on $E_\epsilon$ from compactness with its upper bound from vortex competitors on $\Sigma_0$. Their equality gives the energy expansion and shows that the limiting section minimizes $\mathcal{F}_{\Sigma_0}$.

	\begin{proof}[Proof of Thm.~\ref{thm:main}]
		\emph{Step 1: Compactness.}
		Write $\Sigma_j$ and $r_j$ for the reference submanifold and displacement
		scale chosen in Section~\ref{sect:reference-submanifolds-and-reverse-poincare-inequality} at parameter
		$\epsilon_j$. If $r_j/\epsilon_j\to\infty$,
		Cor.~\ref{cor:large-displacement-alternative} proves alternative \textup{(i)}.
		After passing to a subsequence, we may therefore assume
		$r_j=O(\epsilon_j)$.
		
		Rescale the modified fields on $N\Sigma_j$ by $y=\epsilon_j z$ and pull them back to $N\Sigma_0$ as in Section~\ref{sect:compactness-and-energy-lower-bound}. Lem.~\ref{lem:compactness-and-dirichlet-lower-bound} and Prop.~\ref{prop:core-compactness} then give a section $\sigma\in W^{1,2}$ and the convergence (\ref{eqn:strong-fibre}). The second moments of the normal energy density converge to $M_2(\sigma)$ in $L^1(\Sigma_0)$. The cutoff in Lem.~\ref{lem:exterior-decay-and-extension} leaves the original fields unchanged in a fixed smaller  tubular neighbourhood of $\Sigma_0$. Each fixed rescaled disk lies in this neighbourhood for all sufficiently large $j$, so the original fields have the same strong covariant $H^1$ convergence modulo gauge on every fixed rescaled disk.
		
		By definition of $r_j$, the second moment of the normal energy about
		$\Sigma_j$ is $O(\epsilon_j^2)$.
		Since $r_j/\epsilon_j$ is bounded,
		(\ref{eqn:full-normal-energy-comparison}) remains valid with weight
		$1+|y|^2/\epsilon_j^2$, so the second moment of the full energy obeys
		the same bound.
		Thus (\ref{eqn:main-bounds}) holds with $\Sigma_j$ in place of $\Sigma_0$.

		\emph{Step 2: Energy comparison and centering.}
		The energy expansion (\ref{eqn:moving-energy-expansion}), the Dirichlet
		lower bound \eqref{eqn:vortex-section-dirichlet-lower-bound}, and convergence of the
		second moments imply the first inequality below. The second follows from the
		area inequality
		$\mathrm{Vol}(\Sigma_j)\geq\mathrm{Vol}(\Sigma_0)$, and the third from
		Cor.~\ref{cor:recovery-upper}:
		\[
		\begin{aligned}
			\mathcal{F}_{\Sigma_0}(\sigma)
			&\leq\liminf_j
			\frac{E_{\epsilon_j}-2\pi Q\mathrm{Vol}(\Sigma_j)}{\epsilon_j^2}\\
			&\leq\limsup_j
			\frac{E_{\epsilon_j}-2\pi Q\mathrm{Vol}(\Sigma_0)}{\epsilon_j^2}
			\leq\inf_{\tau \in W^{1,2}} \mathcal{F}_{\Sigma_0}(\tau)
			\leq\mathcal{F}_{\Sigma_0}(\sigma).
		\end{aligned}
		\]
		All inequalities are therefore equalities, and $\sigma$ minimizes
		$\mathcal{F}_{\Sigma_0}$ among all $W^{1,2}$ sections of the moduli bundle. The equality forces both
		quotients to converge to $\mathcal{F}_{\Sigma_0}(\sigma)$, proving the energy
		expansion (\ref{eqn:main-asymptotic}). Their difference tends to zero, so
		$\mathrm{Vol}(\Sigma_j)-\mathrm{Vol}(\Sigma_0)=o(\epsilon_j^2)$.
		
		It remains to show that $\sigma$ is centered.
		Let $c(x)$ be the center of $\sigma(x)$.
		By Cor.~\ref{cor:weighted-energy-convergence} and
		(\ref{eqn:full-normal-energy-comparison}), we may divide
		(\ref{eqn:reference-orthogonality}) by $\epsilon_j$ and pass to the
		limit to obtain
		\[
		\begin{aligned}
			0&=\int_{\Sigma_0}\left\langle
			\int_{N_x\Sigma_0}z\,e_1(\sigma(x))\,d\mathcal{L}^2(z),
			\psi(x)\right\rangle\,d\mathrm{Vol}_{\Sigma_0}\\
			&=2\pi Q\int_{\Sigma_0}\langle c,\psi\rangle\,d\mathrm{Vol}_{\Sigma_0}
		\end{aligned}
		\]
		for every $\psi\in\mathcal{K}$, where the second equality follows from the
		fibrewise first moment identity. Hence $c\perp\mathcal{K}$ in
		$L^2(\Sigma_0)$.
		Writing $\sigma^0$ for the centered part, Lem.~\ref{lem:centre-splitting}
		gives
		\[
		\mathcal{F}_{\Sigma_0}(\sigma)=\pi Q\mathscr{J}_1(c)+\mathcal{F}_{\Sigma_0}(\sigma^0),
		\qquad \mathscr{J}_1(c)\geq0.
		\]
		Since $\sigma$ minimizes $\mathcal{F}_{\Sigma_0}$, this splitting forces
		$\mathscr{J}_1(c)=0$. Hence $c\in\mathcal{K}$, so $c=0$ by orthogonality.
		Thus the minimum is attained by a centered section.

		\emph{Step 3: Strong  convergence of the mixed energy.}
        Recall that $h_j := h_{\epsilon_j}$ denotes the square root of the tangential energy on the fibers, and let $h$ be any weak limit of these.
		Divide the energy decomposition (\ref{eqn:moving-energy-expansion}) by
		$\epsilon_j^2$ and substitute (\ref{eqn:main-asymptotic}) and
		$\mathrm{Vol}(\Sigma_j)-\mathrm{Vol}(\Sigma_0)=o(\epsilon_j^2)$ from Step~2.
		The curvature term converges by Cor.~\ref{cor:weighted-energy-convergence},
		yielding
		\[
    		\frac{\mathcal{E}_{\epsilon_j}}{\epsilon_j^2}
    		+\int_{\Sigma_j} h_j^2
    		+\epsilon_j^2\int_{N\Sigma_j}
    		\sum_{i<k}|(\widetilde{F_j})_{ik}|^2
    		\to\int_{\Sigma_0}|\nabla\sigma|_G^2.
		\]
		The first and third terms are nonnegative, and (\ref{eqn:vortex-section-dirichlet-lower-bound}) bounds the lower limit of the middle term from below by the RHS. Hence $\mathcal{E}_{\epsilon_j}=o(\epsilon_j^2)$, the purely horizontal
		curvature term tends to zero, and
		\[
            \lim_{j\to\infty} \int_{\Sigma_0} h_j^2
            = \lim_{j\to\infty} \int_{\Sigma_j} h_j^2
            = \int_{\Sigma_0}|\nabla\sigma|_G^2
            \leq \int_{\Sigma_0} h^2
            \leq \liminf_{j\to\infty} \int_{\Sigma_0} h_j^2.
        \]
		Here the change of reference metrics from $\Sigma_j$ to $\Sigma_0$ is justified by smooth convergence. Thus equality holds, which implies that $|\nabla \sigma|_G$ is the unique strong $L^2$ limit of $h_j$, and \eqref{eqn:main-mixed-convergence} follows. This completes the proof of alternative \textup{(ii)}.
	\end{proof}


	\section{K\"ahler vortices and prescribed divisors}\label{sect:kahler-vortices-and-prescribed-divisors}

	We now use K\"ahler  geometry to construct abelian Higgs minimizers
	converging to \emph{any prescribed effective divisor}. Let $(M,\omega)$ be a closed connected K\"ahler
	manifold of complex dimension $n\geq2$, with
	$d\mathrm{Vol}_g=\omega^n/n!$.

	\subsection{Minimizers with a prescribed divisor}
	\label{sect:minimizers-with-a-prescribed-divisor}

	
	\begin{thm}[Bradlow {\cite[Thm. 4.3]{Bradlow}}]
		\label{thm:bradlow}
		Let $D$ be an effective divisor on $M$, and let $u$ be the canonical
		holomorphic section of the holomorphic line bundle $L=\mathcal{O}(D)$.
		For $\epsilon>0$, there is a smooth Hermitian metric $h$ on $L$
		whose Chern connection $A$ satisfies
		\begin{equation}\label{eqn:kahler-vortex-equations}
			\Lambda_\omega F_A=-\frac{1-|u|_h^2}{2\epsilon^2}
		\end{equation}
		if and only if
		\begin{equation}\label{eqn:bradlow-condition}
			\mathrm{Vol}(M)>4\pi\epsilon^2\int_D\frac{\omega^{n-1}}{(n-1)!},
		\end{equation}
		and this metric is unique.
	\end{thm}

	\begin{rmk}
		The identities $F_A^{0,2}=0$ and $\bar\partial_Au=0$ hold by
		construction. Bradlow's normalization is recovered by taking
		$\tau=\epsilon^{-2}$ and $\phi=u/\epsilon$.
	\end{rmk}

	\begin{prop}\label{prop:kahler-vortices}
		Under (\ref{eqn:bradlow-condition}), the pair obtained from
		Thm.~\ref{thm:bradlow} on the fixed Hermitian bundle
		is a global minimizer of (\ref{eqn:energy}),
		with energy
		\begin{equation}\label{eqn:kahler-exact-energy}
			\min E_\epsilon
			=2\pi\int_D\frac{\omega^{n-1}}{(n-1)!}
			-4\pi^2\epsilon^2\int_M c_1(L)^2\wedge\frac{\omega^{n-2}}{(n-2)!}.
		\end{equation}
		As $\epsilon\to0$, the energy measures and curvature currents of these minimizers converge weakly:
		\[
		e_\epsilon(u,A)\,d\mathrm{Vol}_g\weakto 2\pi\norm{[\![D]\!]},
		\qquad -\frac{F_A}{2\pi}\weakto[\![D]\!].
		\]
	\end{prop}
	
	\begin{proof}
		The K\"ahler identities give
		\[
		\int_M|D_Au|^2
		=2\int_M|\bar\partial_Au|^2-\int_M(\Lambda_\omega F_A)|u|^2
		\]
		and
		\[
		|F_A|^2\,d\mathrm{Vol}_g
		=\left((\Lambda_\omega F_A)^2+4|F_A^{0,2}|^2\right)\,d\mathrm{Vol}_g
		-F_A\wedge F_A\wedge\frac{\omega^{n-2}}{(n-2)!}.
		\]
		Completing the square therefore yields
		\begin{equation}\label{eqn:kahler-bogomolny}
			\begin{aligned}
				E_\epsilon(u,A)
				={}&\int_M\left(2|\bar\partial_Au|^2+4\epsilon^2|F_A^{0,2}|^2
				+\epsilon^2\left|\Lambda_\omega F_A+\frac{1-|u|^2}{2\epsilon^2}\right|^2
				\right)\,d\mathrm{Vol}_g \\
				&-\int_M F_A\wedge\frac{\omega^{n-1}}{(n-1)!}
				-\epsilon^2\int_M F_A\wedge F_A\wedge\frac{\omega^{n-2}}{(n-2)!}.
			\end{aligned}
		\end{equation}
		The last two terms depend only on $c_1(L)$ and $[\omega]$.
		For the pair obtained from Thm.~\ref{thm:bradlow}, \emph{all three square terms
			vanish}. It is therefore a global minimizer on the fixed Hermitian
		bundle, and (\ref{eqn:kahler-exact-energy}) follows from Chern-Weil theory.
		
		Write $D=\sum_\ell m_\ell D_\ell$, with $D_\ell$ irreducible.
		Pigati-Stern's compactness theorem \cite[Thm. 6.1]{Pigati-Stern} provides
		subsequential limits $V,T$ supported on the fixed zero set, with
		$\norm{T}\leq\norm{V}$. By constancy, $T$ has constant multiplicity on
		the smooth part of each component. Near a smooth point of $D_\ell$
		that lies on no other component, the prescribed divisor determines the winding number
		$m_\ell$ on a transverse circle. On compact subsets of the complement of the divisor, $|u|\to1$
		uniformly and $D_Au\to0$ in $L^2$, by the same compactness theorem.
		The Stokes calculation in (\ref{eqn:degree-current}) therefore identifies
		this multiplicity with $m_\ell$. The singular locus
		of the reduced divisor has real codimension at least four in $M$ and carries
		no mass of either integral limit. Thus $T=[\![D]\!]$.
		By the energy formula, $\norm{V}(M)=\norm{[\![D]\!]}(M)$, so
		$\norm{T}\leq\norm{V}$ forces $\norm{V}=\norm{[\![D]\!]}$.
	\end{proof}

	Thus every effective divisor, including singular divisors and divisors
	with multiplicities, occurs as the limit of global abelian Higgs
	minimizers on $\mathcal{O}(D)$. Taking $D=Q\Sigma$, with $\Sigma$
	smooth and connected, recovers the setting (\ref{eqn:given-limit}).

	\subsection{The effective functional}
	\label{sect:kahler-effective-functional}
	

	\begin{prop}\label{prop:kahler-effective}
		For a smooth complex hypersurface $\Sigma\subset M$, define $\mathcal{R}$ and $\mathcal{F}_\Sigma$
		by (\ref{eqn:jacobi-curvature}) and (\ref{eqn:effective}) with
		$\Sigma_0$ replaced by $\Sigma$.
		For every $W^{1,2}$ section $\sigma$,
		\begin{equation}\label{eqn:kahler-effective}
			\mathcal{F}_\Sigma(\sigma)
			=2\int_\Sigma|\bar\partial_\nabla\sigma|_G^2
			-4\pi^2Q^2\int_\Sigma c_1(N\Sigma)\wedge
			\frac{\omega^{n-2}}{(n-2)!}.
		\end{equation}
		The minimum is attained by the holomorphic sections of the vortex moduli bundle. In particular, the section whose vortices have all zeros at the origin is a minimizer.
		The minimum value agrees with the
		coefficient of $\epsilon^2$ in (\ref{eqn:kahler-exact-energy}) for $D=Q\Sigma$.
	\end{prop}
	
	\begin{proof}
		Write the normal  bundle connection in a local unitary frame as
		$d+i\omega_N$, with real curvature $F_{N\Sigma}=d\omega_N$.
		For a normal vector $v$, let $S_v$ be the shape operator,
		defined by $\langle S_vX,Y\rangle=\langle\mathrm{II}(X,Y),v\rangle$.
		Complex linearity of $\mathrm{II}$ implies
		$S_{Jv}=JS_v=-S_vJ$. Choose an orthonormal frame
		$e_1,Je_1,\ldots,e_{n-1},Je_{n-1}$ of $T\Sigma$.
		The Gauss-Codazzi-Ricci equations and the K\"ahler curvature symmetries imply
		\[
		\begin{aligned}
			-F_{N\Sigma}(e_a,Je_a)|v|^2
			&=-\langle R(e_a,Je_a)v,Jv\rangle+2|S_ve_a|^2\\
			&=\langle R(v,e_a)e_a,v\rangle
			+\langle R(v,Je_a)Je_a,v\rangle+2|S_ve_a|^2.
		\end{aligned}
		\]
		Summing over $a$ and using $2\sum_a|S_ve_a|^2=|S_v|^2$
		identifies the RHS with $\mathcal{R}(v,v)$ in
		(\ref{eqn:jacobi-curvature}). Thus
		\begin{equation}\label{eqn:kahler-normal-curvature}
			\mathcal{R}(v,v)=-(\Lambda_\omega F_{N\Sigma})|v|^2.
		\end{equation}
		
		For a smooth section $\sigma$, the induced covariant derivative is locally
		\[
		\nabla_X\sigma=d\sigma(X)+\omega_N(X)K(\sigma),
		\]
		where $K$ generates the $S^1$ action on $\mathcal{M}_Q$ induced by
		rotations of $\C$. Expanding the covariant derivatives, we obtain
		\[
		\begin{aligned}
			\Omega_G(\nabla\sigma,\nabla\sigma)
			&=\sigma^*\Omega_G+\omega_N\wedge\sigma^*(\iota_K\Omega_G)\\
			&=\sigma^*\Omega_G-\frac{1}{4}\omega_N\wedge d\left(\Tr M_2(\sigma)\right).
		\end{aligned}
		\]
		Here the term quadratic in $\omega_N$ vanishes because
		$\Omega_G(K,K)=0$, and the second equality is the rotation identity
		(\ref{eqn:rotation-moment}). The product rule and
		$F_{N\Sigma}=d\omega_N$ now imply
		\[
		\Omega_G(\nabla\sigma,\nabla\sigma)+\frac{1}{4}\Tr M_2(\sigma)F_{N\Sigma}
		=\sigma^*\Omega_G+d\left(\frac{1}{4}\Tr M_2(\sigma)\omega_N\right).
		\]
		The LHS is globally  defined, and the local expression on
		the RHS shows that it is closed. Applying the same identity to a
		homotopy of sections over $\Sigma\times[0,1]$ shows that its
		cohomology class is unchanged. Contracting polynomial coefficients to zero
		and using $\Tr M_2(q_0)=4\pi Q^2$ from Lem.~\ref{lem:vortex-moments} gives
		\begin{equation}\label{eqn:kahler-integrated-rotation}
			\begin{aligned}
				\int_\Sigma\Omega_G(\nabla\sigma,\nabla\sigma)\wedge
				\frac{\omega^{n-2}}{(n-2)!}
				={}&\pi Q^2\int_\Sigma F_{N\Sigma}\wedge\frac{\omega^{n-2}}{(n-2)!}\\
				&-\frac14\int_\Sigma\Tr M_2(\sigma)F_{N\Sigma}\wedge
				\frac{\omega^{n-2}}{(n-2)!}.
			\end{aligned}
		\end{equation}
		The energy decomposes on a K\"ahler manifold as
		\[
		|\nabla\sigma|_G^2
		=2|\bar\partial_\nabla\sigma|_G^2
		+2\Lambda_\omega\Omega_G(\nabla\sigma,\nabla\sigma).
		\]
		By (\ref{eqn:kahler-normal-curvature}), $\mathcal{R}$ is
		$-\Lambda_\omega F_{N\Sigma}$ times the normal fibre metric, so
		\[
		\frac12\langle\mathcal{R},M_2(\sigma)\rangle
		=-\frac12\Tr M_2(\sigma)\Lambda_\omega F_{N\Sigma}.
		\]
		Therefore
		\[
		\begin{aligned}
			\mathcal{F}_\Sigma(\sigma)-2\int_\Sigma|\bar\partial_\nabla\sigma|_G^2
			&=2\int_\Sigma\Lambda_\omega\left(\Omega_G(\nabla\sigma,\nabla\sigma)
			+\frac{1}{4}\Tr M_2(\sigma)F_{N\Sigma}\right)\,d\mathrm{Vol}_\Sigma\\
			&=2\int_\Sigma\left(\Omega_G(\nabla\sigma,\nabla\sigma)
			+\frac{1}{4}\Tr M_2(\sigma)F_{N\Sigma}\right)
			\wedge\frac{\omega^{n-2}}{(n-2)!}\\
			&=2\pi Q^2\int_\Sigma F_{N\Sigma}\wedge\frac{\omega^{n-2}}{(n-2)!}\\
			&=-4\pi^2Q^2\int_\Sigma c_1(N\Sigma)\wedge\frac{\omega^{n-2}}{(n-2)!},
		\end{aligned}
		\]
		where the third equality follows from (\ref{eqn:kahler-integrated-rotation}).
		This proves (\ref{eqn:kahler-effective}). The approximation in Prop.~\ref{prop:recovery}
		extends the identity to $W^{1,2}$ sections.
	\end{proof}

	
	\begin{eg}[Strict stability]
		Blow up $\mathbb{CP}^2$ at one point and let $\Sigma$ be the
		exceptional curve. Choose a $U(2)$ invariant K\"ahler metric.
		Since $N\Sigma=\mathcal{O}(-1)$ and the action is transitive on
		$\Sigma$, the function $\Lambda_\omega F_{N\Sigma}$ is the positive constant
		$2\pi/\text{Area}(\Sigma)$.
		Equation (\ref{eqn:kahler-normal-curvature}) gives, for every nontrivial $Q$-valued
		normal section,
		\[
		\mathscr{J}_Q(V)=\int_\Sigma\sum_a
		\left(|\nabla V_a|^2+
		\frac{2\pi}{\text{Area}(\Sigma)}|V_a|^2\right) >0,
		\]
		and
		$
		\min E_\epsilon=2\pi Q\text{Area}(\Sigma)+4\pi^2Q^2\epsilon^2.
		$
	\end{eg}


\begin{thebibliography}{99}
		
		\bibitem{Ambrosio-Gigli-Savare}
		Ambrosio, L.; Gigli, N.; Savar\'e, G.
		Gradient Flows in Metric Spaces and in the Space of Probability Measures.
		Lectures in Mathematics ETH Z\"urich, Birkh\"auser, Basel, 2005.
		\url{https://doi.org/10.1007/b137080}.
		
		\bibitem{BaptistaMetric}
		Baptista, J.~M.
		On the $L^2$-metric of vortex moduli spaces.
		Nuclear Phys. B 844 (2011), 308-333.
		
		
		\bibitem{Bradlow}
		Bradlow, S.~B.
		Vortices in holomorphic line bundles over closed K\"ahler manifolds.
		Comm. Math. Phys. 135 (1990), 1-17.
		
		\bibitem{DeLellis-Spadaro}
		De Lellis, C.; Spadaro, E.
		$Q$-valued functions revisited.
		Mem. Amer. Math. Soc. 211 (2011), no.~991.
		
		\bibitem{DeLellis-Spadaro-Approximation}
		De Lellis, C.; Spadaro, E.
		Regularity of area minimizing currents I: gradient $L^p$ estimates.
		Geom. Funct. Anal. 24 (2014), 1831-1884.
		
		\bibitem{DePhilippis-Halavati-Pigati}
		De Philippis, G.; Halavati, A.; Pigati, A.
		Decay of excess for the abelian Higgs model.
		J. Eur. Math. Soc. (2026), published online first.
		
		\bibitem{Donaldson-Kronheimer}
		Donaldson, S.~K.; Kronheimer, P.~B.
		The Geometry of Four-Manifolds.
		Oxford Mathematical Monographs, Clarendon Press, Oxford, 1990.
		
		\bibitem{Donaldson-Segal}
		Donaldson, S.~K.; Segal, E.
		Gauge theory in higher dimensions, II.
		Surv. Differ. Geom. 16 (2011), 1-41.
		
		\bibitem{Geevechi-Jerrard}
		Geevechi, A.; Jerrard, R.~L.
		Adiabatic approximation of Abelian Higgs models.
		arXiv:2512.12525v1 (2025).
		
		\bibitem{HabibiEsfahani-Li}
		Habibi Esfahani, S.; Li, Y.
		Fueter sections and $\Z_2$-harmonic $1$-forms.
		arXiv:2410.06367v1 (2024).
		
		\bibitem{Halavati}
		Halavati, A.
		Quantitative stability of Yang-Mills-Higgs instantons in two dimensions.
		Arch. Ration. Mech. Anal. 248 (2024), article 88.
		
		
		\bibitem{Li}
		Li, Y.
		The large mass limit of $G_2$ and Calabi-Yau monopoles.
		arXiv:2503.12075v1 (2025).
        
		\bibitem{LiOrriols}
		Li, Y.; Orriols, G.
		Compactness of large Fueter sections of monopole bundles.
		Forthcoming preprint.
		
		\bibitem{MantonSpeight}
		Manton, N.~S.; Speight, J.~M.
		Asymptotic interactions of critically coupled vortices.
		Comm. Math. Phys. 236 (2003), 535-555.
		
		\bibitem{Parise-Pigati-Stern}
		Parise, D.; Pigati, A.; Stern, D.
		Convergence of the self-dual $U(1)$-Yang-Mills-Higgs energies
		to the $(n-2)$-area functional.
		Comm. Pure Appl. Math. 77 (2024), 670-730.
		
		\bibitem{Pigati-Stern}
		Pigati, A.; Stern, D.
		Minimal submanifolds from the abelian Higgs model.
		Invent. Math. 223 (2021), 1027-1095.
		
		\bibitem{Stuvard}
		Stuvard, S.
		Multiple valued Jacobi fields.
		Calc. Var. Partial Differential Equations
		58 (2019), no.~3, article 83.
		
		\bibitem{TaubesVortices}
		Taubes, C.~H.
		Arbitrary $N$-vortex solutions to the first order Ginzburg-Landau equations.
		Comm. Math. Phys. 72 (1980), 277-292.
		
		\bibitem{TaubesSWGr}
		Taubes, C.~H.
		$\mathrm{SW}\Rightarrow\mathrm{Gr}$: From the Seiberg-Witten
		equations to pseudo-holomorphic curves.
		J. Amer. Math. Soc. 9 (1996), 845-918.
		
		\bibitem{TaubesGrSW}
		Taubes, C.~H.
		$\mathrm{Gr}\Rightarrow\mathrm{SW}$: From pseudo-holomorphic
		curves to Seiberg-Witten solutions.
		J. Differential Geom. 51 (1999), 203-334.
		
		\bibitem{TaubesECHII}
		Taubes, C.~H.
		Embedded contact homology and Seiberg-Witten Floer cohomology II.
		Geom. Topol. 14 (2010), 2583-2720.
		
		\bibitem{Zhao}
		Zhao, J.
		Convergence of the self-dual abelian Higgs gradient flow.
		arXiv:2603.24900v1 (2026).
		
		\bibitem{Ziemer}
		Ziemer, W.~P.
		Weakly Differentiable Functions: Sobolev Spaces and Functions of Bounded Variation.
		Graduate Texts in Mathematics, vol.~120, Springer-Verlag, New York, 1989.
		
	\end{thebibliography}
\end{document}